\documentclass[reqno, 12pt, twoside]{amsart}

\usepackage[margin=2.5cm]{geometry}

\usepackage{amsmath,amssymb,amsthm,bm,colonequals,graphicx,mathrsfs,mathtools,microtype,stmaryrd, amsfonts, dsfont,physics, comment, multicol}
\usepackage[shortlabels]{enumitem}
\usepackage[colorinlistoftodos]{todonotes}
\usepackage{hyperref}

\usepackage{listings}

\lstdefinestyle{mypython}{
  language=Python,
  basicstyle=\ttfamily\small,
  keywordstyle=\color{blue},
  commentstyle=\color{teal!70!black},
  stringstyle=\color{red!60!black},
  showstringspaces=false,
  keepspaces=true,
  columns=fullflexible,
  breaklines=true,
  breakatwhitespace=false,
  frame=single,
  numbers=left,
  numberstyle=\scriptsize\color{gray},
  stepnumber=1,
  numbersep=8pt,
  tabsize=4,
  captionpos=b
}

\usepackage[style=numeric, sorting=nyt, doi=false,isbn=false, maxbibnames=99, giveninits=true]{biblatex}
\AtEveryBibitem{\clearfield{number}}
\AtEveryBibitem{\clearfield{eprintclass}}
\renewbibmacro{in:}{%
  \ifentrytype{article}
    {}
    {\bibstring{in}%
     \printunit{\intitlepunct}}}
     \DeclareFieldFormat[thesis]{title}{\textit{#1}}

\DeclareFieldFormat
  [article,inbook,incollection,inproceedings]
  {title}{#1}
  \DeclareFieldFormat
  [misc]
  {title}{#1.\textit{ Preprint}\nopunct}
  \DeclareFieldFormat
  [misc]
  {date}{\mkbibparens{#1},}
  \DeclareFieldFormat
  [article,inbook,incollection,inproceedings,patent,
   unpublished,techreport,misc]
  {volume}{\textbf{#1}}

\AtEveryBibitem{%
  \ifentrytype{online}{%
  }{%
    \clearfield{url}%
    \clearfield{urldate}%
  }%
}

\numberwithin{equation}{section}

\theoremstyle{plain}

\newtheorem{theorem}{Theorem}[section] 

\newtheorem{lemma}[theorem]{Lemma} 

\newtheorem{proposition}[theorem]{Proposition} 

\newtheorem{proposition-definition}[theorem]{Proposition-Definition} 

\newtheorem{corollary}[theorem]{Corollary}

\theoremstyle{definition}

\theoremstyle{remark}

\newtheorem{remark}[theorem]{Remark}

\newcommand{\floor}[1]{\lfloor #1 \rfloor}
\newcommand{\ceil}[1]{\lceil #1 \rceil}

\newcommand{\NN}{\mathbb{N}}
\newcommand{\ZZ}{\mathbb{Z}}
\newcommand{\QQ}{\mathbb{Q}}

\newcommand{\FF}{\mathbb{F}}
\newcommand{\A}{\mathbb{A}}
\newcommand{\PP}{\mathbb{P}}

\DeclareMathOperator{\Spec}{Spec}

\DeclareMathOperator{\supp}{supp}

\DeclareMathOperator{\adj}{adj}

\DeclareMathOperator{\vol}{vol}

\DeclareMathOperator{\GL}{GL}

\DeclareMathOperator{\diag}{diag}

\DeclareMathOperator{\disc}{disc}

\DeclareMathOperator{\rk}{rk}

\DeclareMathOperator{\aff}{aff}

\def\I{\mathfrak{I}}
\def\p{\mathfrak{p}}
\def\m{\mathfrak{m}}
\def\M{\mathfrak{M}}
\def\RR{\mathbb{R}}
\def\TT{\mathbb{T}}

\def\Ymodel{\mathcal{Y}}

\newcommand\xb{\bm{x}}
\newcommand\yb{\bm{y}}
\newcommand\zb{\bm{z}}
\newcommand\cb{\bm{c}}
\newcommand\tb{\bm{t}}
\newcommand\ub{\bm{u}}
\newcommand\vbf{\bm{v}}

\newcommand\au{\underline{a}}
\newcommand\mul{\underline{m}}
\newcommand{\alu}{\underline{\alpha}}
\newcommand{\beu}{\underline{\beta}}
\newcommand{\phu}{\underline{\phi}}

\newcommand\It{\widetilde{I}}
\newcommand\ddd{\,\mathrm{d}}

\renewcommand{\tilde}{\widetilde}
\title{Level sets and zeroes of a cubic and a quadratic form}
\author{Nuno Arala}
\address{IAZD, Leibniz Universität Hannover, Welfengarten 1, 30167 Hannover}
\email{arala@math.uni-hannover.de}

\author[C. Bernert]{Christian Bernert}
\address{Mathematisches Institut, Universität Bonn, Endenicher Allee 60, 53115 Bonn, Germany}
\email{bernert@math.uni-bonn.de}

\author[J. Glas]{Jakob Glas}
\address{Laboratoire de math\'ematiques d’Orsay, Universit\'e Paris Saclay, Orsay, France}
\email{jakob.glas@universite-paris-saclay.fr}

\date{\today}

\begin{document}
\begin{abstract}
    Let $C,Q\in \ZZ[x_1,\dots, x_n]$ be a cubic and a quadratic form whose common zero locus $X\subset \PP^{n-1}$ is a smooth complete intersection of dimension $n-3$. Assuming $n\geq 26$, we show that $X$ satisfies the Hasse principle by establishing an asymptotic formula for the number of integer vectors on $X$ in expanding boxes. Furthermore, when $n\geq 12$, using a second moment argument we show that almost all pairs $(m_3,m_2)\in \ZZ^2$ satisfying the necessary local conditions have an integral representation $(C(\bm{x}),Q(\bm{x}))=(m_3,m_2)$.  
\end{abstract}

\maketitle

\setcounter{tocdepth}{1}
\tableofcontents

\section{Introduction}
The study of solutions to Diophantine equations is a cornerstone of number theory, and gives rise to a wide array of deep problems. Given a form $F\in\ZZ[x_1,\ldots,x_n]$, there are at least two Diophantine problems that $F$ raises:
\begin{itemize}
    \item\emph{Understanding integer zeroes of $F$.} That is to say, understanding solutions $\bm{x}\in\ZZ^n$ to the equation $F(\bm{x})=0$.
    This is essentially equivalent to understanding $\QQ$-rational points of the variety $X=V(F)\subseteq \PP^{n-1}$ defined by $F$. In particular, a fundamental question is whether such integer solutions/rational points exist at all. The \emph{Hasse principle} predicts that this is the case as long as $X(\RR)$ and $X(\QQ_p)$ are non-empty for every prime $p$: determining conditions under which $X$ satisfies the Hasse Principle is a problem studied by many authors; (e.g. Theorem A in \cite{CSS1987}).
    \item\emph{Understanding statistical properties of integers represented by $F$.} The second question concerns the ``level sets'' defined by $F$: it seeks to understand the distribution of integers $m$ for which there exists $\bm{x}\in\ZZ^n$ such that $F(\bm{x})=m$. Similarly to the previous point, one may expect such $\bm{x}$ to exist as long as $m$ is representable by $F$ over $\RR$ and every $\ZZ_p$, and one may seek conditions that force this expectation to hold ``almost always".
\end{itemize}
Both of the previous problems still make sense if instead of a single form $F$ one considers a \emph{tuple of forms} $(F_1,\ldots,F_k)$ of possibly different degrees; in the analogous version of the second point, one should now investigate those $\underline{m}\in\ZZ^k$ for which there exists $\bm{x}\in\ZZ^n$ such that $(F_1(\bm{x}),\ldots,F_k(\bm{x}))=\underline{m}$.

In this paper we make progress on both of these problems in the special case  
of a pair of a cubic form $C$ and a quadratic form $Q$ in $\ZZ[x_1,\ldots,x_n]$, determining a variety $X =V(C,Q)\subset \PP^{n-1}$.

\begin{theorem}\label{thm:homogeneous}
Suppose that $X$ is a smooth complete intersection of dimension $n-3$
and $n\geq 26$. Then $X$ satisfies the Hasse principle.
\end{theorem}

A conjecture of Colliot-Thélène~\cite{ColliotThelene2003} predicts that, for smooth rationally connected varieties, all failures of the Hasse Principle can be explained by the Brauer--Manin obstruction. Since the Brauer--Manin obstruction is void for smooth complete Fano intersections of dimension at least $3$ (Proposition~A.1 in Colliot-Thélène's appendix to \cite{PoonenTschinkel2004}), this would imply that the hypothesis in Theorem \ref{thm:homogeneous} could be weakened to $n\geq6$.

Theorem \ref{thm:homogeneous} ought to be compared with Theorem 1.3 in \cite{BDHB15}, which yields the same result under the stronger assumption $n\geq29$. Both results are based on the circle method, but by using Cauchy--Schwarz on the minor arcs we are able to incorporate a version of a two-dimensional Kloosterman refinement, which helps account for the improvement relative to \cite{BDHB15}. Over function fields, a result of similar strength to Theorem \ref{thm:homogeneous} was obtained by the third author \cite{Glas24}. This result was obtained via a two-dimensional delta-symbol method, the technical details of which are considerably simpler over function fields than over $\QQ$. However, thanks to our application of Cauchy--Schwarz on the minor arcs, we are able to obtain a result of the same strength bypassing the need to apply a form of that method over $\QQ$ (such as the one developed by Li, Rydin Myerson and Vishe in \cite{li2026twodimensionaldeltasymbolmethod}). A recent preprint \cite{molla} posted by Molla on Hexagon claims to establish a  version of Theorem \ref{thm:homogeneous} for $n\geq28$ using Munshi's nested delta-symbol method.

Concerning the variant problem on statistics of representable pairs, our main result below shows that, under a much weaker assumption on the number of variables, \emph{almost all} pairs $(m_3,m_2)$ satisfying the relevant local conditions are simultaneously representable by $Q$ and $C$.

\begin{theorem}
\label{thm:exceptional}
Suppose that $X$ is a smooth complete intersection of dimension $n-3$ 
and $n\geq 12$. For $B\geq1$, denote by $N_{\mathrm{ex}}(B)$ the number of pairs $(m_2,m_3)$ of integers with $|m_3|\leq B^3$ and $|m_2|\leq B^2$ such that
\begin{enumerate}[label=(\roman*)]
\item The system of equations $C(\bm{x})=m_3,\, Q(\bm{x})=m_2$ has a solution in $\RR^n$ and in $\ZZ_p^n$ for every prime $p$; and
\item The system of equations $C(\bm{x})=m_3,\, Q(\bm{x})=m_2$ has no solution in $\ZZ^n$.
\end{enumerate}
Then there exists a constant $\eta>0$ such that
$$N_{\mathrm{ex}}(B)\ll B^{5-\eta}\text{.}$$
\end{theorem}

An analogous result for pairs of quadrics was obtained by Heath-Brown and Pierce in \cite{HBP17}, and their approach motivates much of the current paper. In \cite{wang2023}, Victor Y. Wang conditionally proves a version of Theorem~\ref{thm:exceptional} for integers that can be represented as sums of three cubes.

\subsection*{Acknowledgements}
The authors thank Roger Heath-Brown for helpful discussions.

\subsection*{AI Statement}
No AI tools were used in the development of the proofs presented herein. In particular, all the arguments and all the text were produced by the authors. Chat GPT 6.3 Astra was used for proofreading the document. 

\subsection*{Notation and conventions} 
We use the notation $a\sim M$ to mean that $M\leq a<2M$.

The notation $a\mid b^\infty$ indicates that every prime divisor of the integer $a$ also divides the integer $b$. The letter $\varepsilon$ denotes a positive parameter that can be arbitrarily small, and that may take different values at different points in the argument. We typically use bold letters ($\bm{v}$, $\bm{c}$, etc.) to denote vectors. We use underlined letters ($\underline{m}$, etc.) for pairs. For $x\in \RR$, we write $e(x)=e^{2\pi i x}$ and given in integer $q$, also $e_q(x)= e(x/q)$. 

All implied constants are allowed to depend on $C$, $Q$ and the weight $w$.
\section{Outline}\label{outline}
We proceed to give an overview of the proofs of Theorem \ref{thm:homogeneous} and \ref{thm:exceptional}. Let $w\colon \RR^n\to \RR_{\geq 0}$ be a smooth weight function with compact support. The central focus of our work lies in studying the weighted counting function 
\[
R_B(\underline{m})=\sum_{\substack{\bm{x}\in \ZZ^n \\ (C(\bm{x}),Q(\bm{x}))=\mul}}w(\bm{x}/B),\quad \mul=(m_3,m_2),
\]
for $B>0$ tending to infinity, through the lens of the circle method. 

In particular, Theorem~\ref{thm:homogeneous} will be a consequence of the following asymptotic formula.
\begin{theorem}\label{thm:hom_technical}
    Let $n \ge 26$ and suppose $X\subset \PP^{n-1}$ is a smooth complete intersection of dimension $n-3$. Then, there exists $\delta>0$ such that
    \[
    R_B(\underline{0})=\mathfrak{S}({\underline{0}})\mathfrak{I}_w(\underline{0})B^{n-5}+O(B^{n-5-\delta}),
    \]
    where $\mathfrak{S}(\underline{m})$ and $\I_{w}(\underline{0})$ are the singular series and singular integral defined in \eqref{Eq: Defi.SingSeries} and \eqref{Eq: Defi.SinInt.Complete.nonsmooth}. Furthermore, $\I_w(\underline{0})>0$ if there exists a nonzero $\bm{x}_0\in \supp(w)$ such that $C(\bm{x}_0)=Q(\bm{x}_0)=0$ and $w(\bm{x}_0)>0$. Similarly, $\mathfrak{S}(\underline{0})>0$ if for every prime $p$, there exists a nonzero $\bm{x}_0\in \QQ_p^n$ such that $C(\bm{x}_0)=Q(\bm{x}_0)=0$.
\end{theorem}
Similarly, Theorem~\ref{thm:exceptional} will be deduced from the following second moment estimate, showing that the analogous asymptotic formula for $R_B(\mul)$ holds for most $\mul\in \ZZ^2$.
\begin{theorem}\label{thm:exc_technical}
    Let $n\geq 12$ and $1/1000<\Delta<1/7$. Suppose $X\subset \PP^{n-1}$ is a smooth complete intersection of dimension $n-3$. Then, there exists $\delta>0$ such that 
    \[
    \sum_{\substack{|m_3|\leq B^3 \\ |m_2|\leq B^2\\G(\underline{m})\neq 0}}\left|R_B(\underline{m}) - \mathfrak{S}({\underline{m}})\mathfrak{I}_{w,\chi}(B^{-3}m_3, B^{-2}m_2;B^\Delta)B^{n-5}\right|^2 \ll B^{2n-5-\delta },
    \]
    where $\mathfrak{S}(\underline{m})$ and $\mathfrak{I}_{w,\chi}(B^{-3}m_3, B^{-2}m_2; B^\Delta)$ are the singular series and the smoothly truncated singular integral defined in \eqref{Eq: Defi.SingSeries} and \eqref{Eq: I_w.chi(mu,R)}, respectively. Additionally, $G(\underline{m})$ is the ``discriminant'' polynomial associated to $X$ appearing in Lemma~\ref{Le: HilbNull.Identity}.
\end{theorem}
For $\underline{\alpha}\in \TT^2$, where $\TT=\RR/\ZZ$, we  define the exponential sum
\begin{equation}\label{Eq: Defi.S(alpha)}
    S(\alu)= \sum_{\bm{x}\in \ZZ^n}w(\bm{x}/B) e(\alpha_3C(\bm{x})+\alpha_2Q(\bm{x})),
\end{equation}
so that by orthogonality
\begin{equation}\label{eq:def_weightedcount}
    R_B(\underline{m})= \int_{\TT^2}S(\alu)e(-\mul\cdot \alu)\dd\alu.
\end{equation}
The basic idea is now to divide $\TT^2$ into a set of major and minor arcs depending on how well $\alu$ is approximated by rational numbers. By a two-dimensional version of Dirichlet's approximation theorem, for any $\alu\in \TT^2$, there exists $\au\in \ZZ_{\geq0}^2$, a positive integer $q\leq B^{5/3}$ such that $\gcd(\au, q)=1$ and 
\[
|\alpha_3-a_3/q|\ll \frac{1}{qB^{4/3}}\quad\text{and}\quad |\alpha_2-a_2/q|\ll \frac{1}{qB^{1/3}}.
\]
Let  $R>0$. For a positive integer $q$ and a pair of integers $\underline{a}=(a_3,a_2)$, we define the major arc
\begin{equation}\label{Eq: Outline.OneMajorArc}
\M(q,\underline{a};R):=\left[\frac{a_3}{q}-RB^{-3},\frac{a_3}{q}+RB^{-3}\right] \times \left[\frac{a_2}{q}-RB^{-2},\frac{a_2}{q}+RB^{-2}\right].
\end{equation}
and their union
\begin{equation}\label{Eq: Defi.MajorArc}
    \M(R):=\bigcup_{q \le R} \bigcup_{\substack{ 0\leq a_3,a_2<q\\ (a_3;a_2;q)=1}} \M(q,\underline{a};R).
\end{equation}
Note that if $R=B^\Delta$, where $0<\Delta<1/3$, this union is disjoint for $B$ sufficiently large. We also let $\m(R):=[0,1]^2 \backslash \M(R)$ be the minor arcs.

To establish an asymptotic formula, one then tries to evaluate the contribution from the major arcs asymptotically and show that the minor arcs make up a negligible contribution. To describe the ingredients going into this process, we begin with explaining the proof of Theorem~\ref{thm:exc_technical} in more  detail.

\subsection*{The second moment} The basic line of attack follows the path laid out by Heath-Brown and Pierce~\cite{HBP17}. Setting aside the treatment of the major arcs for a moment, the success of the mean-square method in Theorem~\ref{thm:exc_technical} crucially relies on the following identity which is an immediate consequence of Parseval:
\begin{align}\label{eq:parseval}
    \sum_{\mul \in \ZZ^2} \left\vert \int_{\m(B^\Delta)} S(\alu) e(-\mul\cdot \alu)\dd\alu\right\vert^2=\int_{\m(B^\Delta)} |S(\alu)|^2 \dd\alu.
\end{align}
Appealing to Dirichlet's approximation theorem explained above, by positivity it suffices to bound each dyadic block $E(R, \underline{\phi})=O(B^{2n-5-\delta})$ in the range $R\ll B^{5/3}$ and $\phi_i\ll B^{5/3-i}/R$ for $i=3,2$. In addition, the condition $\alu\in \m(B^\Delta)$ gives $B^\Delta \ll R$ or $\phi_i\gg B^{\Delta - i}$ for some $i=3,2$, where
\begin{equation}\label{eq:def.dyadic.minor}
    E(R, \underline{\phi})\coloneqq \sum_{q \sim R} \int_{|\underline{\beta}|\sim \underline{\phi}} \sideset{}{'}\sum_{\underline{a}\pmod{q}} \left\vert S\left(\underline{a}/q+\underline{\beta}\right)\right\vert^2 \ddd\underline{\beta},
\end{equation}
where here and throughout the paper $\sideset{}{'}\sum$ indicates that the summation is restricted to $\au\pmod{q}$ such that $\gcd(\au,q)=1$. In fact, for technical reasons in Section~\ref{sec:minorarcs} we also fix the gcd of $a_3$ and the cubefull part of $q$ in our summation, but to convey the idea restrict the simplified version above.
The key observation is that now we have an extra average over a full set of residues $\au\pmod{q}$, allowing us to show that on average $|S(\au/q+\underline{\beta})|^2$ is small. More precisely, an application of Poisson summation yields
\begin{equation}\label{Eq:S(alpha).after.Poisson}
S\left(\underline{a}/q+\underline{\beta}\right)=\frac{1}{q^n} \sum_{\ub \in \ZZ^n} I(\underline{\beta},\ub/q) \cdot T_q(\underline{a},\ub)
\end{equation}
where
\begin{equation}\label{Eq: Defi.(beta)}  
I(\underline{\beta},\bm{\gamma})=\int_{\RR^n} w\left(\frac{\tb}{B}\right)e\left(\beta_3 C(\tb)+\beta_2Q(\tb)+\bm{\gamma} \cdot \tb\right) \ddd \tb
\end{equation}
and
\begin{equation}\label{Eq: defi.T_q(u)}
    T_q(\underline{a},\ub):=\sum_{\xb\pmod{q}} e_q(a_3C(\xb)+a_2Q(\xb)-\ub \cdot \xb).
\end{equation}
Opening up the square and exchanging the order of summation, we are faced with the challenge of estimating the complete exponential sum 
\[
S_q(\bm{u},\bm{v})= \sideset{}{'}\sum_{\au\pmod{q}}\sum_{\bm{x},\bm{y}\pmod{q}}e_q(a_3F_3(\bm{x},\bm{y})+a_2F_2(\bm{x},\bm{y})-\bm{u}\cdot\bm{x}+\bm{v}\cdot\bm{y}),
\]
where $F_3(\bm{x},\bm{y})=C(\bm{x})-C(\bm{y})$ and $F_2(\bm{x},\bm{y})=Q(\bm{x})-Q(\bm{y})$. 
These sums are multiplicative, reducing their estimation to the case of prime powers $q=p^k$. In the case $k=1$, we can appeal to work of Hooley~\cite{HooleyFqpoints} based on Deligne's resolution of the Weil conjectures~\cite{DeligneWeilI}, to deduce that
\[
S_p(\bm{u},\bm{v})\ll p^{n+3/2+\delta_p(\bm{u},\bm{v})/2},
\]
if $p\nmid (\bm{u},\bm{v})$, where $\delta_p(\bm{u},\bm{v})$ denotes the dimension of the singular locus of the projective variety inside $\PP_{\FF_p}^{2n-1}$ defined by 
\[F_3=F_2=\bm{u}\cdot\bm{x}-\bm{v}\cdot \bm{y}=0.\]
In Section~\ref{Sec: Geometry}, prompted by this, we undertake a study of the singularities of hyperplane sections of the variety $Y\subset \PP^{2n-1}$ defined by $F_3=F_2=0$ and apply it in Section~\ref{sec:complete_exp_pw} to produce a stratification measuring the failure of square root cancellation. In particular, we show that $Y$ has at worst isolated singularities under our assumption that $C=Q=0$ defines a smooth complete intersection, which implies that for generic choices of $\bm{u},\bm{v}$ and $p$, we have $\delta_p(\bm{u},\bm{v})=-1$, thereby confirming the square root cancellation heuristic. Similarly, when $k=2$, we can produce an analogous stratification using only elementary projective duality.

Unfortunately, we are not able to produce strong upper bounds for $k\geq 3$. Instead, in Section~\ref{sec:complete_exp_avg} we consider averages of $S_q(\bm{u},\bm{v})$ over $\bm{u},\bm{v}$ when $q$ is cubefull. The underlying mechanism goes back to work of Heath-Brown on cubic forms~\cite{HB10variables} and was also used in \cite{BDHB15} in a similar context. However, this approach relies on the non-singularity of the cubic form $C$, which is not automatic if one only assumes that $X$ is smooth. In~\cite{BDHB15} this issue is resolved by showing that for a sufficiently generic linear form $L$ the cubic form $C+QL$ is nonsingular, and replacing $C$ by $C+LQ$ does of course not change set of integer vectors for which $C(\bm{x})=Q(\bm{x})=0$. This is no longer true when studying representations $C=m_3, Q=m_2$ for nonzero integer pairs $(m_3,m_2)$ and leads to significant complications of our arguments in Section~\ref{sec:complete_exp_avg} compared to \cite{BDHB15}. 

Next, we explain how to treat the contribution from the major arcs. By a standard argument, we can approximate $\int_{\M(B^\Delta)}S(\alu)e(-\mul\cdot\alu)\dd\alpha$ by 
\[
B^{n-5}\I_w(B^{-3}m_3,B^{-2}m_2;B^\Delta)\mathfrak{S}(\underline{m};B^\Delta),
\]
with a sufficiently small error term, where $\mathfrak{S}(\mul;B^\Delta)$ denotes the truncated singular series defined in \eqref{Eq: Defi.SingSer.Trunc}. It turns out that existing methods for estimating the exponential sums in the singular series are not strong enough to establish absolute convergence with a power saving error term for $n=12$. In Lemma~\ref{Le: MajorArcs.Sp(m).FinerBound} we present new bounds that combine van der Corput differencing with a study of the Smith normal form of the Hessian matrix associated to the cubic form $C$. In addition, we also do not know how to bound the tail of the singular integral for $n=12$. To remedy this, we work with ``smooth'' arcs around the rational approximants $\au/q$, as introduced in \eqref{Eq: EnlargedMajorArcs}. This is the explanation for the smooth truncation of the singular integral in Theorem~\ref{thm:exc_technical}. This allows us to use stationary phase estimates when evaluating $I_{w,\chi}(B^{-3}m_3,B^{-2}m_2;B^\Delta)$. 

Finally, Theorem~\ref{thm:exc_technical} is of little use for the goal of proving Theorem~\ref{thm:exceptional} unless we can produce lower bounds for the quantity $I_{w,\chi}(B^{-3}m_3,B^{-2}m_2;B^\Delta)\mathfrak{S}(\mul)$. In Section~\ref{Se: LowerBounds} we show that this quantity can only be small if a certain auxiliary polynomial evaluated at $\mul$ is small or divisible by a large power of a small prime. In Section~\ref{Se: Endgame} we show that this is rarely the case and complete the proofs of our main theorems. 

\subsection*{The homogeneous setting} Suppose now that $\underline{m}=\underline{0}$. Assuming $n\geq 26$ and that $X$ is smooth, we therefore want to show that 
\begin{equation}\label{Eq: Outline.major.hom}
\int_{\M(B^\Delta)}S(\alu)\dd\alu = \I_w(\underline{0})\mathfrak{S}(\underline{0})B^{n-5}+O(B^{n-5-\delta})
\end{equation}
and 
\begin{equation}\label{Eq: Outline.minor.hom}
    \int_{\m(B^\Delta)}S(\alu)\dd\alu\ll B^{n-5-\delta}
\end{equation}
for some $\delta>0$. The first goal \eqref{Eq: Outline.major.hom} is easily handled using the methods of \cite{BDHB15} under the weaker assumption $n>18$ and \eqref{Eq: Outline.minor.hom} presents the main difficulty. In the light of Dirichlet's approximation theorem, using a dyadic decomposition it is again sufficient to bound the quantity
\[
E'(R,\underline{\phi})=\sum_{q\sim R}\int_{|\underline{\beta}|\sim \underline{\phi}}\sideset{}{'}\sum_{\au \pmod{q}}|S(\au/q+\beu)|\dd\beu,
\]
where $\underline{\phi}\in \RR_{>0}^2$, $R\geq 1$ are in the range $\phi_3\ll R^{-1}B^{-4/3}$, $\phi_2\ll R^{-1}B^{-1/3}$ and $R\ll B^{5/3}$. However, by Cauchy--Schwarz, we have 
\begin{align*}
    E'(R,\underline{\phi})^2 &\ll R^3\phi_3\phi_2\sum_{q\sim R}\int_{|\underline{\beta}|\sim \underline{\phi}}\sideset{}{'}\sum_{\au \pmod{q}}|S(\au/q+\beu)|^2\dd \beu\\
    & = R^3 \phi_3\phi_2 E(R,\underline{\phi})
\end{align*}
in the notation of \eqref{eq:def.dyadic.minor}. Therefore, we can treat the minor arcs for both Theorem~\ref{thm:exc_technical} and Theorem~\ref{thm:hom_technical} in almost the exact same manner.

\section{Geometry}\label{Sec: Geometry}
Given a projective variety $Z\subset \PP^N$, we shall write $Z^{\aff}$ for its affine cone inside $\A^{N+1}$. Let $C,Q\in \QQ[x_1,\dots, x_n]$ be a cubic and a quadratic form respectively  and set $X=V(C,Q)\subset \PP^{n-1}$. Throughout this section, we assume that $X$ is a smooth complete intersection of dimension $n-3$. Let 
\begin{equation}\label{Eq: Defi.BirchLocus}
B=\{[\bm{x}]\in\PP^{n-1}\colon \rk (\nabla C(\bm{x}),\nabla Q(\bm{x}))\leq 1\}
\end{equation}
be the Birch singular locus. Our first goal is to show that $\dim B\leq 0$ under our assumption that $X$ is smooth. This was known before under the additional assumption that $C$ is non-singular~\cite[Lemma~3.1]{BDHB15}. 
\begin{lemma}\label{Le: Birch.0.dim}
    Suppose that $X$ is a smooth complete intersection of dimension $n-3$. Then $\dim B\leq 0$.
\end{lemma}
\begin{proof}
    It suffices to work over $\overline{\QQ}$. Aiming for a contradiction, suppose that $Z\subset B$ is irreducible of dimension $1$. As we assume that $X$ is smooth, we must have $B\cap X=\emptyset$. Furthermore, neither $C$ nor $Q$ vanishes identically on $Z$. Indeed, suppose that $Z\subset V(C)$. Then since $\dim Z=1$, we have $Z\cap V(Q)\neq \emptyset$. However, then $Z\cap V(C,Q)\neq \emptyset$, which is impossible. Interchanging $C$ and $Q$ also shows that $Z\not\subset V(Q)$. 

    As $\dim Z=1$, the intersection $Z\cap V(Q)$ is non-empty and we can take $[\bm{x}_0]\in Z\cap V(Q)$. We claim that $\nabla Q(\bm{x}_0)=\bm{0}$. Indeed, if not, then $[\bm{x}_0]\in B$ implies that there exists $\lambda \in \overline{\QQ}$ such that $\nabla C(\bm{x}_0)=\lambda \nabla Q(\bm{x}_0)$. But then Euler's identity implies 
    \[
    3C(\bm{x}_0)= \bm{x}_0 \cdot \nabla C(\bm{x}_0) = \lambda \bm{x}_0 \cdot \nabla Q(\bm{x}_0) = 2\lambda Q(\bm{x}_0)= 0.
    \]
    Hence $[\bm{x}_0]\in B\cap V(C,Q)$, which is a contradiction. 

    Now let $[\bm{x}]\in B$ be such that $Q(\bm{x})\neq 0$.  In particular $\nabla Q(\bm{x})\neq \bm{0}$ by Euler's identity and thus there exists $\lambda \in \overline{\QQ}$ such that $\nabla C(\bm{x})= \lambda \nabla Q(\bm{x})$. We have 
    \[
    \bm{x}_0\cdot \nabla Q(\bm{x})=\bm{x}\cdot \nabla Q(\bm{x}_0) = 0 
    \]
    and hence 
    \[
    \bm{x}_0 \cdot \nabla C(\bm{x})= \lambda \bm{x}_0 \cdot \nabla Q(\bm{x}) = 0.
    \]
    Therefore, the polynomial $g(\bm{x})= \bm{x}_0\cdot \nabla C(\bm{x})$ vanishes identically on $U=Z\setminus V(Q)$. Since $Z$ is not contained in $V(Q)$, the open subset $U$ is dense in the irreducible closed curve $Z$. Thus $g$ vanishes in fact identically on $\overline{U}=Z$, so that $g(\bm{x}_0)=0$. However, this gives 
    \[
    3C(\bm{x}_0)= \bm{x}_0\cdot \nabla C(\bm{x}_0) = g(\bm{x}_0)=0,
    \]
    contradicting $C(\bm{x}_0)\neq 0$. 
\end{proof}

Let $\PP(3,2)$ be the weighted projective space with weights $3$ and $2$. We then have a well-defined morphism 
\[
p\colon\PP^{n-1}\setminus X \to \PP(3,2),\quad p(\bm{x})=[C(\bm{x}):Q(\bm{x})].
\]
As $\dim B\leq 0$ by Lemma~\ref{Le: Birch.0.dim} and $B$ is disjoint from $X$, the image $I=p(B)$ is cut out by a non-zero reduced polynomial
\begin{equation}\label{Eq: Defi.G}
    G(m_3,m_2)\in \ZZ[m_3,m_2]
\end{equation}
that is $(3,2)$-weighted homogeneous of some degree $d> 0$, which means $G(\lambda^3m_3,\lambda^2m_2)= \lambda^dG(m_3,m_2)$ for $\lambda \neq 0$. 

For each $1\leq i, j\leq n$, let 
\begin{equation}
    \Delta_{i,j}(\bm{x})= \det \begin{pmatrix}
        \frac{\partial C(\bm{x})}{\partial x_i} & \frac{\partial C(\bm{x})}{\partial x_j} \\
        \frac{\partial Q(\bm{x})}{\partial x_i} & \frac{\partial Q(\bm{x})}{\partial x_j}
    \end{pmatrix}
\end{equation}
be the $(2\times 2)$-minors of the Jacobian of $C$ and $Q$. 
\begin{lemma}\label{Le: HilbNull.Identity}
    The image $I\subset \PP(3,2)$ of the Birch singular locus can be defined by a non-zero reduced polynomial $G(\underline{m})\in \ZZ[\underline{m}]$ such that the following holds: there exist polynomials $a,b, c_{i,j}\in \ZZ[x_1,\dots, x_n, m_3,m_2]$ and a positive integer $c$ such that
    \begin{equation}\label{Eq: HilbNull.Identity}
        G(\underline{m})^c=a(\bm{x},\underline{m})(C(\bm{x})-m_3)+b(\bm{x},\underline{m})(Q(\bm{x})-m_2) + \sum_{1\leq i,j\leq n}c_{i,j}(\bm{x},\underline{m})\Delta_{i,j}(\bm{x})
    \end{equation}
    holds as an identity in $\ZZ[x_1,\dots, x_n,m_3,m_2]$. 
\end{lemma}
\begin{proof}
Let $G\in \ZZ[m_3,m_2]$ be a reduced polynomial whose zero locus is $I\subset \PP(3,2)$. Observe that if $\mul\in \bar{\QQ}^2\setminus\{\underline{0}\}$, then the affine variety $V_{\underline{m}}\subset \A^n$ defined by 
\[
C(\bm{x})=m_3,\quad Q(\bm{x})=m_2
\]
is singular if and only if $\underline{m}$ belongs to $p(B)\subset \PP(3,2)$, when we consider $(m_3,m_2)$ as a point in $\PP(3,2)$.

In addition, for $\bm{x}\in \bar{\QQ}^n$ and $m_3,m_2\in \bar{\QQ}$, the equations 
\[
C(\bm{x})=m_3, \quad Q(\bm{x})=m_2,\quad \Delta_{i,j}(\bm{x})=0 \quad(1\leq i,j\leq n),
\]
hold if and only if $\bm{x}$ is a singular point of $V_{\underline{m}}$ and thus $G(\underline{m})=0$ must hold. Therefore, by Hilbert's Nullstellensatz, there exist polynomials $a,b,c_{i,j}\in \ZZ[x_1,\dots, x_n,m_3,m_2]$, a positive integer $c$ and a non-zero integer $r\in \ZZ$ such that 
\[
rG(\underline{m})^c =a(\bm{x},\underline{m})(C(\bm{x})-m_3)+b(\bm{x},\underline{m})(Q(\bm{x})-m_2) + \sum_{1\leq i,j\leq n}c_{i,j}(\bm{x},\underline{m})\Delta_{i,j}(\bm{x})
\]
holds identically in $\bm{x}$ and $\underline{m}$. We may multiply both sides by $r^{c-1}$, replace $G$ by $rG$ and $a,b,c_{i,j}$ by $r^{c-1}a, r^{c-1}b, r^{c-1}c_{i,j}$, respectively. 
\end{proof}

Let us define the polynomials $F_3(\xb,\yb)=C(\xb)-C(\yb)$ and $F_2(\xb,\yb)=Q(\xb)-Q(\yb)$. We write $\zb=(\xb,\yb)$ and set $Y=V(F_3,F_2)\subset\PP^{2n-1}$.

\begin{lemma}\label{Le: X.isolatedSing}
    If $X$ is a smooth complete intersection, the variety $Y$ is a complete intersection of dimension $2n-3$ with at worst isolated singularities and not a cone. In addition, both $V(C),V(Q)\subset \PP^{n-1}$ are hypersurfaces with at worst isolated singularities.
    \end{lemma}
\begin{proof}
    It suffices to work over $\overline{\QQ}$. Let $S\subset Y$ be the singular locus of $Y$ and $[\bm{z}]=[\bm{x}:\bm{y}]\in S$ a closed point. Since $Y=V(F_3,F_2)$, by the Jacobian criterion this happens if and only if $F_3(\bm{z})=F_2(\bm{z})=0$ and the vectors $\nabla F_3(\bm{z})=(\nabla C(\bm{x}),-\nabla C(\bm{y}))$, $\nabla F_2(\bm{z})=(\nabla Q(\bm{x}),-\nabla Q(\bm{y}))$ are linearly dependent. In particular, 
    \begin{equation}\label{Eq: AJAJAJA}
     \rk(\nabla C(\bm{x}), \nabla Q(\bm{x}))\leq 1 \quad\text{and}\quad \rk(\nabla C(\bm{y}),\nabla Q(\bm{y}))\leq 1.
    \end{equation}
    By definition, this means that the points in $\PP^{n-1}$ determined by $\bm{x}$ and $\bm{y}$ must lie in $B$.
    Since $\dim B \leq 0$ by Lemma~\ref{Le: Birch.0.dim}, there exists a hypersurface $V(G(\bm{x}))\subset \PP^{n-1}$ such that $V(G(\bm{x}))\cap B=\emptyset$. Let now $Z\subset \PP^{2n-1}$ be the variety defined by $G=0$ considered as a form in $\bm{z}=(\bm{x},\bm{y})$. It follows from \eqref{Eq: AJAJAJA} that any $\bm{z}=(\bm{x},\bm{y})\in Z\cap S$ must satisfy $\bm{x}=\bm{0}$. However, then $F_3(\bm{z})=F_2(\bm{z})=0$ implies $C(\bm{y})=Q(\bm{y})=0$. In particular, if $\bm{z}=(\bm{0},\bm{y})\in S\cap Z$, then by \eqref{Eq: AJAJAJA} the point $\bm{y}\in \PP^{n-1}$ would be a singular point of $X$, which is impossible. Therefore, $S\cap Z=\emptyset$ and the dimension of $S$ can be at most $0$. 

    Next, we show that $Y$ is not a cone. Suppose that $[\bm{z}_0]=[\bm{x}_0: \bm{y}_0]$ is a vertex of $Y$. Any point of the shape $[\bm{w}:\bm{0}], [\bm{0}:\bm{w}]$ with $[\bm{w}]\in X$ belongs to $Y$. As $[\bm{z}_0]$ is a vertex of $Y$, the line joining it to $[\bm{w}:\bm{0}]$ is contained in $Y$. Plugging this into the defining equations of $Y$, this means that every $t$-coefficient of 
    \[
    C(\bm{x}_0+t\bm{w})- C(\bm{y}_0)\quad,  Q(\bm{x}_0+t\bm{w})- Q(\bm{y}_0)\in \overline{\QQ}[t,\bm{w}]
    \]
vanishes identically on $V(C,Q)$. Using a Taylor expansion and the fact that $X$ is not contained in a hyperplane (so that $X(\overline{\QQ})$ spans $\overline{\QQ}^n$), this implies
\[
\nabla C(\bm{x}_0)=\nabla Q(\bm{x}_0)= \bm{0}.
\]
Repeating the argument with $[\bm{0}:\bm{w}]$ in place of $[\bm{w}:\bm{0}]$ also gives 
\[
\nabla C(\bm{y}_0)=\nabla Q(\bm{y}_0)= \bm{0}. 
\]
Thus both $[\bm{x}_0],[\bm{y}_0]$ belong to the singular locus of $X$. Since $X$ is smooth, we must have $\bm{x}_0=\bm{y}_0=\bm{0}$.

    For the last assertion, observe that if the singular locus of $V(C)\subset \PP^{n-1}$ has dimension at least 1, then it intersects $V(Q)\subset \PP^{n-1}$ non-trivially. Any point in the intersection produces a singular point of $X$, contradicting the smoothness of $X$. This shows that $V(C)$ has at worst isolated singularities and the same argument applies to $V(Q)$. 
\end{proof}
Let $Z\subset \PP^{N}$ be a variety and denote by $\PP^{N*}$ the dual projective space parameterising hyperplanes in $\PP^N$. Recall that the conormal variety $I_Z\subset \PP^{N}\times \PP^{N*}$ of $Z$ is defined as the Zariski closure of 
\[
\{(\bm{x},H)\in Z_{\text{sm}}\times \PP^{N*}\colon T_{\bm{x}}Z\subset H \}\subset \PP^N\times \PP^{N*}, 
\]
where $Z_{\text{sm}}$ denotes the smooth locus of $Z$. The dual variety of $Z$ is then defined to be the image of $I_Z$ under the second projection $I_Z\to \PP^{N*}$. In particular, the intersection of a hyperplane $H\in \PP^{N*}$ with $Z$ is singular if and only if $H\in Z^*$ or $H$ intersects the singular locus of $Z$. 
\begin{lemma}\label{Le: Dual=hypersurface}
    If $n\geq 5$ and $X$ is smooth, the dual variety $Y^*$ of $Y$ is an irreducible hypersurface inside $\PP^{N*}$ and the projection $\pi\colon I_Y\to Y^*$ is birational. 
\end{lemma}
\begin{proof}
    We work again over $\overline{\QQ}$. Since $Y$ only has isolated singularities by Lemma~\ref{Le: X.isolatedSing}, it must be irreducible. Indeed, since $n\geq 5$ any two irreducible components of $Y$ intersect in a variety of dimension at least $1$. However, $Y$ would be singular along the intersection of two distinct irreducible components. 

    Let $\pi \colon I_Y\to Y^*$ be the projection from the conormal variety of $Y$ to its dual. Since $Y$ is irreducible, so is $I_Y$ and hence also $Y^*$, being the image of $I_Y$ under $\pi$. Now suppose that $\dim Y^*<2n-2$. As $\dim I_Y= 2n-2$, this implies that $\pi$ has generic fibre dimension of at least $1$. In particular, if $H\in Y^*$, then the intersection $Y\cap H$ has a singular locus of dimension at least $1$. However, any such $H$ must then contain a singular point of $Y$ by \cite[Theorem 1.1(i)]{Dimca2008}. 

    Given $P\in \PP^{2n-1}$, let $P^*\subset \PP^{(2n-1)*}$ be the hyperplane parametrising hyperplanes $H$ containing $P$. It follows  from our discussion so far that
    \[
    Y^* \subset \bigcup_{P\in \text{Sing}(Y)}P^*,
    \]
    where $\text{Sing}(Y)$ denotes the singular locus of $Y$. As $Y^*$ is irreducible and $\text{Sing}(Y)$ is finite by Lemma~\ref{Le: X.isolatedSing}, we can find a $P_0\in \text{Sing}(Y)$ such that $Y^*\subset P_0^*$. However, by \cite[Theorem~1.25]{TevelevDual} this implies that $Y$ is a cone with vertex $P_0$, contradicting Lemma~\ref{Le: X.isolatedSing}. 
\end{proof}
Let $Y_2\subset \PP^{(2n-1)*}$ be the Zariski closure of 
$$\{H\in \PP^{(2n-1)*}\colon \dim \text{Sing}(Y\cap H)\geq 1\}.$$ 
As $Y$ has at worst isolated singularities, any $H\in \PP^{(2n-1)*}$ with $\dim \text{Sing}(Y\cap H)\geq 1$ must belong to $Y^*$ and hence $Y_2$ is a closed subvariety of $Y^*$. 
\begin{lemma}
    If $X$ is smooth, we have $\dim Y_2\leq 2n-4$.
\end{lemma}
\begin{proof}
     Note that the definition of $Y_2$ precisely means that $\dim \pi^{-1}(H)\geq 1$ for generic $H\in Y_2$. Let $Z$ be a geometrically irreducible component of $Y_2$ and $W\subset \pi^{-1}(Z)$ a geometrically irreducible component dominating $Z$ with positive generic fibre dimension. In particular, $W$ must be a proper closed subvariety of $I_Y$, because $\pi\colon I_Y\to Y^*$ is generically birational by Lemma~\ref{Le: Dual=hypersurface}. This implies $\dim Z\leq \dim I_Y-1 = 2n-3$. Since the restriction $\pi\colon W\to Z$ is a dominant morphism between irreducible varieties, by Chevalley's upper semicontinuity theorem, there exists a dense open set $U\subset Z$ such that $\dim \pi^{-1}(H)= \dim W-\dim Z$. From $\dim \pi^{-1}(H)\geq 1$, we deduce 
    \[
    \dim Z \leq \dim W - 1\leq  2n-4,
    \]
    as desired.
\end{proof}
Finally, for the treatment of the exponential sums it is convenient to be able to replace $F_3$ by a non-singular cubic form. 
\begin{lemma}\label{Le: Replace.Cubic.smooth}
    Let $Y=V(F_3,F_2)$ be as above. Then there exists a linear form $L(\bm{z})\in\ZZ[\bm{z}]$ such that $F_3'(\bm{z})=F_3(\bm{z})+L(\bm{z})F_2(\bm{z})$ is a non-singular cubic form.
\end{lemma}
\begin{proof}
    Consider the morphism 
    \[
    \phi\colon U\to \PP^{2n}, \quad \bm{z}\mapsto [F_3(\bm{z})\colon z_1F_2(\bm{z}),\dots : z_{2n}F_2(\bm{z})],
    \]
    where $U=\PP^{2n}\setminus Y$. By Bertini's theorem, if $H\subset \PP^{2n}$ is a general hyperplane, then $\phi^{-1}(H)\cap U$ is smooth. Suppose that $H$ is the zero locus of a linear form $L'(\bm{y})=\sum_{i=0}^{2n}\lambda_iy_i\in \ZZ[\bm{y}]$, then the closure of $\phi^{-1}(H)$ is given by $V(F_3'(\bm{z}))$, where $F_3'(\bm{z})=\lambda_0F_3(\bm{z})+L(\bm{z})F_2(\bm{z})$ and $L'(\bm{z})=\sum_{i=1}^{2n}\lambda_iz_i$. We now claim that $F_3'$ is non-singular for a general $L$. We have 
    \[
    \nabla F_3'(\bm{z}) = \lambda_0\nabla F_3(\bm{z})+ (\nabla L(\bm{z}))F_2(\bm{z})+L(\bm{z})\nabla F_2(\bm{z}). 
    \]
    Since $\phi^{-1}(H)$ is smooth, any  singular point $\bm{z}_0$ of $F_3'$ must satisfy $F_3(\bm{z}_0)=F_2(\bm{z}_0)=0$. In particular,  $\nabla F_3'(\bm{z}_0)=\bm{0}$ implies $\lambda_0\nabla F_3(\bm{z}_0)+L(\bm{z}_0)\nabla F_2(\bm{z}_0)=\bm{0}$, so that  $\nabla F_3(\bm{z}_0)$ and $\nabla F_2(\bm{z}_0)$ are proportional and hence $\bm{z}_0$ is a singular point of $Y$. 

    Since $\phi^{-1}(H)$ is smooth for a general hyperplane $H\subset \PP^{2n}$ and $Y$ has at most finitely many singular points, the existence of $L$ will follow once we show that  $\lambda_0\nabla F_3(\bm{z}_0)+L(\bm{z}_0)\nabla F_2(\bm{z}_0)$ does not vanish identically in the indeterminates $\lambda_0,\dots, \lambda_{2n}$, for any $\bm{z}_0\in Y_{\text{Sing}}$. Indeed, for each $\bm{z}_0$ the non-vanishing defines an open condition in space of hyperplanes $H\subset \PP^{2n}$ and as there are only finitely many such $\bm{z}_0$, any linear form $L$ failing the assertion of the lemma must satisfy a non-trivial polynomial equation in its coefficients. 

    If $\lambda_0\nabla F_3(\bm{z}_0)+L(\bm{z}_0)\nabla F_2(\bm{z}_0)$ were to vanish identically, then we must have $\nabla F_3(\bm{z}_0)=\nabla F_2(\bm{z}_0)=\bm{0}$. However, since $F_3(\bm{x},\bm{y})=C(\bm{x})-C(\bm{y})$ and $F_2(\bm{x},\bm{y})=Q(\bm{x})-Q(\bm{y})$, this can only happen if $\bm{z}_0=(\bm{x}_0,\bm{y}_0)$ satisfies 
    \[
    \nabla C(\bm{x}_0)=\nabla C(\bm{y}_0)=\nabla Q(\bm{x}_0)=\nabla Q(\bm{y}_0)=\bm{0}.
    \]
    From Euler's identity it follows that $C(\bm{x}_0)=C(\bm{y}_0)=Q(\bm{x}_0)=Q(\bm{y}_0)=0$. As $X=V(C,Q)\subset \PP^{n-1}$ is smooth, this implies $\bm{x}_0=\bm{y}_0=\bm{0}$ and thus $\bm{z}_0=\bm{0}$. 
\end{proof}
\section{Weyl differencing}\label{sec:weyl}

Recall the exponential sum $S(\underline{\alpha})$ introduced in \eqref{Eq: Defi.S(alpha)}. In certain situations, our average bounds for $S(\underline{\alpha})$ based on Poisson summation are not strong enough. In this section, we provide alternative estimates using Weyl differencing. 

We begin with the classical Weyl bound for cubic exponential sums. 
\begin{lemma}\label{lem:weylbound}
    Let $\alpha_3=\frac{a_3}{q_3}+\beta_3$ with $(a_3,q_3)=1$. Then, for any $\alpha_2\in [0,1]$, 
    \begin{equation*}
    S(\underline{\alpha}) \ll B^{n+\varepsilon}\left(q_3|\beta_3|+\frac{q_3}{B^3}+\frac{1}{B^2}+\min\left(\frac{1}{q_3},\frac{1}{q_3B^3|\beta_3|}\right)\right)^{(n-\sigma)/8}
\end{equation*}
where $\sigma$ is the dimension of the affine singular locus of $C$. 
In particular, if $|\beta_3|\gg B^{-3}$, then
\[S(\underline{\alpha}) \ll B^{n+\varepsilon}\left( q_3|\beta_3|+\frac{1}{q_3B^3|\beta_3|}\right)^{(n-\sigma)/8}.\]
\end{lemma}
\begin{proof}
    The first result is standard if the smooth weight function in the definition of $S(\underline{\alpha})$ is replaced by the indicator function of a box. A detailed proof incorporating a smooth weight function can be found in the work of Browning and Prendiville~\cite[Lemma 3.3]{BrowningPrendiville.Brich}. 

    To deduce the second claim, we simply take the second term in the minimum and observe that 
    \[
    q_3|\beta_3|+\frac{1}{q_3B^3|\beta_3|}\gg \frac{q_3}{B^3}+B^{-3/2}
    \]
    if $|\beta_3|\gg B^{-3}$. 
\end{proof}
Note that in our application of the circle method, we work with rational approximations of the form 
\[
\underline{\alpha}=\underline{a}/q +\underline{\beta}, \quad \gcd(\underline{a},q)=1.
\]
The process of Weyl differencing eliminates any influence from the quadratic phase in the definition of $S(\underline{\alpha})$. In particular, in Lemma~\ref{lem:weylbound} the strength of the estimate only depends on the sizes of $q_3=q/\gcd(a_3,q)$ and $|\beta_3|$, both of which can be very small even when $q$ and $|\underline{\beta}|$ are large. To handle such cases, we provide an alternative estimate that is based on the proof of Lemma 4.2 in the work of Browning, Dietmann and Heath-Brown~\cite{BDHB15}. 
\begin{lemma}\label{lem:pointwise_quadratic_bound}
   Let $\underline{\alpha}=\underline{a}/q+\underline{\beta}$ with $\gcd(\underline{a},q)=1$. Then, 
    \[S(\underline{\alpha}) \ll  B^{n+\varepsilon} \left(\frac{q_3}{B}+|\beta_2|q+\frac{q(1+B^3|\beta_3|)}{B^2}+\min\left(\frac{q_3}{q}, \frac{q_3(1+B^3|\beta_3|)}{q|\beta_2|B^2}\right)\right)^{(\rk Q)/2},\]
    where $\rk Q$ denotes the rank of the quadratic form $Q$. 
    In particular, if 
    \[
    |\beta_3|\gg B^{-3}+B^{-1}|\beta_2|,
    \]
    we have
    \[S(\underline{\alpha}) \ll B^{n+\varepsilon}\left(\frac{q_3}{B}+qB|\beta_3|+\frac{q_3}{q}\right)^{(\rk Q)/2}.\]
\end{lemma}
\begin{proof} Let $a'_j=a_j/(q,a_j)$ and let $q_2=q/(q,a_2)$.
    We observe that
    \begin{align*}S(\underline{\alpha})&=\sum_{\bm{b}\pmod{q_3}}\sum_{\substack{\bm{x}\in\ZZ^n\\\bm{x}\equiv\bm{b}\pmod{q_3}}}w(\bm{x}/B)e(\alpha_3 C(\bm{x})+\alpha_2 Q(\bm{x}))\\
    &=\sum_{\bm{b}\pmod{q_3}}e\left(\frac{a'_3C(\bm{b})}{q_3}\right)\sum_{\substack{\bm{x}\in\ZZ^n\\\bm{x}\equiv\bm{b}\pmod{q_3}}}w(\bm{x}/B)e(\beta_3 C(\bm{x})+\alpha_2 Q(\bm{x}))\text{,}
    \end{align*}
    whence, by Cauchy--Schwarz, we have
    \begin{align*}
        |S(\underline{\alpha})|^2&\leq q_3^n\sum_{\bm{b}\pmod{q_3}}\left|\sum_{\substack{\bm{x}\in\ZZ^n\\\bm{x}\equiv\bm{b}\pmod{q_3}}}w(\bm{x}/B)e(\beta_3 C(\bm{x})+\alpha_2 Q(\bm{x}))\right|^2\\
        &\ll q_3^n\sum_{\bm{d}\ll B/q_3}\left|\sum_{\bm{x}\in\ZZ^n}w((\bm{x}+q_3d)/B)w(\bm{x}/B)e(g(\bm{x})+\alpha_2q_3\nabla Q(\bm{d})\cdot\bm{x})\right|\text{,}
    \end{align*}
    where
    $$g(\bm{x})=\beta_3(C(\bm{x}+q_3\bm{d})-C(\bm{x}))\text{.}$$
    By Poisson summation, the inner sum equals
    \begin{align}
        &\sum_{\bm{m}\in\ZZ^n}\int_{\RR^n}w((\bm{y}+q_3\bm{d})/B)w(\bm{y}/B)e(g(\bm{y})+\alpha_2q_3\nabla Q(\bm{d})\cdot\bm{y}-\bm{m}\cdot\bm{y})\,d\bm{y}\nonumber\\
        &=B^n \sum_{\bm{m} \in \ZZ^n}\int_{\RR^n}w_{q_3\bm{d}/B}(\bm{t})e(g(B\bm{t})+B(\alpha_2q_3\nabla Q(\bm{d})-\bm{m})\cdot\bm{t})\,d\bm{t}\label{diffd}\text{,}
    \end{align}
    where $w_{\bm{k}}(t)=w(\bm{t}+\bm{k})w(\bm{t})$. We now use Lemma 10 from \cite{HB96} to bound the above oscillatory integrals. The condition of this lemma holds for the above integral with
    $$\lambda=B|\alpha_2 q_3\nabla Q(\bm{d})-\bm{m}|+O(B^3|\beta_3|)\text{.}$$
    Therefore, if $B|\alpha_2 q_3\nabla Q(\bm{d})-\bm{m}|\gg B^3|\beta_3|$, then we have
    $$\int_{\RR^n}w_{q_3\bm{d}/B}(\bm{t})e(g(B\bm{t})+B(\alpha_2q_3\nabla Q(\bm{d})-\bm{m})\cdot\bm{t})\,d\bm{t}\ll_A(B|\alpha_2 q_3\nabla Q(\bm{d})-\bm{m}|)^{-A}\text{.}$$
    It then follows that, if
    \begin{equation}\label{condond}
        \|\alpha_2q_3\nabla Q(\bm{d})\|\gg B^{-1+\varepsilon}(1+B^3|\beta_3|)
    \end{equation}
    where as usual $\|\cdot\|$ denotes the distance to the closest integer vector, then by choosing any $A>n/\varepsilon$ it follows that the inner sum in \eqref{diffd} is $O(1)$. Regardless of whether \eqref{condond} holds, the inner sum is $O(B^n)$. We therefore conclude that
    \begin{equation}\label{preshrink}|S(\underline{\alpha})|^2\ll q_3^nB^nN(B/q_3)\text{,}
    \end{equation}
    where
    $$N(T)=\#\left\{\bm{d}\ll T:\,\|\alpha_2q_3\nabla Q(\bm{d})\|\ll \frac{Tq_3B^\varepsilon(1+B^3|\beta_3|)}{B^{2}}\right\}\text{.}$$

    We now recall that Davenport's shrinking lemma~\cite[Lemma~12.6]{DavenportAnalyticMethods} implies that for any $B_0\leq B/q_3$ we have
    \begin{equation}\label{shrink}N(B/q_3)\ll\left(\frac{B}{q_3B_0}\right)^nN(B_0)\text{.}\end{equation}
    Now observe that
    $$\alpha_2q_3\nabla Q(\bm{d})=\frac{a'_2q_3\nabla Q(\bm{d})}{q_2}+\beta_2q_3\nabla Q(\bm{d})\text{.}$$
    Let $r=q/q_3$. Since $q$ is the least common multiple of $q_2$ and $q_3$ and $(a_3,a_2,q)=1$, a moment of thought shows that $r$ is the denominator of $a_2'q_3/q_2$ when it is written as a reduced fraction. It follows that $\|a_2'q_3\nabla Q(\bm{d})/q_2\|\geq 1/r$ unless $r\mid \nabla Q(\bm{d})$.

    Therefore, if we choose $B_0$ so that
    $$B_0\ll\min\left\{\frac{B^2}{qB^\varepsilon(1+B^3|\beta_3|)},\frac{1}{|\beta_2|q}\right\}$$
    then any $\bm{d}$ counted by $N(B_0)$ satisfies $r\mid\nabla Q(\bm{d})$. Indeed the first condition means that any such $\bm{d}$ satisfies $\|\alpha_2q_3\nabla Q(\bm{d})\|\ll\frac{1}{r}$, while the second implies that any such $\bm{d}$ satisfies $\|\beta_2q_3\nabla Q(\bm{d})\|\ll\frac{1}{r}$.

    If moreover we impose that
    $$B_0\ll\max\left\{\frac{q}{q_3},\frac{|\beta_2|qB^2}{q_3B^\varepsilon(1+B^3|\beta_3|)}\right\}$$
    then any $\bm{d}$ counted by $N(B_0)$ satisfies $|\nabla Q(\bm{d})|<r$ (and hence must equal $0$), or 
    \[\|\beta_2q_3\nabla Q(\bm{d})\|\gg \frac{B_0q_3B^\varepsilon(1+B^3|\beta_3|)}{B^{2}}\},
    \]
    which is a contradiction.
    Therefore, if
    $$B_0=\min\left\{\frac{B}{q_3},\frac{B^2}{qB^\varepsilon(1+B^3|\beta_3|)},\frac{1}{|\beta_2|q},\max\left\{\frac{q}{q_3},\frac{|\beta_2|qB^2}{q_3B^\varepsilon(1+B^3|\beta_3|)}\right\}\right\}$$
    then
    $$N(B_0)=\#\{\bm{d}\ll B_0:\nabla Q(\bm{d})=0\}\ll B_0^{n-\rk(Q)}\text{.}$$
    The result now follows from \eqref{preshrink} and \eqref{shrink}, using this choice of $B_0$.
\end{proof}
\section{Complete exponential sums: pointwise bounds}\label{sec:complete_exp_pw}
Let $q$ be a positive integer and $\bm{u},\bm{v}\in \ZZ^n$. In this section, we set out to examine the complete exponential sum 
\begin{equation}
    S_q(\bm{u},\bm{v})\coloneqq \sideset{}{'}\sum_{\underline{a}\pmod{q}}T_q(\underline{a}, \bm{u})\overline{T_q(\underline{a},\bm{v})},
\end{equation}
where as usual $\sideset{}{'}\sum$ means that we are only summing over residue classes $\underline{a}$ such that $\gcd(\underline{a},q)=1$, and $T_q(\au,\bm{u})$ was defined in \eqref{Eq: defi.T_q(u)}.

For a vector $\bm{z}=(\bm{x},\bm{y})\in \ZZ^n\times \ZZ^n$, it will be convenient to adapt the notation $F_3(\bm{x},\bm{y})=C(\bm{x})-C(\bm{y})$ and $F_2(\bm{x},\bm{y})=Q(\bm{x})-Q(\bm{y})$ from Section~\ref{Sec: Geometry}. In addition, put $\bm{c}=(\bm{u},-\bm{v})$, so that $\bm{c}\cdot\bm{z}=\bm{u}\cdot\bm{x}-\bm{v}\cdot\bm{y}$, and write $S_q(\bm{c})$ for $S_q(\bm{u},\bm{v})$. Similarly, we denote $a_3F_3(\bm{z})+a_2F_2(\bm{z})$ by $\underline{a}\cdot \underline{F}(\bm{z})$, so that we can compactly write 
\[
S_q(\bm{c})=\sideset{}{'}\sum_{\underline{a}\pmod{q}}\sum_{\bm{z}\pmod{q}}e_q(\underline{a}\cdot \underline{F}(\bm{z})-\bm{c}\cdot \bm{z}). 
\]

We begin by showing that they are multiplicative functions in $q$.

\begin{lemma} \label{lem:multiplicativiy}
 Let $q_1,q_2$ be coprime positive integers and $\bm{c}\in \ZZ^{2n}$. Then, 
 \[
 S_{q_1q_2}(\bm{c})=S_{q_1}(\bm{c})S_{q_2}(\bm{c}).
 \]
\end{lemma}
\begin{proof}
    Indeed, writing $\xb=\xb_1 q_2+\xb_2 q_1$ with $\xb_i$ running modulo $q_i$, a straightforward computation reveals that
\begin{equation*}
    T_{q_1q_2}(\underline{a},\bm{u})=T_{q_1}(a_3q_2^2,a_2q_2,\bm{u}) \cdot T_{q_2}(a_3q_1^2,a_2q_1, \bm{u}).
\end{equation*}
The lemma now follows upon summing over $a_3,a_2$.
\end{proof}
In view of the multiplicativity property above, we have essentially reduced the task of estimating $S_q(\bm{u},\bm{v})$ to prime power moduli $q=p^k$.

Before beginning our treatment of the exponential sums in earnest, we must introduce some more notation. Let $Y\subset \PP^{2n-1}_\QQ$ be the variety defined by $F_3(\bm{z})=F_2(\bm{z})=0$ and $\Ymodel\subset \PP^{2n-1}_{\ZZ}$ be the model defined by the same equations. Following the notation of Section~\ref{Sec: Geometry}, for a variety $\mathcal{Z}\subset \PP^{2n-1}_{\ZZ}$ we write $\mathcal{Z}^{\aff}$ for the corresponding affine cone in $\A^{2n}_\ZZ$ defined by the same equations. Given $\bm{c}\in \ZZ^{2n}$, we shall write $\Ymodel_{\bm{c}}$ for the variety inside $\PP^{2n-1}_{\ZZ}$ defined as the intersection of $\Ymodel$ with the hyperplane defined by $\bm{z}\cdot \bm{c}=0$. 

Suppose $q=p^k$ with $p$ a prime and $k\geq 1$. We will only be able to establish sharp estimates for $S_{p^k}(\bm{c})$ when $k=1,2$. To deal with cube-full moduli, we will consider averages of $S_q(\bm{c})$ in Section~\ref{sec:complete_exp_avg}. 

{\bf The case $k=1$:} To estimate $S_p(\bm{c})$ for a prime $p$, it is crucial to have a good understanding of the number of rational points of $\Ymodel$ and its hyperplane sections over finite fields. For this, the following result of Hooley~\cite{HooleyFqpoints} will be helpful, which relies on Deligne's resolution of the Riemann hypothesis over finite fields~\cite{DeligneWeilI}. 
\begin{theorem}\label{Th: Hooley.CompleteInt.Fq}
    Let $V\subset \PP^N$ be a complete intersection of dimension $d$ over a finite field $\FF_q$ and let $\delta$ be the dimension of its singular locus. Then,
    \[
    \#V(\FF_q)=\frac{q^{d+1}-1}{q-1}+O\left(q^{(d+1+\delta)/2}\right),
    \]
    where the implied constant only depends on $N$ and the multi-degree of $V$. 
\end{theorem}
Let us now assume that $q=p$ is a prime. Using orthogonality of characters, we obtain 
\begin{align*}
    S_p(\bm{c})&= \sum_{\bm{z}\pmod{p}}\sum_{\underline{a}\pmod{p}}e_p(\underline{a}\cdot \underline{F}(\bm{z})-\bm{c}\cdot \bm{z})- \sum_{\bm{z}\pmod{p}}e_p(-\bm{c}\cdot\bm{z})\\
    &= p^2\sum_{\substack{\bm{z}\pmod{p}\\ F_3(\bm{z})\equiv F_2(\bm{z})\equiv 0\pmod{p}}}e_p(-\bm{c}\cdot\bm{z})-p^{2n}\bm{1}_{\bm{c}\equiv \bm{0} \pmod{p}}
\end{align*}
In particular, if $p\mid \bm{c}$, then 
\begin{align}
    \begin{split}\label{Eq: Evaluate.Sp(0)}
    S_p(\bm{c})&=p^2\#\Ymodel^{\aff}(\FF_p)-p^{2n}\\
    & = p^2((p-1)\#\Ymodel(\FF_p)+1)-p^{2n}.
    \end{split}
\end{align}
Since $F_3$ and $F_2$ are both homogeneous, the conditions $F_3(\bm{z})\equiv F_2(\bm{z})\equiv 0 \pmod{p}$ are invariant under scaling by any $\lambda \in \FF_p^\times$. It is now routine to deduce that, if $p\nmid \bm{c}$, then 
\begin{align}
    \begin{split}\label{Eq: Evaluate.Sp(c)}
        S_p(\bm{c}) &= \frac{p^2}{p-1}\left(p\#\Ymodel^{\aff}_{\bm{c}}(\FF_p)-\#\Ymodel^{\aff}(\FF_p)\right)\\
        &= p^2\left(p\#\Ymodel_{\bm{c}}(\FF_p)-\#\Ymodel(\FF_p)+1\right).
    \end{split}
\end{align}
As $Y$ has at worst isolated singularities by Lemma~\ref{Le: X.isolatedSing}, the reduction $\Ymodel_p\coloneqq \Ymodel\times \Spec(\FF_p)$ also has at worst isolated singularities for $p\gg_\Ymodel 1$. By adjusting the implied constant in Hooley's Theorem~\ref{Th: Hooley.CompleteInt.Fq} if necessary, we deduce that 
\begin{equation}\label{Eq: Fp.points.X}
\#\Ymodel(\FF_p)=\frac{p^{2n-2}-1}{p-1}+O_\Ymodel\left(p^{n-1}\right),
\end{equation}
uniformly in $p$. Letting $\delta_p(\bm{c})$ be the dimension of the singular locus of $\Ymodel_{\bm{c}}\times \Spec(\FF_p)$, Theorem~\ref{Th: Hooley.CompleteInt.Fq} also implies 
\begin{equation}\label{Eq: Fp.points.Xc}
\#\Ymodel_{\bm{c}}(\FF_p)=\frac{p^{2n-3}-1}{p-1}+O\left( p^{n-3/2+\delta_p(\bm{c})/2}\right),
\end{equation}
uniformly in $p$ whenever $p\nmid \bm{c}$. 

Combining \eqref{Eq: Evaluate.Sp(c)} with \eqref{Eq: Fp.points.X} and \eqref{Eq: Fp.points.Xc}, we thus arrive at 
\begin{align}
    \begin{split}\label{Eq: Sp(c).FirstBound}
        S_p(\bm{c})&=p^2\left(p \left(\frac{p^{2n-3}-1}{p-1}+O\left(p^{n-3/2+\delta_p(\bm{c})/2}\right)\right)-\frac{p^{2n-2}-1}{p-1}+O\left(p^{n-1}\right)+1\right)\\
        & = O\left(p^{n+3/2+\delta_p(\bm{c})/2}\right),
    \end{split}
\end{align}
whenever $p\nmid \bm{c}$. In addition, when $p\mid \bm{c}$, then \eqref{Eq: Evaluate.Sp(0)} in conjunction with \eqref{Eq: Fp.points.X} implies that 
\begin{align}
    \begin{split}\label{Eq: Sp(0).FirstBound}
        S_p(\bm{c}) & = p^2(p-1)\left(\frac{p^{2n-2}}{p-1}+O\left(p^{n-1}\right)\right)-p^{2n}\\
        &= O\left(p^{n+2}\right).
    \end{split}
\end{align}
\begin{remark}At this point it might be useful to compare \eqref{Eq: Sp(c).FirstBound} with the expected size of $S_p(\bm{c})$. Our exponential sum $S_p(\bm{c})$ is defined by $2n+2$ variables and so the square-root cancellation heuristic suggests that typically $S_p(\bm{c})=O(p^{n+1})$. This agrees with the bound in \eqref{Eq: Sp(c).FirstBound} as long as $\delta_p(\bm{c})=-1$, which is to say that the reduction of $\Ymodel_{\bm{c}}$ modulo $p$ is smooth. Since $Y$ has at worst isolated singularities, this is indeed the case for generic $\bm{c}$ and $p$. Note that this is in contrast to the estimates obtained in \cite[Section~5]{HBP17}, where full square-root cancellation is never achieved.
\end{remark}
Let $\mathcal{Y}_0=\A^{2n}$ and $F^*\in \ZZ[x_1,\dots, x_n,y_1,\dots, y_n]$ be a form defining the dual variety $Y^*\subset \PP^{2n-1}$ of $Y$. In addition, we define $W\subset \PP^{2n-1}$ to  be the (possibly empty) locus of hyperplanes containing a singular point of $Y$. Note that $W$ is defined over $\QQ$, because the singular locus of $Y$ is defined over $\QQ$. If $Y$ is not smooth, it has isolated singularities, implying that $W$ is defined by a single form $G\in \ZZ[x_1,\dots, x_n, y_1,\dots, y_n]$. We then define $\mathcal{Y}_1\subset \A^{2n}_\ZZ$ to be the affine cone of $W\cup V(F^*)$. Recall the variety $Y_2\subset \PP^{2n-1}$ introduced in Section~\ref{Sec: Geometry}. As $Y$ is defined over $\QQ$, so is $Y_2$ and hence we may take a model $\mathcal{Y}_2\subset \A^{2n}_{\ZZ}$ of its affine cone contained in $\mathcal{Y}_1$. In particular, if $p\gg_{\mathcal{Y}_1,\mathcal{Y}_2}1$ and $p\nmid\bm{c}$, then $\Ymodel_{\bm{c}}\times \Spec(\FF_p)$ 
\begin{enumerate}
    \item is smooth if and only if $\bm{c}\in (\mathcal{Y}_0\setminus \mathcal{Y}_1)(\FF_p)$,
    \item has isolated singularities if and only if $\bm{c}\in (\mathcal{Y}_1\setminus \mathcal{Y}_2)(\FF_p)$  and
    \item has a singular locus of dimension at least 1 if $\bm{c}\in \mathcal{Y}_2(\FF_p)$ and $p\nmid \bm{c}$. 
\end{enumerate}
By setting $\mathcal{Y}_3=\emptyset$, we thus have a chain of inclusions $\A^{2n}_\ZZ=\mathcal{Y}_0\supset \mathcal{Y}_1\supset \mathcal{Y}_2\supset\mathcal{Y}_3=\emptyset$. Here we follow the convention that the affine cone over the empty set is $\{\bm{0}\}$, so that $\mathcal{Y}_2$ always contains $\bm{0}$.

By a result of Zak~\cite{ZakTangencies},  the dimension of the singular locus of a complete intersection increases at most by 1 when taking a hyperplane section. In particular, for $p\gg 1$, we always have $\delta_p(\bm{c})\leq 1$, because $Y$ has at worst isolated singularities. By adjusting the implied constants in \eqref{Eq: Sp(c).FirstBound} and \eqref{Eq: Sp(0).FirstBound} if necessary, we have thus shown the following result. 
\begin{proposition}\label{Prop: Sp(c)}
    There exists a constant $C=C(\Ymodel, \mathcal{Y}_1,\mathcal{Y}_2)>0$ such that for any prime $p\in \ZZ_{>0}$ and any $\bm{c}\in \ZZ^{2n}$ whose reduction modulo $p$ lies in $(\mathcal{Y}_i\setminus \mathcal{Y}_{i+1})(\ZZ/p\ZZ)$ for $0\leq i \leq 2$, we have  
    \[
    |S_p(\bm{c})|\leq Cp^{n+1+i/2}.
    \]
\end{proposition}

{\bf The case $k=2$:} 
Let us assume that $p>3$ is such that (1), (2) and (3) hold. 
Making the change of variables $\bm{z}=\bm{z}_1+p\bm{z}_2$, where $\bm{z}_1,\bm{z}_2\in (\ZZ/p\ZZ)^{2n}$, we obtain 
\begin{align*}
    S_{p^2}(\bm{c})&= \sideset{}{'}\sum_{\underline{a}\pmod{p^2}}\sum_{\bm{z}_1 \pmod{p}}e_{p^2}(\underline{a}\cdot \underline{F}(\bm{z}_1)-\bm{c}\cdot \bm{z}_1)\sum_{\bm{z}_2\pmod{p}}e_p((\underline{a}\cdot \nabla \underline{F}(\bm{z}_1)-\bm{c})\cdot \bm{z}_2)\\
    &= p^{2n} \sideset{}{'}\sum_{\underline{a}\pmod{p^2}}\sum_{\substack{\bm{z}_1\pmod{p} \\ a_3\nabla F_3(\bm{z}_1)+a_2\nabla F_2(\bm{z}_1)\equiv \bm{c}\pmod{p}}}e_{p^2}(\underline{a}\cdot \underline{F}(\bm{z}_1)-\bm{c}\cdot\bm{z}_1).
\end{align*}
In addition, we can write $\underline{a}=\underline{a}_1+p\underline{a}_2$, where $\underline{a}_1,\underline{a}_2\in (\ZZ/p\ZZ)^2$. We then have $\gcd(\underline{a},p)=1$ if and only if $\gcd(\underline{a}_1,p)=1$. In particular, $\underline{a}_2$ runs over a full set of residues modulo $p$. We can thus bring the sum over $\underline{a}_2$ inside, execute it and take absolute values to obtain 
\begin{equation}\label{Eq: p^2.Pointcount}
|S_{p^2}(\bm{c})|\leq p^{2n+2} \rho_p(\bm{c}),    
\end{equation}
where $\rho_p(\bm{c})$ counts the number of elements of 
\[
\Xi_p(\bm{c})\coloneqq \left\{ (\underline{a},\bm{z})\in (\ZZ/p\ZZ)^{2+2n} \colon \begin{array}{l} 
     F_3(\bm{z})\equiv F_2(\bm{z})\equiv 0 \pmod{p}, \gcd(\underline{a},p)=1\\
     a_3\nabla F_3(\bm{z})+a_2\nabla F_2(\bm{z})\equiv \bm{c}\pmod{p}        
\end{array}\right\}.
\]
Suppose that $(\underline{a},\bm{z})$ is counted by $\rho_p(\bm{c})$. Then using the Euler identity and taking inner products, we obtain $\bm{c}\cdot \bm{z}\equiv 0 \pmod{p}$. Furthermore, $a_3\nabla F_3(\bm{z})+a_2\nabla F_2(\bm{z})\equiv \bm{c} \pmod{p}$ evidently implies that $\rk (\nabla F_3(\bm{z}), \nabla F_2(\bm{z}), \bm{c})\leq 2$. Therefore, $\bm{z}$ must belong to the affine cone of the singular locus of $\Ymodel_{\bm{c}} \times \Spec (\FF_p)$. In particular, (1) implies that $S_{p^2}(\bm{c})=0$ unless $\bm{c}\in \mathcal{Y}_1(\FF_p)$. 

If we assume that $(\underline{a},\bm{z})\in \Xi_p(\bm{c})$, then the pair $\underline{a}$ is determined uniquely by $\bm{c}$ unless $\rk(\nabla F_3(\bm{z}), \nabla F_2(\bm{z}))\leq 1$. Note that if both of $\nabla F_3(\bm{z})$ and $\nabla F_2(\bm{z})$ vanish, then we must have $\bm{z}\equiv \bm{0} \pmod{p}$ since any nonzero block would produce a singular point of the reduction of $X$ modulo $p$, which is smooth for $p\gg 1$. Estimating the number of $\underline{a}$ trivially, shows that the contribution from this case is $O(p^2)$. 

Next assume that $\rk(\nabla F_3(\bm{z}), \nabla F_2(\bm{z}))=1$. Regardless of $\bm{c}$, for a given $\bm{z}$ and $\bm{c}$ the number of $\underline{a}$ such that $a_3\nabla F_3(\bm{z})+a_2\nabla F_2(\bm{z})\equiv \bm{c} \pmod{p}$ is then $O(p)$. In addition, $\rk(\nabla F_3(\bm{z}),\nabla F_2(\bm{z}))\leq 1$ implies that $\bm{z}$ belongs to the affine cone of the Birch singular locus defined in \eqref{Eq: Defi.BirchLocus}, which has dimension at most 0 by Lemma~\ref{Le: Birch.0.dim}. Since the degree of the Birch singular locus is absolutely bounded in terms of $n$, the Lang--Weil estimate implies that there are $O(p)$ available such $\bm{z}$. The contribution from this case is thus again $O(p^2)$. Note that this also deals with $\rho_p(\bm{c})$ in the case $\bm{c}\equiv \bm{0} \pmod{p}$, since then $(\underline{a},\bm{z})\in \Xi_p(\bm{c})$ implies $\rk(\nabla F_3(\bm{z}), \nabla F_2(\bm{z}))\leq 1$. 

Finally, we have to treat the contribution from the case $\rk(\nabla F_3(\bm{z}), \nabla F_2(\bm{z}))=2$ under the assumption that $p\nmid \bm{c}$. We have already observed that in this case $\underline{a}$ is uniquely determined by $\bm{z}$ and that $\bm{z}$ belongs to the affine cone of the singular locus of $\Ymodel_{\bm{c}}\times \Spec(\FF_p)$. By the aforementioned result of Zak, the dimension of the singular locus is at most 1 and hence its affine cone has dimension at most 2. The Lang--Weil estimate thus shows that the contribution to $\rho_p(\bm{c})$ from this case is again $O(p^2)$. To sum up, for $p\gg 1$, we have shown that 
\[
\rho_p(\bm{c}) = \begin{cases}
    0 &\text{if }\bm{c}\in (\mathcal{Y}_0\setminus \mathcal{Y}_1)(\FF_p) \\
    O(p^{2}) &\text{if }\bm{c}\in \mathcal{Y}_1(\FF_p).
\end{cases}
\]
Combining this with \eqref{Eq: p^2.Pointcount} and absorbing small primes into the implied constant yields the next result.
\begin{proposition}\label{Prop: Sp^2}
    There exists a constant $C=C(\Ymodel,\mathcal{Y}_1)>0$ such that for every prime $p$ and every $\bm{c}\in \ZZ^{2n}$ we have 
    \[
    |S_{p^2}(\bm{c})|\leq C p^{2n+2+2\kappa},
    \]
    where 
    \[
    \kappa = \begin{cases}
        0 & \text{if }\bm{c}\in (\mathcal{Y}_0\setminus \mathcal{Y}_1)(\FF_p),\\
        1 &\text{if }\bm{c}\in \mathcal{Y}_1(\FF_p). 
    \end{cases}
    \]
\end{proposition}
Given a positive cube-free integer $q$, let us denote by $q_1$ the square-free part of $q$, so that we may write $q=q_1q_2$, where $p\mid q_2$ if and only if $p^2\mid q_2$ for any prime $p$. Given $\bm{c}\in \ZZ^{2n}$, let us further write $q_1=r_0r_1r_2$ and $q_2=s_0^2s_1^2$, where $\bm{c}$ satisfies 
\[
\bm{c}\pmod{p}\in \mathcal{Y}_i(\ZZ/p\ZZ)\setminus \mathcal{Y}_{i+1}(\ZZ/p\ZZ)
\]
for every prime $p\mid r_i$ and $i=0,1,2$. Similarly, $s_1$ is the product of all primes $p$ such that $p^2\mid q$ and $\bm{c}\pmod{p}\in \mathcal{Y}_1$. The modulus $s_0$ is the product of the remaining primes $p$ such that $p^2\mid q$. 
We may now combine our findings for the cases $k=1$ and $k=2$. The following result is an immediate consequence of Propositions~\ref{Prop: Sp(c)} and \ref{Prop: Sp^2} together with the multiplicativity property from Lemma~\ref{lem:multiplicativiy}.
\begin{corollary}\label{cor:cubefreebound}
    There exists a constant $C=C(\Ymodel,\mathcal{Y}_1,\mathcal{Y}_2)>0$ such that for any $q\in \ZZ_{\geq 1}$ cube-free and any $\bm{c}\in \ZZ^{2n}$ we have 
    \[
    |S_q(\bm{c})|\leq C^{\omega(q)}q^{n+1}r_1^{1/2}r_2s_1^2, 
    \]
    where $\omega(q)$ denotes the number of distinct primes dividing $q$.
\end{corollary}

\section{Complete exponential sums: averages over cube-full moduli}\label{sec:complete_exp_avg}

In this section we are studying averages of $S_r(\bm{c})$ over cube-full moduli. Let $\bm{c}_0\in \RR^{2n}$, $V>0$ and $r\in \NN$ be cube-full. Our goal is to estimate  
\begin{equation}\label{Eq: Defi.Sigma_q(V)}
\Sigma_r(V)=\Sigma_r(V,\bm{c}_0)=\sum_{\substack{\bm{c}\in\ZZ^{2n}\\ |\bm{c}-\bm{c}_0|<V}}|S_r(\bm{c})|.
\end{equation}
By Lemma~\ref{Le: Replace.Cubic.smooth}, we know that there exists a linear form $L\in \ZZ[x_1,\dots, x_{2n}]$ such that $F_3+LF_2$ is non-singular. If we consider the exponential sum
\[
S_r(\bm{c})= \sum_{\bm{x} \pmod{r}}\sideset{}{'}\sum_{\underline{a}\pmod{r}}e_r(a_3F_3(\bm{x})+a_2F_2(\bm{x})-\bm{c}\cdot \bm{x}),
\]
then we can apply the unimodular change of variables $a_3\mapsto a_3, a_2\mapsto a_2+a_3L(\bm{x})$ to obtain 
\[
S_r(\bm{c})= \sum_{\bm{x} \pmod{r}}\sideset{}{'}\sum_{\underline{a} \pmod{r}}e_r(a_3(F_3(\bm{x})+L(\bm{x})F_2(\bm{x}))+a_2F_2(\bm{x})-\bm{c}\cdot \bm{x}).
\]
In this section put $F_3'=F_3+LF_2$ and $\underline{F}'=(F_3',F_2)$. Thus we may work with the non-singular cubic $F_3'$ in $S_r(\bm{c})$.

Since we assume that $r$ is cube-full, we can uniquely write $r=c^2d$, where $d$ is square-free and $d\mid c$. Given $\underline{a}\in (\ZZ/d\ZZ)^2$ and $\bm{x}\in \ZZ^{2n}$, we define 
\[
N_d(\underline{a},\bm{x})\coloneqq \#\{\bm{y}\in (\ZZ/d\ZZ)^{2n}\colon (a_3H_{F_3'}(\bm{x})+a_2M)\bm{y}\equiv \bm{0}\pmod{d}\},
\]
where $M$ is the matrix underlying $F_2$, so that $\nabla F_2(\bm{x})=M\bm{x}$, and $H_{F_3'}$ the Hessian associated to $F_3'$ formed by the second partial derivatives of $F_3'$. As $F_2(\bm{x},\bm{y})=Q(\bm{x})-Q(\bm{y})$, it follows from Lemma~\ref{Le: X.isolatedSing} that $\rk(M)\geq 2n-2$. 

We begin with an estimate for $S_r(\bm{c})$. 
\begin{lemma}\label{Le: Stat.Phase.Sq(c)}
    We have 
    \[
    |S_r(\bm{c})|\leq r^{n+1}d\sideset{}{'}\sum_{\underline{a} \pmod{c}}\sum_{\substack{\bm{x} \pmod{c} \\ \underline{F}'(\bm{x})\equiv \bm{0} \pmod{c} \\ \nabla (\underline{a}\cdot \underline{F}')(\bm{x})\equiv \bm{c} \pmod{c} }}N_d(\underline{a},\bm{x})^{1/2},
    \]
    where $\underline{a}\cdot \underline{F}'=a_3F_3'+a_2F_2$. 
\end{lemma}
\begin{proof}
    We first write the variable $\underline{a}$ as $\underline{a'}+cd\underline{a''}$, where $\underline{a'}$ is defined modulo $cd$ and $\underline{a''}$ is defined modulo $c$. Executing the sum over $\underline{a''}$ yields
    $$S_r(\bm{c})=c^2\sideset{}{'}\sum_{\underline{a} \pmod{cd}}\sum_{\substack{\bm{x} \pmod{c^2d} \\ \underline{F}'(\bm{x})\equiv \bm{0} \pmod{c} }}e_r(\underline{a}\cdot\underline{F}'(\bm{x})-\bm{c}\cdot\bm{x})\text{.}$$
    Now write $\bm{x}=\bm{y}+cd\bm{z}$, with $\bm{y}$ defined modulo $cd$ and $\bm{z}$ defined modulo $c$. Using that $$\underline{F}'(\bm{x})\equiv \underline{F}'(\bm{y})+cd\nabla\underline{F}'(\bm{y})\cdot\bm{z}\pmod{c^2d}$$
    and executing the sum over $\bm{z}$, while renaming $\bm{y}$ back to $\bm{x}$, we obtain
    $$S_r(\bm{c})=c^{2n+2}\sideset{}{'}\sum_{\underline{a} \pmod{cd}}\sum_{\substack{\bm{x} \pmod{cd} \\ \underline{F}'(\bm{x})\equiv \bm{0} \pmod{c} \\ \underline{a}\cdot\nabla \underline{F}'(\bm{x})\equiv\bm{c}\pmod{c}}}e_r(\underline{a}\cdot\underline{F}'(\bm{x})-\bm{c}\cdot\bm{x})\text{.}$$
    We now replace $\bm{x}$ by $\bm{x}+c\bm{y}$, where $\bm{x}$ is defined modulo $c$ and $\bm{y}$ is defined modulo $d$. Since $d\mid c$, the terms of order $3$ and higher in the Taylor expansion of $\underline{F}'(\bm{x}+c\bm{y})$ vanish modulo $c^2d$. The inner sum then becomes an exponential sum modulo $d$ with a quadratic phase, with matrix $a_3H_{F_3'}(\bm{x})+a_2M$. Standard estimates for these exponential sums then give
    $$|S_r(\bm{c})|\leq c^{2n+2}d^n\sideset{}{'}\sum_{\underline{a} \pmod{cd}}\sum_{\substack{\bm{x} \pmod{c} \\ \underline{F}'(\bm{x})\equiv \bm{0} \pmod{c} \\ \underline{a}\cdot\nabla \underline{F}'(\bm{x})\equiv\bm{c}\pmod{c}}}N_d(\underline{a},\bm{x})^{1/2}\text{.}$$
    We finally observe that the conditions on $\underline{a}$ and $\bm{x}$ on the above sum only depend on $\underline{a}$ and $\bm{x}$ modulo $c$, and, for any choice of $\bm{x}$, each valid $\underline{a}$ lifts to $d^2$ valid $\underline{a}$'s modulo $cd$. It follows that
    $$|S_r(\bm{c})|\leq c^{2n+2}d^{n+2}\sideset{}{'}\sum_{\underline{a} \pmod{c}}\sum_{\substack{\bm{x} \pmod{c} \\ \underline{F}'(\bm{x})\equiv \bm{0} \pmod{c} \\ \underline{a}\cdot\nabla \underline{F}'(\bm{x})\equiv\bm{c}\pmod{c}}}N_d(\underline{a},\bm{x})^{1/2}\text{,}$$
    as desired.
\end{proof}
Before continuing with our analysis of $\Sigma_r(V)$, let us collect some estimates for $N_d(\underline{a},\bm{x})$.
\begin{lemma}\label{Le: Estimate.N_d(a,x)}
    Let $d\in \NN$ be square-free and $\bm{x}\in (\ZZ/d\ZZ)^{2n}$. Suppose that  $\underline{a}\in (\ZZ/d\ZZ)^{2}$ satisfies $\gcd(\underline{a},d)=1$. Then \[
    N_d(\underline{a}, \bm{x})\ll d^2\]
    if $d\mid a_3$ and
\[\sideset{}{'}\sum_{\underline{a} \pmod{d}}\sum_{\substack{\bm{x} \pmod{d} \\ \underline{F}'(\bm{x})\equiv \bm{0}\pmod{d}}}N_d(\au,\bm{x}) \ll d^{2n+2+\varepsilon}.\]
\end{lemma}
\begin{proof}
    By the Chinese remainder theorem, it suffices to prove the result when $d=p$ is a prime.
    If $p\mid a_3$, then $N_p(\underline{a},\bm{x})$ counts solutions $\bm{y}$ to $M\bm{y}\equiv\bm{0}\pmod{p}$. The first part of the result then follows from the fact (recorded before Lemma \ref{Le: Stat.Phase.Sq(c)}) that $M$ has rank at least $2n-2$.

    For the second part, we observe that
    $$\sideset{}{'}\sum_{\underline{a} \pmod{p}}\sum_{\substack{\bm{x} \pmod{p} \\ \underline{F}'(\bm{x})\equiv \bm{0}\pmod{p}}}N_p(\underline{a},\bm{x})$$
    counts triples $(\underline{a},\bm{x},\bm{y})$ modulo $p$ such that
    $$a_3H_{F_3'}(\bm{x})\bm{y}+a_2H_{F_2}(\bm{x})\bm{y}\equiv\bm{0}\pmod{p}\text{.}$$
    In particular, the above condition implies that
    \begin{equation}\label{rk<=1}\rk\begin{pmatrix}H_{F_3'}(\bm{x})\bm{y}\\H_{F_2}(\bm{x})\bm{y}\end{pmatrix}\leq1\text{.}
    \end{equation}
    Conversely, given $\bm{x}\neq\bm{0}$ satisfying \eqref{rk<=1}, the number of triples $(\underline{a},\bm{x},\bm{y})$ counted by our sum is at most $p$. Since the rank in \eqref{rk<=1} can only be $0$ for $\bm{x}=\bm{0}$ and taking into account are $O(p^{2+2n})$ vectors $(\underline{a},\bm{y})$ associated to $\bm{0}$, it follows that

    \begin{equation}\label{sb}\sideset{}{'}\sum_{\underline{a} \pmod{p}}\sum_{\substack{\bm{x} \pmod{p} \\ \underline{F}'(\bm{x})\equiv \bm{0}\pmod{p}}}N_p(\underline{a},\bm{x})\ll p\#\left\{(\bm{x},\bm{y})\pmod{d}:\rk\begin{pmatrix}H_{F_3'}(\bm{x})\bm{y}\\H_{F_2}(\bm{x})\bm{y}\end{pmatrix}\leq1\text{, }\underline{F}'(\bm{x})=\underline{0}\right\},
    \end{equation}
    up to an acceptable error of $O(p^{2n+2})$.
    Denote by $H\subseteq\A^{2n}\times\A^{2n}$ the variety defined by \eqref{rk<=1} and $F_3'=F_2=0$. We consider the intersection $H\cap\Delta$ with the diagonal in $\A^{2n}\times\A^{2n}$. This variety is defined by the equations $\underline{F}'(\bm{x})=\bm{0}$ and $\rk\begin{pmatrix}H_{F_3'}(\bm{x})\bm{x}\\H_{F_2}(\bm{x})\bm{x}\end{pmatrix}\leq1$. By Euler's identities, the latter condition yields
    $$\rk\begin{pmatrix}2\nabla F_3'(\bm{x})\\\nabla F_2(\bm{x})\end{pmatrix}\leq1$$. By the Jacobian criterion, this condition implies that $\bm{x}$ is a lift in $\A^{2n}$ of a singular point in $Y=V(F_3',F_2)$. By Lemma \ref{Le: X.isolatedSing}, we deduce that $\dim(H\cap \Delta)\leq 1$.

    On the other hand,
    $$\dim(H\cap\Delta)\geq \dim H+\dim(\Delta)-4n=\dim H- 2n\text{,}$$
    whence $\dim H\leq2n+1$.

    It now follows that there exists a constant $C$ such that, for any prime $p$, we have $\#H(\FF_p)\leq Cp^{2n+1}$ and the result follows from \eqref{sb}.
\end{proof}
For $e\in \NN$, let us define
\[
\Lambda_e=\{\bm{x}\in \ZZ^{2n}\colon M\bm{x}\equiv 0 \pmod{e}\}.
\]
It is easy to see that $\Lambda_e$ is a lattice of rank $2n$ and $\disc(\Lambda_e)\asymp_M e^{\rk(M)}$. 

\begin{lemma}\label{Le: Points.on.VarietyandLattice}
    Let $Z\subset \A^{2n}$ be a variety of dimension $r$ defined over $\ZZ$ and $T\geq e$. If $r\geq 2n-\rho$, then
    \[
    \#\{\bm{z}\in Z(\ZZ)\cap \Lambda_e\colon |\bm{z}|\leq T\}\ll_{M,Z} T^{2n-\rho}\left(\frac{T}{e}\right)^{r-(2n-\rho)},
    \]
    where $\rho=\rk M$.
\end{lemma}
\begin{proof}
By writing $Z$ as the union of its irreducible components, it suffices to prove the result when $Z$ is irreducible.

Let $L$ be the Smith normal form of $M$, so that there exist unimodular matrices $A,B\in \GL_{2n}(\ZZ)$ satisfying $M=ALB$. The condition $M\bm{x}\equiv0\pmod{e}$ then translates into $LB\bm{x}\equiv0\pmod{e}$. Any $\bm{x}\in \ZZ^{2n}$ with $|\bm{x}|\leq T$ satisfies $|B\bm{x}|\ll_B T$. In particular, if we set
    $$\Lambda_e'=\{\bm{x}\in\ZZ^{2n}:L\bm{x}\equiv0\pmod{e}\}\text{,}$$
    then applying the change of variables $\bm{x}\mapsto B\bm{x}$ renders it sufficient to prove the statement for $\Lambda'_e$ instead of $\Lambda_e$ and for the image of $Z$ under this transformation, which we continue to denote by $Z$. 

    Let
    $$L=\begin{pmatrix}
d_1 & 0 & \cdots & 0 \\
0 & d_2 & \cdots & 0 \\
\vdots & \vdots & \ddots & \vdots \\
0 & 0 & \cdots & d_{2n}
\end{pmatrix},
$$
so that $d_j=0$ for $\rho<j\leq 2n$. It then follows that
$$\Lambda_e'=\{(x_1,\ldots,x_{2n}):e_j\mid x_j\text{ for }1\leq j\leq2n\}\text{,}$$
where $e_j=\frac{e}{\gcd(e,d_j)}$.
For $1\leq j\leq\rho$ we have $d_j\neq0$ and hence $e_j\asymp e$. For $\rho<j\leq 2n$ we have $\gcd(e,d_j)=e$ and hence $e_j\asymp 1$. 

With these new coordinates, consider the morphism $\psi:Z\to\A^{2n-\rho}$ given by
$$(x_1,\ldots,x_{2n})\mapsto(x_{\rho+1},\ldots,x_{2n})\text{.}$$
Let $W=\psi(Z)$ denote the image and let $R=\dim(W)$. Then irreducibility of $Z$ implies irreducibility of $W$. In particular, $R\leq r$ and the generic fibre of $\psi$ has dimension $r-R$.

For each $s$, denote by $W_s$ the locus of those $\bm{y}\in\A^{2n-\rho}$ for which the fibre of $\psi$ above $\bm{y}$ has dimension $s$. Note that we must have $r-R\leq s \leq r$ and $\dim(W_s)\leq r-s$ for each such $s$. We will estimate, for each $s$, the number of $\bm{z}\in Z(\ZZ)\cap\Lambda_e'$ with $|\bm{z}|\leq T$ for which $\psi(\bm{z})\in W_s$.

For such $\bm{z}$, the point $\psi(\bm{z})$ takes at most $O(T^{\min(2n-\rho,\dim(W_s))})=O(T^{\min(2n-\rho,r-s)})$ different values. For each such value $\bm{y}$, points of height at most $T$ on the fibre of $\psi$ over $\bm{y}$ are of the form
$$(e_1z_1,\ldots,e_{\rho}z_{\rho},\bm{y})$$
with $|z_i|\leq T/e_i\ll T/e$. We are then interested in counting points of height at most $O(T/e)$ on a variety of fixed dimension $s$ and bounded degree, whence the number of such points is $O((T/e)^s)$. Splitting the minimum at $s=r-(2n-\rho)$ and using $T\geq e \geq 1$, in total  we obtain
$$O\left(T^{2n-\rho}(T/e)^{r-(2n-\rho)}\right)$$
points of interest $\bm{z}$ for which $\psi(\bm{z})\in W_s$, which is sufficient. 
\end{proof}
We will also work with the quantity 
\begin{equation}\label{Eq: Defi.Mm(x)}
M_m(\bm{x})=\#\{\bm{y}\in (\ZZ/m\ZZ)^{2n}\colon H_{F_3'}(\bm{x})\bm{y}\equiv \bm{0}\pmod{m}\}
\end{equation}
for $m\in \NN$ and $\bm{x}\in \ZZ^{2n}$. 
\begin{lemma}\label{Le: M_m.Average}
    Let $e\in \NN$. For $R\geq 1$, we have 
    \[
    \sum_{\substack{\bm{s}\in \Lambda_e \\ |\bm{s}|\leq R}}M_m(\bm{s})^{1/2} \ll m^{n}\left(1+ \frac{R^3}{m}+e^2\left(\frac{R^3}{e^2m}\right)^n\right).
    \]
\end{lemma}
\begin{proof}
    First, assume that $R\geq m$. In this case we use the trivial estimate $M_m(\bm{x})\leq m^{2n}$ and 
    \[
    \#\left\{\bm{s}\in \ZZ^{2n}\colon \begin{array}{c}
        |\bm{s}|\leq R\\
         M\bm{s}\equiv 0 \pmod{e} 
    \end{array}\right\} \ll R^{2n- \rk(M)}(1+R/e)^{\rk(M)}
    \]
    which is an easy consequence of using the Smith Normal form of $M$ as in the first paragraph of the proof of Lemma~\ref{Le: Points.on.VarietyandLattice}. Since $\rk(M)\geq 2n-2$, this gives 
    \[
    \sum_{\substack{|\bm{s}|\leq R \\ M\bm{s}\equiv \bm{0}\pmod{e}}}M_m(\bm{s})^{1/2} \ll m^nR^2(1+R/e)^{2n-2}\ll m^n\left(1+ \frac{R^3}{m}+e^2\left(\frac{R^3}{e^2m}\right)^n\right)
    \]
    as claimed. 

    Next, we assume that $e<R\leq m$. Arguing as in the proof of \cite[Lemma 13]{HB09}, we have 
    \[
    M_m(\bm{s})\ll R^{2n}\left(\frac{m}{R}\right)^{2n-r(\bm{s})},
    \]
    where we have temporarily written $r(\bm{s})=\rk(H_{F_3'}(\bm{s}))$. It follows that 
    \begin{equation}\label{Eq: AAAA}
    \sum_{\substack{\bm{s}\in \Lambda_e \\ |\bm{s}|\leq R}}M_m(\bm{s})^{1/2}\ll m^n \sum_{r=0}^{2n}\left(\frac{R}{m}\right)^{r/2}\sum_{\substack{\bm{s}\in \Lambda_e \\ r(\bm{s})=r\\ |\bm{s}|\leq R}}1.
    \end{equation}
    As we assume that $F_3'$ is non-singular, by \cite[Lemma 2]{HB10variables} the variety 
    \[
    Z_r=\{\bm{z}\in \A^{2n}\colon r(\bm{z})\leq r\}
    \]
    has dimension at most $r$ for any $0\leq r \leq 2n$. Since $\rank(M)\geq 2n-2$, we can apply Lemma~\ref{Le: Points.on.VarietyandLattice} for $r\geq 2$ to obtain 
    \begin{align}
    \begin{split}\label{Eq: BBBB}
    \sum_{r=2}^{2n} \left(\frac{R}{m}\right)^{r/2}\sum_{\substack{\bm{s}\in\Lambda_e \\ r(\bm{s})=r \\ |\bm{s}|\leq R}}1 &\ll \sum_{r=2}^{2n}\left(\frac{R}{m}\right)^{r/2}R^{2n-\rho}\left(\frac{R}{e}\right)^{r-(2n-\rho)}\\
        & \ll e^2 \sum_{r=2}^{2n}\left(\frac{R^3}{me^2}\right)^{r/2}\\
        & \ll \frac{R^3}{m}+e^2\left(\frac{R^3}{me^2}\right)^n.
        \end{split}
    \end{align}
    When $r\in \{0,1\}$, we simply use the Schwartz--Zippel bound and forget that $\bm{s}$ belongs to $\Lambda_e$. This gives the contribution 
    \begin{equation}\label{Eq: CCCC}
    \sum_{r=0}^1 \left(\frac{R}{m}\right)^{r/2}\sum_{\substack{\bm{s}\in \ZZ^{2n} \\r(\bm{s})=r \\ |\bm{s}|\leq R}}1 \ll 1 + \left(\frac{R^3}{m}\right)^{1/2}.
    \end{equation}
    Inserting \eqref{Eq: BBBB} and \eqref{Eq: CCCC} into \eqref{Eq: AAAA} yields that the quantity to be estimated is 
    \begin{align*}
        \ll m^n\left(1 + \left(\frac{R^3}{m}\right)^{1/2}+ \frac{R^3}{m}+ e^2\left(\frac{R^3}{me^2}\right)^n\right) \ll m^n\left(1+\frac{R^3}{m}+e^2\left(\frac{R^3}{me^2}\right)^n\right),
    \end{align*}
    where we used that $A\leq 1+A^2$ for any $A>0$. 

    It remains to treat the case $R\leq e,m$. In this case, using the Smith normal form of $M$ as in the proof of Lemma~\ref{Le: Points.on.VarietyandLattice} implies that the number of $\bm{s}\in \Lambda_e$ with $|\bm{s}|\leq R$ is $O(R^{2n-\rho})=O(R^2)$. Note that \eqref{Eq: AAAA} is still valid in the case under consideration, as its deduction in the proof \cite[Lemma 13]{HB09} only used $R\ll m$. We can now estimate the contribution from $r\in \{0,1\}$ as in \eqref{Eq: CCCC}. For $r\geq 2$, we simply use that the number of $\bm{s}$ is $O(R^2)$ and that $(R/m)^{r/2} \leq R/m$ since $R\leq m$. We obtain an overall contribution of 
    \[
    m^n(1+(R^3/m)^{1/2}+R^3/m)\ll m^n(1+R^3/m +e^2(R^3/e^2m)^n),
    \]
    which is again satisfactory.
\end{proof}
For $e\mid c$, let 
\begin{equation}\label{Eq: Defi.S_r,e(V)}
\mathcal{S}_{r,e}(V) = \sideset{}{'}\sum_{\substack{\underline{a}\pmod{c} \\ (a_3,c)=e}}\sum_{\substack{\bm{x} \pmod{c} \\ \underline{F}'(\bm{x})\equiv \bm{0}\pmod{c}}}N_d(\underline{a},\bm{x})^{1/2}\sum_{\substack{|\bm{c}-\bm{c}_0|<V \\ \nabla(\underline{a}\cdot \underline{F}')(\bm{x})\equiv \bm{c} \pmod{c}}}1.
\end{equation}
\begin{lemma}\label{Le: Main.Estimate.S_r,e(V)}
    We have 
    \[
    \mathcal{S}_{r,e}(V) \ll c^{2+\varepsilon} (V+r^{1/3})^{2n}.
    \]
\end{lemma}
\begin{proof}
    Let us first consider the case $c<V$. Here we use the estimate 
    \[
    \#\{\bm{c}\in \ZZ^{2n} \colon |\bm{c}-\bm{c}_0|<V , \bm{c}\equiv \bm{d} \pmod{c}\} \ll (1+V/c)^{2n}\ll (V/c)^{2n}
    \]
    that holds uniformly for any $\bm{c}_0\in \RR^{2n}$ and $\bm{d} \in (\ZZ/c\ZZ)^{2n}$. In particular, we obtain 
    \begin{align*}
    \mathcal{S}_{r,e}(V) &\ll (V/c)^{2n}\sideset{}{'}\sum_{\substack{\underline{a} \pmod{c} \\ (a_3,c)=e}}\sum_{\substack{\bm{x} \pmod{c} \\ \underline{F}'(\bm{x})\equiv \bm{0}\pmod{c}}}N_d(\underline{a},\bm{x})^{1/2} \\
    & \leq V^{2n}c^2  /d^{2n+2}\sideset{}{'}\sum_{\underline{a} \pmod{d}}\sum_{\substack{\bm{x} \pmod{d} \\ \underline{F}'(\bm{x})\equiv \bm{0}\pmod{d}}}N_d(\underline{a},\bm{x})^{1/2}.
    \end{align*}
    An application of Cauchy--Schwarz and the Lang--Weil estimate gives 
    \begin{align}
        \begin{split}\label{Eq: ayayayay}
    \sideset{}{'}\sum_{\underline{a} \pmod{d}}\sum_{\substack{\bm{x} \pmod{d} \\ \underline{F}'(\bm{x})\equiv \bm{0}\pmod{d}}}N_d(\underline{a},\bm{x})^{1/2} &\leq \Bigg(d^2 \sum_{\substack{ \bm{x} \pmod{d} \\ \underline{F}'(\bm{x}) \equiv \bm{0}\pmod{d}}}1\Bigg)^{1/2}\Bigg(\sideset{}{'}\sum_{\underline{a} \pmod{d}}\sum_{\substack{\bm{x} \pmod{d} \\ \underline{F}'(\bm{x})\equiv \bm{0}\pmod{d}}}N_d(\underline{a},\bm{x})\Bigg)^{1/2}\\
    &\ll d^{2n+1+\varepsilon},
        \end{split}
    \end{align}
    where the last estimate follows from Lemma~\ref{Le: Estimate.N_d(a,x)}. In total, we obtain 
    \[
    \mathcal{S}_{r,e}(V) \ll V^{2n}c^{2+\varepsilon}/d,
    \]
    which is more than satisfactory. 

Let us now consider the opposite case $V\leq c$. Our treatment is very similar to the one found in Section~5 of \cite{HB09} -- with the main difference that we keep the condition $\underline{F}'(\bm{x})\equiv \bm{0}\pmod{d}$ -- and so we allow ourselves to be brief. 

Let us write $c=c_1c_2$, where $c_1\mid e^\infty$ and $(c_2,e)=1$. Accordingly, we shall also write $d=d_1d_2$, where $d_1\mid c_1$ and $d_2\mid c_2$. The quantity $N_d(\underline{a},\bm{x})$ is multiplicative in $d$ by the Chinese remainder theorem. Since $d_1\mid a_3$, by Lemma~\ref{Le: Estimate.N_d(a,x)} we have 
\[
N_d(\underline{a},\bm{x})\ll d_1^2N_{d_2}(\underline{a},\bm{x}).
\]
We obtain 
\[
\mathcal{S}_{r,e}(V) \ll d_1 \sideset{}{'}\sum_{\substack{\underline{a} \pmod{c} \\ (a_3,c)=e}}\sum_{\substack{\bm{x} \pmod{c} \\ \underline{F}'(\bm{x})\equiv \bm{0} \pmod{d_2}}}N_{d_2}(\underline{a},\bm{x})^{1/2}\sum_{\substack{|\bm{c}-\bm{c}_0|\leq V \\ \nabla(\underline{a}\cdot \underline{F}')(\bm{x})\equiv \bm{c} \pmod{c}}}1.
\]
Observe that 
\[
d_1^{-1} \mathcal{S}_{r,e}(V) \ll \sideset{}{'}\sum_{\substack{\underline{a}\pmod{c} \\ (a_3,c)=e}}\sum_{\substack{\bm{x} \pmod{c} \\ \underline{F}'(\bm{x})\equiv \bm{0}\pmod{d_2}}}N_{d_2}(\underline{a},\bm{x})^{1/2}\sum_{\substack{\bm{c}\in \ZZ^{2n} \\ \nabla(\underline{a}\cdot \underline{F}')(\bm{x})\equiv \bm{c} \pmod{c}}}\exp\left(-\norm{\bm{c}-\bm{c}_0}^2V^{-2}\right),
\]
where $\norm{\cdot}$ denotes the Euclidean norm and we used the fact that $d\mid c$. Applying the Poisson summation formula and following the steps that lead to (5.13) in \cite{HB09}, one obtains 
\begin{equation}\label{Eq: S_r,e(V)}
    d_1^{-1}\mathcal{S}_{r,e}(V) \ll 1 + \left(\frac{V}{c}\right)^{2n}\sum_{\substack{\bm{r}\in \ZZ^{2n} \\ |\bm{r}|\leq c(\log c)/V}}|\sigma_{d_2,c,e}({\bm{r}})|,
\end{equation}
where 
\[
\sigma_{d_2,c,e}({\bm{r}})\coloneqq \sideset{}{'}\sum_{\substack{\underline{a} \pmod{c} \\ (a_3,c)=e}}\sum_{\substack{\bm{x} \pmod{c} \\ \underline{F}'(\bm{x})\equiv \bm{0} \pmod{d_2}}}N_{d_2}(\underline{a},\bm{x})^{1/2}e_c(\bm{r}\cdot (\underline{a}\cdot \nabla \underline{F}'(\bm{x}))).
\]
A standard argument using the Chinese remainder theorem shows that 
\[
\sigma_{d_2,c,e}(\bm{r})= \sigma_{1,c_1, e}(\bm{r})\sigma_{d_2,c_2,1}(\bm{r}).
\]
Splitting $\bm{x}$ into residue classes modulo $d_2$ and applying Cauchy--Schwarz yields 
\begin{align}
\begin{split}\label{Eq: 2ndPart}
    |\sigma_{d_2,c_2,1}({\bm{r}})|^2  & \leq \Bigg(\sideset{}{'}\sum_{\substack{\underline{a}\pmod{c_2} \\ (a_3,c_2)=1}}\sum_{\substack{\bm{x}\pmod{d_2}\\ \underline{F}'(\bm{x})\equiv \bm{0}\pmod{d_2}}}N_{d_2}(\underline{a},\bm{x})\Bigg)\\
    &\phantom{\leq}\times\Bigg(\sideset{}{'}\sum_{\substack{\underline{a} \pmod{c_2}\\ (a_3,c_2)=1 }}\sum_{\bm{x}\pmod{d_2}}\Bigg|\sum_{\substack{\bm{y} \pmod{c_2} \\ \bm{y}\equiv \bm{x} \pmod{d_2}}}e_{c_2}(\bm{r}\cdot( \underline{a}\cdot \nabla \underline{F}'(\bm{y})))\Bigg|^2\Bigg). 
\end{split}
\end{align}
Using a standard differencing argument, one finds that 
\begin{align*}
\sum_{\bm{x} \pmod{d_2}}\left| \sum_{\substack{\bm{y} \pmod{c_2} \\\bm{y}\equiv \bm{x} \pmod{d_2}}}e_{c_2}(\bm{r} \cdot \nabla (\underline{a}\cdot \underline{F}')(\bm{y}))\right|^2 & \leq 
c_2^{2n}\#\left\{\bm{y}\pmod{c_2/d_2}\colon a_3H_{F_3'}(\bm{r})\bm{y}\equiv \bm{0}\pmod{c_2/d_2}\right\} \\
&= c_2^{2n}M_{c_2/d_2}(\bm{r}),    
\end{align*}
in the notation of \eqref{Eq: Defi.Mm(x)}. Note that here the second equality follows from the fact that $(a_3,c_2)=1$. 
In particular, by Lemma~\ref{Le: Estimate.N_d(a,x)} we have 
\begin{equation}
    |\sigma_{d_2,c_2,1}(\bm{r})| \leq c_2^{n+2+\varepsilon}d_2^n M_{c_2/d_2}(\bm{r})^{1/2}
\end{equation}
Let us write $\bm{x} = \bm{y}+(c_1/e)\bm{z}$ in the definition of $\sigma_{1,c_1,e}(\bm{r})$. Using the fact that $e\mid a_3$, we obtain  
\begin{align*}
\sigma_{1,c_1,e}(\bm{r}) &= \sideset{}{'}\sum_{\substack{\underline{a}\pmod{c_1} \\ (a_3,c_1)=e}}\sum_{\bm{y}\pmod{c_1/e}}e_{c_1}(\bm{r}\cdot (\nabla (\underline{a}\cdot \underline{F}')(\bm{y})))\sum_{\bm{z} \pmod{e}}e_{e}(a_2 \bm{r}^tM\bm{z}).
\end{align*}
Executing the sum over $\bm{z}$ shows that $\sigma_{1,c_1,e}(\bm{r})=0$ unless $M\bm{r}\equiv \bm{0} \pmod{e}$, which we shall assume now. We can write $M\bm{r}=eN$ for some $N\in \ZZ^{2n}$. Also, we can write $a_3=ea_3'$ for some $a_3'\in (\ZZ/(c_1/e)\ZZ)^{\times}$ above. Hence 
\[
\sigma_{1,c_1,e}(\bm{r})= e^{2n} \sideset{}{'}\sum_{a_3' \pmod{c_1/e}}\sideset{}{'}\sum_{a_2 \pmod{c_1}}\sum_{\bm{y} \pmod{c_1/e}} e_{c_1/e}(a_3'\bm{r}\cdot \nabla F_3'(\bm{y}) + a_2 N\cdot \bm{y}).
\]
Squaring the sum over $\bm{y}$ and using the fact that $(a_3',c_1/e)=1$ gives 
\[
|\sigma_{1,c_1,e}(\bm{r})|\leq e^{2n} c_1^2e^{-1} (c_1/e)^nM_{c_1/e}(\bm{r})^{1/2}= e^{n-1}c_1^{2+n}M_{c_1/e}(\bm{r})^{1/2}. 
\]
Taking into account that $(c_1,c_2)=1$, we have $M_{c_2/d_2}(\bm{r})M_{c_1/e}(\bm{r})= M_{c/(d_2e)}(\bm{r})$ by the Chinese remainder theorem. In conclusion, we have shown that 
\[
\sum_{\substack{\bm{r}\in \ZZ^{2n} \\ |\bm{r}|\leq c(\log c)/V }}|\sigma_{d_2,c,e}(\bm{r})| \ll c^{n+2+\varepsilon}d_2^ne^{n-1}\sum_{\substack{|\bm{r}|\leq c(\log c)/V \\ M\bm{r}\equiv \bm{0} \pmod{e}}}M_{c/(d_2e)}(\bm{r})^{1/2}.
\]
We can now apply Lemma~\ref{Le: M_m.Average} to obtain 
\[
\sum_{\substack{\bm{r}\in \ZZ^{2n} \\ |\bm{r}|\leq c(\log c)/V }}|\sigma_{d_2,c,e}(\bm{r})| \ll c^{n+2+\varepsilon}d_2^ne^{n-1}(c/(d_2e))^n\left( 1+ \frac{c^2ed_2}{V^3}+e^2\left(\frac{c^2d_2}{V^3e}\right)^n\right).
\]
Inserting this into \eqref{Eq: S_r,e(V)} and collecting terms gives 
\[
S_{r,e}(V) \ll d_1+c^{2+\varepsilon}\frac{d_1}{e}V^{2n}\left(1+re/(V^3d_1)+e^2(r/(V^3ed_1))^n\right).
\]
Here we used that $r=c^2d$ and $d=d_1d_2$. On the other hand, by positivity we have $S_{r,e}(V) \leq S_{r,e}(V+r^{1/3})$. This gives 
\begin{align*}
\mathcal{S}_{r,e}(V) \leq \mathcal{S}_{r,e}(V+r^{1/3}) &\ll d_1+ c^{2+\varepsilon}\frac{d_1}{e}\left(V+r^{1/3}\right)^{2n}\left(1+e/d_1 + e^{2-n}\right) \\
& \ll c^{2+\varepsilon}\left(V+r^{1/3}\right)^{2n},
\end{align*}
since $n\geq 2$ and $d_1\mid e$. This completes our proof.
\end{proof}
We now have everything at hand to record a bound for $\Sigma_r(V)$ that was introduced in \eqref{Eq: Defi.Sigma_q(V)}. 
\begin{proposition}\label{Prop: Bound.Sigma_r(V)}
    We have 
    \[
    \Sigma_r(V) \ll r^{n+2+\varepsilon}\left(V+r^{1/3}\right)^{2n}.
    \]
\end{proposition}
\begin{proof}
    It follows from Lemma~\ref{Le: Stat.Phase.Sq(c)} and the definition of $\mathcal{S}_{r,e}(V)$ that 
    \begin{align*}
        \Sigma_r(V) \leq r^{n+1}d \sum_{e\mid c}\mathcal{S}_{r,e}(V).
    \end{align*}
    Applying Lemma~\ref{Le: Main.Estimate.S_r,e(V)} together with the divisor estimate now gives 
    \[
    \Sigma_r(V) \ll r^{n+1}c^{2+\varepsilon}d \sum_{e\mid c}(V+r^{1/3})^{2n} \ll r^{n+2+\varepsilon}(V+r^{1/3})^{2n},
    \]
    since $r=c^2d$. 
\end{proof}

We will also require bounds for a variant of $\Sigma_r(V)$, where the vectors $\bm{c}\in \ZZ^{2n}$ are restricted to a variety.

Let $W\subset \A^{2n}$ be a variety of dimension at most $t$ defined over the integers and $r=c^2d$ a positive cube-full integer. Given $V>0$ and $\bm{c}_0\in \RR^{2n}$, we define 
\[
\Sigma_r^W(V)\coloneqq  \sum_{\substack{\bm{c}\in W(\ZZ) \\ |\bm{c}-\bm{c}_0| <V}}|S_r(\bm{c})|. 
\]
Before providing an estimate for $\Sigma_r^W(V)$, we need an auxiliary result. 
\begin{lemma}\label{Le: number.F(x)=0.modulo}
    Let $n\geq 6$ and $c\in \NN$. Then, 
    \[
    \#\left\{\bm{x}\pmod{c}\colon \underline{F}'(\bm{x})\equiv \bm{0}\pmod{c}\right\}\ll c^{2n-2+\varepsilon},
    \]
    where the implied constant depends on $\underline{F}'$. 
\end{lemma}
\begin{proof}
    Let $N_c$ be the quantity to be estimated. By the Chinese remainder theorem $N_c$ is multiplicative and we may thus assume that $c=p^k$ is a prime power. Detecting the condition $\underline{F}'(\bm{x})\equiv \bm{0}\pmod{p^k}$ with characters and sorting according to the greatest common divisor yields 
    \begin{align*}
        N_{p^k}& = \frac{1}{p^{2k}}\sum_{\underline{a}\pmod{p^k}}\sum_{\bm{x}\pmod{p^k}}e_{p^k}(a_3F_3'(\bm{x})+a_2F_2(\bm{x}))\\
        & = p^{k(2n-2)}+\frac{1}{p^{2k}}\sum_{m=1}^k \sideset{}{'}\sum_{\underline{a}\pmod{p^m}}\sum_{\bm{x}\pmod{p^k}}e_{p^m}(a_3F_3'(\bm{x})+a_2F_2(\bm{x}))\\
        & = p^{k(2n-2)}+\frac{1}{p^{2k}}\sum_{m=1}^k p^{2n(k-m)}\sideset{}{'}\sum_{\underline{a}\pmod{p^m}}\sum_{\bm{x}\pmod{p^m}}e_{p^m}(a_3F_3'(\bm{x})+a_2F_2(\bm{x})).
    \end{align*}
    An application of \eqref{Eq: Sp(0).FirstBound} for $m=1$, Proposition~\ref{Prop: Sp^2} for $m=2$ and Proposition~\ref{Prop: Bound.Sigma_r(V)} for $m\geq 3$ with $V=1$, $\bm{c}_0=\bm{0}$ and $r=p^m$  gives 
    \[
    \sideset{}{'}\sum_{\underline{a}\pmod{p^m}}\sum_{\bm{x}\pmod{p^m}}e_{p^m}(a_3F_3'(\bm{x})+a_2F_2(\bm{x}))\ll p^{m(2+5n/3+\varepsilon)}
    \]
    and hence 
    \begin{align*}
        N_{p^k}-p^{k(2n-2)}& \ll \frac{1}{p^{2k}}\sum_{m=1}^k p^{2n(k-m)+m(2+5n/3+\varepsilon)}\\
        & \ll kp^{k(2n-2)+(2-n/3+\varepsilon)}
        \\
        & \ll p^{k(2n-2+\varepsilon)},
    \end{align*}
    since $n\geq 6$. 
\end{proof}

To exploit the sparsity of cubefull numbers, the following lemma will be useful:

\begin{lemma}\label{lem:cubefull_sparsity}
    We have
    \[\#\{(c,d): \mu^2(d)=1, d \mid c,\,c^2d\ \text{cubefull},\,c \sim C, d \sim D\} \ll (CD)^{1/2+\varepsilon}.\]
\end{lemma}
\begin{proof}
    Let us write $c=c_1c_2$ where $(c_1,d)=1$ and $c_2 \mid d^{\infty}$. For fixed $d$, the number of choices for $c_2$ is $O(C^{\varepsilon})$. As $c_1$ is squarefull and  $c_1 \le C/c_2 \le C/d$, the number of choices for $c_1$ is then $O((C/d)^{1/2})$. We may therefore estimate the total count as
    \[
    \ll \sum_{d \sim D} C^{\varepsilon} \left(\frac{C}{D}\right)^{1/2} \ll (CD)^{1/2+\varepsilon}.
    \]
\end{proof}

\begin{proposition}\label{prop:cubefullbound}
    For $n\geq 6$, we have 
    \[
    \sum_{\substack{r=c^2d\\ \text{cube-full}\\ c\sim C, d\sim D}}\Sigma_r^W(V) \ll R^{n+2+\varepsilon}\min\left(C^{2n-t}(V+C)^t, (CD)^{1/2}(V+R^{1/3})^{2n}\right),  
    \]
    where $R=C^2D$.
\end{proposition}
Here, we recall that $c\sim C$ means that $c$ lies in the dyadic interval $C\leq c< 2C$ and similarly for $d$.
\begin{proof}
    For $e\mid c$, we let $\mathcal{S}_{r,e}^W(V)$ be the variant of $\mathcal{S}_{r,e}(V)$ defined in \eqref{Eq: Defi.S_r,e(V)} with the additional constraint that the summation is restricted to $\bm{c}\in W(\ZZ)$. Just as in the proof of Proposition~\ref{Prop: Bound.Sigma_r(V)}, an application of Lemma~\ref{Le: Stat.Phase.Sq(c)} gives 
    \[
    \Sigma_r^W(V) \leq r^{n+1}d\sum_{e\mid c}\mathcal{S}_{r,e}^W(V). 
    \]
    We have 
    \[
    \mathcal{S}_{r,e}^W(V) = \sideset{}{'}\sum_{\substack{\underline{a}\pmod{c} \\ (a_3,c)=e}}\sum_{\substack{\bm{x} \pmod{c} \\ \underline{F}'(\bm{x})\equiv \bm{0}\pmod{c}}}N_d(\underline{a},\bm{x})^{1/2}\sum_{\substack{|\bm{c}-\bm{c}_0|<V \\ \bm{c}\in W(\ZZ) \\ \nabla(\underline{a}\cdot \underline{F}')(\bm{x})\equiv \bm{c} \pmod{c}}}1.
    \]
    Splitting into residue classes modulo $c$ and applying the Schwartz--Zippel bound yields 
    \[
    \sum_{\substack{|\bm{c}-\bm{c}_0|<V \\ \bm{c}\in W(\ZZ) \\ \nabla(\underline{a}\cdot \underline{F}')(\bm{x})\equiv \bm{c} \pmod{c}}}1\ll (1+V/c)^t,
    \]
    since we assume that $W$ is of dimension at most $t$. 

    Let us write $c=c_1c_2$ as in the proof of Lemma~\ref{lem:cubefull_sparsity} where $(c_1,d)=1$ and $c_2\mid d^\infty$
    Accordingly, we can write $e=e_1e_2$, where $e_1\mid c_1$ and $e_2\mid c_2$. By the Chinese remainder theorem, we have 
    \begin{align*}
    \sideset{}{'}\sum_{\substack{\underline{a}\pmod{c} \\ (a_3,c)=e}}\sum_{\substack{\bm{x} \pmod{c} \\ \underline{F}'(\bm{x})\equiv \bm{0}\pmod{c}}}N_d(\underline{a},\bm{x})^{1/2} &= \Bigg(\sideset{}{'}\sum_{\substack{\underline{a}\pmod{c_1} \\ (a_3,c_1)=e_1}}\sum_{\substack{\bm{x} \pmod{c_1} \\ \underline{F}'(\bm{x})\equiv \bm{0}\pmod{c_1}}}1\Bigg)\Bigg(\sideset{}{'}\sum_{\substack{\underline{a}\pmod{c_2} \\ (a_3,c_2)=e_2}}\sum_{\substack{\bm{x} \pmod{c_2} \\ \underline{F}'(\bm{x})\equiv \bm{0}\pmod{c_2}}}N_d(\underline{a},\bm{x})^{1/2}\Bigg)\\
    & \ll c_1^{2n+\varepsilon}(c_2/d)^{2n+2}\sideset{}{'}\sum_{\substack{\underline{a}\pmod{d}}}\sum_{\substack{\bm{x} \pmod{d} \\ \underline{F}'(\bm{x})\equiv \bm{0}\pmod{d}}}N_d(\underline{a},\bm{x})^{1/2}\\
    & \ll c^{2n+\varepsilon}c_2^2d^{-1},
    \end{align*}
    where the first estimate follows from Lemma~\ref{Le: number.F(x)=0.modulo} and the second from \eqref{Eq: ayayayay}.
    We conclude that
    \begin{align*}
    \mathcal{S}_{r,e}^W(V) &\ll c^{2n-t+\varepsilon}c_2^2 d^{-1+\varepsilon}(V+c)^t.
    \end{align*}
    Summing over $e$ and using the divisor bound, we obtain 
    \begin{align*}
    \Sigma_r^W(V) &\ll r^{n+1+\varepsilon}c^{2n-t}c_2^2(V+c)^t\\
    & \ll R^{n+1+\varepsilon}C^{2n-t}c_2^2(V+C)^t.
    \end{align*}
    Since $c_2\mid d^\infty$, the number of $c_2$ with $c_2\sim C/c_1$ is $O((dC/c_1)^\varepsilon)=O(C^\varepsilon)$. Hence 
    \begin{align*}
       \sum_{\substack{c^2d=r \\ \text{cubefull}\\ c\sim C, d\sim D }}\Sigma^W_r(V) & \ll R^{n+1+\varepsilon}C^{2n-t}(V+C)^t \sum_{d\sim D}\sum_{c_1\leq C}\sum_{\substack{c_2\mid d^\infty\\c_2 \asymp C/c_1}}c_2^2\\
        & \ll R^{n+1+\varepsilon}C^{2n-t+2+\varepsilon}(V+C)^t\sum_{d\sim D}\sum_{c_1\leq C}c_1^{-2}\\
        &\ll R^{n+1+\varepsilon}C^{2n-t+2}D(V+C)^t\\
        &=R^{n+2+\varepsilon}C^{2n-t}(V+C)^t.
    \end{align*}
    
    Alternatively, we may simply forget the constraint $\bm{c}\in W(\ZZ)$ in the definition of $\Sigma_r^W(V)$. Applying Proposition~\ref{Prop: Bound.Sigma_r(V)} and Lemma~\ref{lem:cubefull_sparsity} together with $CD \le R$, we get 
    \[
    \sum_{\substack{c^2d=r \\ \text{cubefull}\\ c\sim C, d\sim D }}\Sigma_r(V) \ll R^{n+2+\varepsilon}(CD)^{1/2}(V+R^{1/3})^{2n}.
    \]
    
    The result follows upon taking the minimum of these two bounds. 
\end{proof}
\section{Oscillatory integrals}\label{Se: Integrals}
In this section, we study and estimate the oscillatory integrals
\begin{equation*}
     I(\underline{\beta},\bm{\gamma})=\int_{\RR^n} w\left(\frac{\tb}{B}\right)e\left(\beta_3C(\tb)+\beta_2 Q(\tb)+\bm{\gamma} \cdot \tb\right) \ddd \tb, \quad \left(\underline{\beta}\in \RR^2, \bm{\gamma}\in \RR^n\right).
\end{equation*}
Note that after a change of variables, we have
\[I(\underline{\beta},\bm{\gamma})=B^n \It(\beta_3B^3, \beta_2B^2, \bm{\gamma} B)\]
where
\begin{equation}\label{Eq: Defi.I.tilde}
     \It(\underline{\beta},\bm{\gamma})=\int_{\RR^n} w\left(\tb\right)e\left(\beta_3C(\tb)+\beta_2 Q(\tb)+\bm{\gamma} \cdot \tb\right) \ddd \tb.
\end{equation}
The next result is an immediate consequence of the first derivative test as in~\cite[Lemma~10]{HB96}.
\begin{lemma} \label{lem:rapid_decay}
    For $|\bm{\gamma}| \gg_{w,C,Q} 1+|\beta_3|+|\beta_2|$ with a sufficiently large implied constant and any $N \in \NN$, we have
    \[\It(\beta_3,\beta_2,\gamma) \ll_N |\bm{\gamma}|^{-N}.\]
\end{lemma}
This allows us to truncate the dual variables in \eqref{Eq:S(alpha).after.Poisson} that arise through an application of Poisson summation to  $|\ub|,|\vbf| \ll \frac{qB^\varepsilon}{B} \left(1+|\beta_3|B^3+|\beta_2|B^2\right)$, which, in the generic case $qB^i|\beta_i|\ll B^{5/3}$ and $q\ll B^{5/3}$,  reduces to $\ub,\vbf \ll B^{2/3+\varepsilon}$.

Moreover, we shall use the following estimate, which is a consequence of \cite[Lemma 10]{HB96}. See also the discussion leading to \cite[Lemma 6.5]{BDHB15} for a detailed account on how it is derived.
\begin{lemma} \label{lem:oscillatory_bound}
    Let $\underline{\beta}\in \RR^{2}$ and $\gamma\in \RR^n$. Given $R\geq 0$, let 
    \[
    \Omega(R)=\left\{\tb\in \supp(w): | \beta_3 \nabla C(\tb)+\beta_2 \nabla Q(\tb)+\bm{\gamma}| \leq R(1+|\underline{\beta}|)^{1/2}\right\}.
    \]
    Then, for any $B\gg 1$ and any $N \in \NN$, we have
    \begin{align*}
        \It(\underline{\beta},\bm{\gamma}) \ll_N B^{-N}+B^{\varepsilon}\vol \left(\Omega(B^{\varepsilon})\right),
    \end{align*}
    where the implied constant depends on $C,Q$ and $N$.
\end{lemma}
In many situations, we combine Lemma~\ref{lem:oscillatory_bound} with an average over the dual variables. However, we shall also require a pointwise bound when $\beta_3$ is small.
\begin{lemma}\label{Le: Osc.Int.Bound.cubicsmall}
    Suppose that $|\beta_3|\ll |\beta_2|$ for a sufficiently small implied constant depending on $C$ and $Q$. Then,
    \[
    \It(\underline{\beta},\bm{\gamma})\ll_\varepsilon \left(1+|\underline{\beta}|\right)^{\varepsilon-\rk(Q)/2}.
    \]
\end{lemma}
\begin{proof}
    If $|\beta_2|\leq 1$, we may use the trivial bound $\tilde{I}(\underline{\beta},\bm{\gamma})\ll 1$, so that it suffices to proceed under the assumption $|\beta_2|>1$. In this case, we appeal to Lemma~\ref{lem:oscillatory_bound}. For any $\varepsilon>0$, we have 
    \[
    \Omega(|\beta_2|^\varepsilon)=\{\bm{t}\in \supp(w)\colon |\beta_3\nabla C(\bm{t})+\beta_2\nabla Q(\bm{t})+\bm{\gamma}|\ll |\beta_2|^{1/2+\varepsilon}\}.
    \]
    Let $M$ be the symmetric matrix underlying $Q$, so that $\nabla Q(\bm{x})=2M\bm{x}$. As $M$ is symmetric, there exists an orthogonal matrix $O\in O(n)$ such that $OMO^t=D$, where $D=\diag(\lambda_1,\dots, \lambda_r,0\dots, 0)$, $r=\rk(Q)$ and $\lambda_1,\dots, \lambda_r$ are the eigenvalues of $M$. Applying the unimodular change of variables $\bm{t}=O^t(\bm{y},\bm{z})$, where $\bm{y}\in \RR^r$ and $\bm{z}\in \RR^{n-r}$, and multiplying the inequality in the definition of $\Omega(|\beta_2|^\varepsilon)$ by $O$ from the left, we find that 
    \[
    \vol(\Omega(|\beta_2|^\varepsilon)) \leq \vol\{ |\bm{t}|\ll 1 \colon |\Phi(\bm{y},\bm{z})|\ll |\beta_2|^{1/2+\varepsilon}\}, 
    \]
    where 
    \[
    \Phi(\bm{y},\bm{z})= \beta_3 O\nabla C(O^t(\bm{y},\bm{z}))+2\beta_2D(\bm{y},\bm{0})+O\bm{\gamma}.
    \]
    Suppose now that $(\bm{y}_0,\bm{z}),(\bm{y},\bm{z})$ both belong to the set on the right hand side. On the one hand, we must then have
    \[
    |\Phi(\bm{y}_0,\bm{z})-\Phi(\bm{y},\bm{z})|\ll |\beta_2|^{1/2+\varepsilon}.
    \]
    On the other hand, taking a Taylor expansion, we see that 
    \[
    |\Phi(\bm{y}_0,\bm{z})-\Phi(\bm{y},\bm{z})|\geq |\beta_2| |D'(\bm{y}_0-\bm{y})|+O(|\beta_3||\bm{y}_0-\bm{y}|),
    \]
    where we have written $D'=\diag(\lambda_1,\dots,\lambda_r)$. If the implied constant in the statement is sufficiently small, then the expression on the right-hand side is $\gg |\beta_2||\bm{y}_0-\bm{y}|$. In particular, we must have 
    \[
    |\bm{y}_0-\bm{y}|\ll |\beta_2|^{\varepsilon -1/2}
    \]
    and the measure of available $\bm{y}$ is $O(|\beta_2|^{r(\varepsilon-1/2)})$. In view of Lemma~\ref{lem:oscillatory_bound}, integrating trivially over $\bm{z}$ and redefining $\varepsilon$ completes the proof.
    
\end{proof}
\section{Major arcs}\label{Se: MajorArcs}
Let $0<\Delta <1/3$ be a parameter and let $\underline{m}\in \ZZ^2$. In this section, our goal is to extract the expected main term for the counting function $R_B(\underline{m})$ from the major arcs
\[
M_\Delta({\underline{m}})=\int_{\M(B^\Delta)}S(\underline{\alpha})e(-\underline{\alpha}\cdot \underline{m})\ddd\underline{\alpha},
\]
where $\mathfrak{M}(B^\Delta)$ was defined in \eqref{Eq: Defi.MajorArc}.
Let 
\[
A_q(\underline{m})=\sideset{}{'}\sum_{\underline{a}\pmod{q}}e_q(-\underline{a}\cdot\underline{m})T_q(\underline{a},\bm{0})
\]
in the notation of \eqref{Eq: defi.T_q(u)}. Given $R>0$, we define the truncated singular series 
\begin{equation}\label{Eq: Defi.SingSer.Trunc}
\mathfrak{S}(\underline{m};R) = \sum_{1\leq q \leq R}\frac{A_q(\underline{m})}{q^n}
\end{equation}
and for $\underline{\mu}\in \RR^2$ the truncated singular integral 
\[
\I_w(\underline{\mu};R) = \int_{|\underline{\alpha}|\leq R}e(-\underline{\mu}\cdot \underline{\alpha})\tilde{I}(\underline{\alpha}, \bm{0})\dd\underline{\alpha},
\]
where $\It(\underline{\alpha},\bm{0})$ was defined in \eqref{Eq: Defi.I.tilde}. In addition, we define the completed singular series and completed singular integral by 
\begin{equation}\label{Eq: Defi.SingSeries}
\mathfrak{S}(\underline{m})=\lim_{R\to \infty}\mathfrak{S}(\underline{m};R)
\end{equation}
and 
\begin{equation}\label{Eq: Defi.SinInt.Complete.nonsmooth}
\I_w(\underline{\mu}) = \lim_{R\to \infty}\mathfrak{I}_w(\underline{\mu};R).
\end{equation}
whenever these limits exist.

When $\underline{m}=\underline{0}$, we establish the following result.
\begin{proposition}\label{Prop: MajorArcs.m=0}
    Suppose that $n>18$ and $\Delta<1/7$. Then both $\mathfrak{S}(\underline{0})$ and $\mathfrak{I}_w(\underline{0})$ converge absolutely. In addition, there exists $\delta>0$ such that 
    \[
    M_\Delta({\underline{0}}) = \mathfrak{S}({\underline{0}})\mathfrak{I}_w(\underline{0})B^{n-5}+O(B^{n-5-\delta}).
    \]
\end{proposition}
When $n=12$, we do not know how to show that the singular integral converges absolutely for any $\underline{m}\in \ZZ^2$. Instead, we work with a truncated version, in which we incorporate a smooth weight for technical convenience. Let $\chi\in C_c^\infty(\RR^2)$ be a non-negative, even test function satisfying $\supp(\chi)\subset [-2,2]^2$, $\chi(x)=1$ if $x\in [-1,1]^2$ and $0\leq \chi(x)\leq 1$ for all $x\in \RR^2$. We then define the following ``smooth'' version of the truncated singular integral
\begin{equation}\label{Eq: I_w.chi(mu,R)}
\mathfrak{I}_{w,\chi}(\underline{\mu}; R)=\int_{\RR^2}\chi(\alpha/R)e(-\underline{\alpha}\cdot \underline{\mu})\tilde{I}(\underline{\alpha},\bm{0})\dd\alpha,
\end{equation}
for $\underline{\mu}\in\RR^2$. Additionally, we work with ``smooth'' major arcs that we now introduce. Given $R>0$ and $\underline{\beta}\in \RR^2$, we shall write $\beu_R=(\beta_3R^{3}, \beta_2R^{2})$.

Let $q \geq 1$ be an integer and $\underline{a}\in (\ZZ/q\ZZ)^2$. For $R>0$, we have defined the major arcs $\M(q,\au;R)$ in \eqref{Eq: Outline.OneMajorArc} and set 
\begin{equation}\label{Eq: EnlargedMajorArcs}
\M'(R) = \bigcup_{1\leq q \leq R}\sideset{}{'}\bigcup_{\underline{a}\pmod{q}}\M(q,\au; 2R),
\end{equation}
which are a slightly enlarged version of the major arcs defined in \eqref{Eq: Defi.MajorArc}.  Suppose now that $\alu\in \TT^2$. For $0<\Delta<1/3$, we then define a function $W_\Delta\colon \TT^2\to \RR_{\geq 0}$ as follows. If $\alu\not\in \M'(B^\Delta)$, then we set $W_\Delta(\alu)=0$. Otherwise, there exists $1\leq q\leq B^\Delta$ and $\au \in (\ZZ/q\ZZ)^2$ with $(\au, q)=1$ such that $\underline{\alpha}=\underline{a}/q+\beu$, where $|\beta_i|\leq B^{\Delta -i}$ for $i=3,2$, and we set $W_\Delta(\underline{\alpha}) = \chi(\beu_B/B^\Delta)$. Note that this is well defined for $B$ sufficiently large, since then \eqref{Eq: EnlargedMajorArcs} with $R=B^\Delta$ is a disjoint union by our assumption $0<\Delta <1/3$. 

The contribution from the ``smooth'' major arcs is then defined to be 
\begin{equation}\label{Eq: WeightedMajorContribution}
M_{\Delta}'(\underline{m}) = \int_{\TT^2}W_\Delta(\underline{\alpha})S(\underline{\alpha})e(-\underline{m}\cdot \alu) \dd \alu. 
\end{equation}

When $\underline{m}\neq  \underline{0}$, our main result of this section is the following, where we recall the polynomial $G$ defined in \eqref{Eq: Defi.G}.
\begin{proposition}\label{Prop: MajorArc.Inhom}
    Let $n\geq 12$. If $G(\underline{m})\neq 0$, then the singular series $\mathfrak{S}(\underline{m})$ converges absolutely and satisfies
    \[
    \mathfrak{S}(\underline{m})\ll |\underline{m}|^\varepsilon.
    \]
    Furthermore, there exists $\delta>0$ such that  
    \begin{align*}
    M'_{\underline{m}}(\Delta)&= \mathfrak{I}_{w,\chi}( \underline{m}_{B^{-1}};B^\Delta)B^{n-5}\left(\mathfrak{S}(\underline{m})+O\left(|\underline{m}|^\varepsilon B^{-\delta}\right)\right)+O\left(B^{n-6+7\Delta}\right)
    \end{align*}
    \end{proposition}
     
    \subsection{Singular series} 
    By the Chinese remainder theorem, we have 
    \begin{equation}\label{Eq: MajorArcs.Multiplicativity.Expsum}
    A_{q_1q_2}(\underline{m})=A_{q_1}(\underline{m})A_{q_2}(\underline{m}),\quad\text{if }(q_1,q_2)=1.
    \end{equation}
    In particular, we may focus on the case of prime powers when estimating $A_q(\underline{m})$. 
    \begin{lemma}\label{Le: MajorArc.ExpSum.primes}
        Let $p$ be a prime and $\varepsilon>0$. Then there exists a constant $A$ only depending on $C$ and $Q$ such that 
        \[
        |A_p(\underline{m})|\leq Ap^{2+n/2}.
        \]
    \end{lemma}
\begin{proof}
    By \cite[Lemma~3.1]{BDHB15}, the linear forms $L$ for which $C+LQ$
    is non-singular contain a non-empty Zariski-open set. We may therefore
    choose $L\in\ZZ[x_1,\dots,x_n]$ such that $C_0=C+LQ$ is
    non-singular. After exchanging the order of summation, for each
    $\bm x$ we can make the change of variables
    $a_2\mapsto a_2+a_3L(\bm x)$. This preserves the condition $\gcd(\au, q)=1$ and gives
    \[
        A_p(\underline m)
        =\sideset{}{'}\sum_{\underline a\pmod{p}}\sum_{\bm x\pmod{p}}
        e_p\bigl(a_3(C_0(\bm x)-m_3-m_2L(\bm x))
        +a_2(Q(\bm x)-m_2)\bigr).
    \]
    If $p\nmid a_3$, then, after absorbing the finitely many primes of bad
    reduction into the implied constant, Deligne's estimate gives
    \[
        \sum_{\bm x\pmod{p}}e_p\bigl(a_3C_0(\bm x)
        +a_2Q(\bm x)-a_3m_2L(\bm x)\bigr)\ll p^{n/2}.
    \]
    If $p\mid a_3$, then $p\nmid a_2$, and the quadratic Gauss sum
    estimate gives
    \[
        \left|\sum_{\bm x\pmod{p}}e_p(a_2Q(\bm x))\right|
        \leq p^{n-\rk(Q)/2}\leq p^{(n+1)/2}
    \]
    for $p$ sufficiently large.
    Summing over $\underline a$ now yields
    \[
        |A_p(\underline m)|
        \ll p^{2+n/2}+p^{1+(n+1)/2}
        \ll p^{2+n/2},
    \]
    as required.
\end{proof}
Next, we turn to the case of prime powers. Recall that the quadratic form $Q$ has rank at least $n-1$ by Lemma~\ref{Le: X.isolatedSing}. If $\rk Q= n$, then let $\Delta$ be its discriminant. If $\rk Q= n-1$, after permuting the variables we may assume that its upper left $(n-1)\times (n-1)$ block is an invertible matrix $M'$ and we denote its determinant by $\Delta$.
\begin{lemma}\label{Le: Major.Expsum.pdividesa_3}
    Suppose that $p^{v_p(\Delta)+1}\mid a_3$ and $(\au,p)=1$. Then 
    \[
    T_{p^k}(\underline{a},\bm{0})\ll p^{k(n+1)/2}.
    \]
\end{lemma}
\begin{proof}
    If $\rk Q= n$, this estimate is standard and follows from squaring and differencing. We thus restrict to the case $\rk Q= n-1$ and follow the argument of \cite[Lemma~6.2]{BDHB15}. Let $v=v_p(\Delta)$, so that $p^v\ll 1$. Using the trivial estimate $|T_{p^k}(\underline{a},\bm{0})|\leq p^{kn}$ if $k\leq v$, we may restrict to the case $k>v$. Write $\bm{x}'=(x_1,\dots, x_{n-1})$ and let $S=S(x_n)$ be the sum 
    \[
    \sum_{\bm{x}'\pmod{p^k}}e_{p^k}(a_3C(\bm{x}',x_n)+a_2Q(\bm{x}',x_n)). 
    \]
    Since $p\mid a_3$, we have $p\nmid a_2$. We will show that $S\ll p^{k(n-1)/2}$, which will be sufficient upon summing over $x_n$. Squaring and differencing gives 
    \[
    |S|^2\leq \sum_{\bm{y}'\pmod{p^k}}\left|\sum_{\bm{x}'\pmod{p^k}}e_{p^k}(f(\bm{x}',\bm{y}'))\right|,
    \]
    where 
    \[
    f(\bm{x}',\bm{y}')= a_2 (\bm{x}')^tM'\bm{y}'+p^{1+v}\sum_{i=1}^{n-1}y_ig_i(\bm{x}',\bm{y}')
    \]
    for some polynomials $g_i$ with integer coefficients, since $p^{1+v}\mid a_3$. Suppose that $p^{k-v}\nmid \bm{y}'$ and put $h=\min_i v_p(y_i)$, so that $h\leq k- v -1$. The identity
    \[
    \Delta \bm{y}'=\adj(M')M'\bm{y}',
    \]
    where $\adj(M')$ denotes the adjoint matrix of $M'$, implies that some coordinate of $M'\bm{y}'$ has $p$-adic valuation at most $h+v$. Without loss of generality, suppose that $p^{h+v+1}\nmid (M'\bm{y}')_1$. Writing $x_1= s+p^{k-h-v-1}t$, where $s$ runs through a full set of residues modulo $p^{k-h-v-1}$ and $t$ modulo $p^{h+v+1}$, we obtain 
    \[
    f(\bm{x}',\bm{y}')\equiv a_2(M'\bm{y}')_1p^{k-h-v-1}t+f_0(s,x_2,\dots, x_n,\bm{y}') \pmod{p^k}, 
    \]
    for some polynomial $f_0$ with integer coefficients. Hence the sum over $t$ vanishes, since $p^{h+v+1}\nmid (M'\bm{y}')_1$. It follows that the sum over $\bm{x}'$ vanishes unless $p^{k-v}\mid \bm{y}'$. There are $O(p^{vn})=O(1)$ such $\bm{y}'$, and for each of these the sum over $\bm{x}'$ is at most $p^{k(n-1)}$, which is satisfactory.
\end{proof}
To treat the complementary case to Lemma~\ref{Le: Major.Expsum.pdividesa_3}, we need the following geometric ingredient.
\begin{lemma}\label{Le: Geoingredient}
Let $C\in \ZZ[x_1,\dots, x_n]$ be a non-singular cubic form and for any $1\leq r \leq n$, let $A^{(r)}_1,\dots, A^{(r)}_{R_r}\in \ZZ[x_1,\dots, x_n]$ be the $(r\times r)$-minors of its Hessian. Then, for any $\bm{B}\in \QQ^{R_r}$, the affine variety 
\[
\{\bm{x}\in \A^n\colon A^{(r)}_i=B_i \text{ for all }1\leq i \leq R_r\}
\]
has dimension at most $r-1$.
\end{lemma}
\begin{proof}
    Denote the variety whose dimension we want to estimate by $V$ and suppose for a contradiction that $\dim V\geq r$. Let $W\subset \PP^n$ be defined by 
    \[
    A^{(r)}_i=B_iz^r,\quad 1\leq i\leq R_r,
    \]
    where $z$ is an indeterminate, so that the projective closure of $V$ is contained in $W$. In particular, $\dim W\geq r$ as well. Intersecting with the hyperplane $z=0$ forces all the $r\times r$-minors of the Hessian $H$ of $C$ to vanish and hence gives the variety 
    \[
    Z=\{\bm{x}\in \PP^{n-1}\colon \rk H(\bm{x})\leq r-1\}.
    \]
    Since $\dim W\geq r$, we have $\dim Z\geq r-1$. However, this contradicts the fact that $\dim Z\leq r-2$, as was shown by Heath-Brown~\cite{HB10variables}.
\end{proof}

\begin{lemma}\label{Le: MajorArcs.Sp(m).FinerBound}
    Let $\mul\in \ZZ^2$ and $p$ be a prime. There exists a constant $\kappa>0$ such that for any $k\geq 1$, 
    \[
    A_{p^k}(\mul)\ll p^{k(2+5n/6-\kappa)}.
    \]
    In addition, if $k\geq 2$, then,
    \[
    A_{p^k}(\underline{m})=0
    \]
    unless $p^k\mid G(\mul)^{3c}$ in the notation of Lemma~\ref{Le: HilbNull.Identity}.
\end{lemma}
\begin{proof}
\newcommand{\T}{\mathcal{T}}
    We begin with the upper bound. By \cite[Lemma~3.1]{BDHB15}, the
    linear forms $L$ for which $C+LQ$ is non-singular contain a non-empty
    Zariski-open set. Since $\ZZ^n$ is Zariski dense, we may choose
    $L\in\ZZ[x_1,\dots,x_n]$ such that
    \[
        C_0=C+LQ
    \]
    is non-singular. After exchanging the order of summation and making the change of variables
    $a_2\mapsto a_2+a_3L(\bm x)$, which preserves the condition $\gcd(\au,p)=1$, we obtain 
    \begin{equation}\label{Eq: MajorArcs.ReplaceCubic}
        A_{p^k}(\underline m)
        =\sideset{}{'}\sum_{\underline a\pmod{p^k}}\sum_{\bm x\pmod{p^k}}
        e_{p^k}\bigl(a_3(C_0(\bm x)-m_3-m_2L(\bm x))
        +a_2(Q(\bm x)-m_2)\bigr).
    \end{equation}
    On summing over $\underline{a}$ trivially, by the triangle inequality it therefore suffices to show that 
    \begin{equation}\label{Eq: qpoweiur}
    \T=\T(\underline{a})=\sum_{\bm{x}\pmod{p^k}}e_q\bigl(a_3(C_0(\bm x)-m_3-m_2L(\bm x))
        +a_2(Q(\bm x)-m_2)\bigr)\ll p^{k(5n/6-\kappa)},
    \end{equation}
    for some $\kappa>0$ uniformly for any $\au$ with $(\au,p)=1$. 
    If $p^{v_p(\Delta)+1}\mid a_3$, then we have the superior estimate from Lemma~\ref{Le: Major.Expsum.pdividesa_3} and we may thus continue under the assumption $p^{v_p(\Delta)+1}\nmid a_3$. If we write $k_0=k-v_p(a_3)$, then this implies $p^{k_0}\asymp p^k$ since $p^{v_p(\Delta)}\ll 1$. We may further assume that $k_0\geq 1$, since else $k\leq v_p(\Delta)$ and we can use the trivial bound for $\mathcal{T}$.

    Let $H$ be the Hessian associated to the nonsingular cubic form $C_0$ and for any integer $q\geq 1$, define     
    \[
        N_{q}(\bm h)
        =\#\{\bm y\pmod{q}: H(\bm h)\bm y
        \equiv\bm0\pmod{q}\}.
    \]
    An application of van der Corput differencing, as explained in~\cite[Section~7]{HB14variables} gives, for $1\leq H\leq p^k$,
    \begin{equation}\label{Eq: MajorArcs.VdCComplete}
        |\mathcal T|^2
        \ll H^{-n}p^{3kn/2}
        \sum_{|\bm h|\leq H}N_{p^k}(a_3\bm h)^{1/2}\ll H^{-n}p^{3kn/2}
        \sum_{|\bm h|\leq H}N_{p^{k_0}}(\bm h)^{1/2},
    \end{equation}
    since $N_{p^k}(a_3\bm{h})=p^{(k-k_0)n}N_{p^{k_0}}(\bm{h})$ and $p^{k-k_0}\ll 1$. 
    
    We next estimate the average in \eqref{Eq: MajorArcs.VdCComplete}. Let
    \[
        r(\bm h)=\rk H(\bm h).
    \]
    Suppose that $r(\bm h)=r$, and let
    $p^{\nu_1},\dots,p^{\nu_r}$ be the non-zero elementary divisors of
    $ H(\bm h)$ over $\ZZ_p$. The Smith normal form
    then gives
    \begin{equation}\label{Eq: MajorArcs.HessianKernel}
        N_{p^{k_0}}(\bm h)
        =p^{k_0(n-r)+\sum_{i=1}^r\min\{k_0,\nu_i\}}\leq p^{k_0(n-r)+\sum_{i=1}^r\nu_i}.
    \end{equation}
    Let $A_1^{(r)},\dots,A_{R_r}^{(r)}$ be the $r\times r$ minors of
    $ H$, where $R_r=\binom nr^2$, and set
    \[
        M_r(\bm h)=\min_jv_p(A_j^{(r)}(\bm h)),
    \]
    so that    
    \[
        M_r(\bm h)=\nu_1+\cdots+\nu_r.
    \]
    Let us write
    \[
        A_j^{(r)}(\bm h)=p^{M_r(\bm h)}b_j,
        \qquad B_r(\bm h)=\max_j|b_j|,
    \]
    where at least one $b_j$ is coprime to $p$. Since the minors are forms of
    degree $r$ and $|\bm{h}|\leq H$, it follows from \eqref{Eq: MajorArcs.HessianKernel} that
    \begin{equation}\label{Eq: MajorArcs.KernelByMinor}
        N_{p^{k_0}}(\bm h)
        \ll p^{k_0(n-r)}\frac{H^r}{B_r(\bm h)}.
    \end{equation}
    By Lemma~\ref{Le: Geoingredient}, for $1\leq r \leq n$ the affine variety defined by
    \begin{equation}\label{Eq: MajorArcs.MinorFibreVariety}
        A_j^{(r)}(\bm h)=p^Mb_j
        \qquad (1\leq j\leq R_r)
    \end{equation}
    inside $\A^n$ has dimension at most $r-1$ for any integer $M\geq 0$ and any vector $\bm{b}\in \ZZ^{R_r}$. The standard Schwartz--Zippel bound thus yields
    \begin{equation}\label{Eq: MajorArcs.MinorFibre}
        \#\{\bm h\in\ZZ^n:|\bm h|\leq H,
        \ A_j^{(r)}(\bm h)=p^Mb_j\ \text{for every }j\}
        \ll H^{r-1}.
    \end{equation}

    Let $B\geq1$ be a parameter. We split the vectors of rank $r$ according as
    $B_r(\bm h)\leq B$ or
    $B_r(\bm h)>B$. In the first range there are $O(k_0)$
    possible values of $M_r(\bm h)$ and $O(B^{R_r})$ possible vectors
    $\bm b$. Thus \eqref{Eq: MajorArcs.KernelByMinor} and
    \eqref{Eq: MajorArcs.MinorFibre} give
    \begin{equation}\label{Eq: MajorArcs.SmallMinors}
        \sum_{\substack{|\bm h|\leq H\,;\ r(\bm h)=r\\
        B_r(\bm h)\leq B}}
        N_{p^{k_0}}(\bm h)^{1/2}
        \ll k_0B^{R_r}p^{k_0(n-r)/2}H^{3r/2-1}.
    \end{equation}
    In the complementary range, the affine cone
    $\{\bm h:\rk H(\bm h)\leq r\}$ has dimension at most $r$ by \cite[Lemma~2]{HB10variables}. Therefore,
    \begin{equation}\label{Eq: MajorArcs.LargeMinors}
        \sum_{\substack{|\bm h|\leq H\,;\ r(\bm h)=r\\
        B_r(\bm h)>B}}
        N_{p^{k_0}}(\bm h)^{1/2}
        \ll B^{-1/2}p^{k_0(n-r)/2}H^{3r/2}.
    \end{equation}

    Put
    \[
        D_n=\max_{1\leq r\leq n}\binom nr^2,
        \qquad \gamma=\frac{1}{2D_n+1},
        \qquad B=H^{2\gamma}.
    \]
    Since $k_0\ll_\varepsilon p^{k_0\varepsilon}$, \eqref{Eq: MajorArcs.SmallMinors} and
    \eqref{Eq: MajorArcs.LargeMinors} imply
    \begin{equation}\label{Eq: MajorArcs.HessianAverage}
        \sum_{|\bm h|\leq H}N_{p^{k_0}}(\bm h)^{1/2}
        \ll p^{k_0 n/2}
        +p^{k_0\varepsilon} H^{-\gamma}
        \sum_{r=1}^np^{k_0(n-r)/2}H^{3r/2}.
    \end{equation}
    The first term is the contribution from $\bm h=\bm0$, since this is the only
    vector of rank zero by the non-singularity of $C_0$.

    Now suppose $H\geq p^{k_0/3}$. The summands in the final sum in
    \eqref{Eq: MajorArcs.HessianAverage} are then non-decreasing in $r$, so
    \[
        \sum_{|\bm h|\leq H}N_{p^{k_0}}(\bm h)^{1/2}
        \ll p^{k_0n/2}+p^{k_0\varepsilon} H^{3n/2-\gamma}.
    \]
    Inserting this into \eqref{Eq: MajorArcs.VdCComplete} gives
    \begin{equation}\label{Eq: MajorArcs.TwoTerms}
        |\mathcal T_{p^k}|^2
        \ll q^{2n}\left(H^{-n}
        +p^{k_0(-n/2+\varepsilon)}H^{n/2-\gamma}\right).
    \end{equation}
    Set
    \[
        \alpha=\frac{n}{3n-2\gamma}
        \quad \text{and}\quad H=\ceil{p^{k_0\alpha}}.
    \]
    Since $\alpha>1/3$, this is an admissible choice once $p^{k_0}$ is large. This choice balances the terms in \eqref{Eq: MajorArcs.TwoTerms}, so that after redefining $\varepsilon$,
    \begin{equation}\label{Eq: MajorArcs.CubicEstimate}
        \mathcal T_{p^k}
        \ll p^{kn}p^{k_0(-\alpha n/ 2+\varepsilon)}.
    \end{equation}
This completes our proof of \eqref{Eq: qpoweiur} since 
\[
\frac{\alpha n}{2}
        =\frac{n^2}{2(3n-2\gamma)}>\frac n6.
\]

    We now prove the vanishing assertion. Assume that $k\geq2$ and write
    $\underline a=\underline a'+p^{\ceil{k/2}}\underline a''$, where
    $\underline a'$ runs modulo $p^{\ceil{k/2}}$ and $\underline a''$ modulo
    $p^{\floor{k/2}}$. Summing over $\underline a''$ gives
    \begin{align*}
        A_{p^k}(\underline m)
        ={}&p^{2 \floor{k/2}}\sideset{}{'}\sum_{\underline a'\pmod{p^{\ceil{k/2}}}}
        \sum_{\substack{\bm x\pmod{p^k}\\
        C(\bm x)\equiv m_3\pmod{p^{\floor{k/2}}}\\
        Q(\bm x)\equiv m_2\pmod{p^{\floor{k/2}}}}}
        e_{p^k}\bigl(a_3'(C(\bm x)-m_3)
        +a_2'(Q(\bm x)-m_2)\bigr).
    \end{align*}
    Write $\bm x=\bm y+p^{\ceil{k/2}}\bm z$, with $\bm y$ modulo $p^{\ceil{k/2}}$ and
    $\bm z$ modulo $p^{\floor{k/2}}$. Since $2{\ceil{k/2}}\geq k$, Taylor expansion modulo
    $p^k$ gives
    \begin{align*}
        a_3'(C(\bm x)-m_3)+a_2'(Q(\bm x)-m_2)
        \equiv{}&a_3'(C(\bm y)-m_3)+a_2'(Q(\bm y)-m_2)\\
        &+p^{\ceil{k/2}}\bigl(a_3'\nabla C(\bm y)
        +a_2'\nabla Q(\bm y)\bigr)\cdot\bm z
        \pmod{p^k}.
    \end{align*}
    Executing the sum over $\bm z$, we see that
    $A_{p^k}(\underline m)\neq0$ only if there exist
    $\bm y\in\ZZ^n$ and $a_3',a_2'\in\ZZ$, with
    $(a_3',a_2',p)=1$, such that
    \begin{align*}
        C(\bm y)&\equiv m_3\pmod{p^{\floor{k/2}}},
        &Q(\bm y)&\equiv m_2\pmod{p^{\floor{k/2}}},\\
        a_3'\nabla C(\bm y)+a_2'\nabla Q(\bm y)
        &\equiv\bm0\pmod{p^{\floor{k/2}}}.
    \end{align*}
    Since one of $a_3'$ and $a_2'$ is invertible modulo $p^{\floor{k/2}}$, the
    final congruence implies
    \[
        \Delta_{i,j}(\bm y)\equiv0\pmod{p^{\floor{k/2}}}
        \qquad (1\leq i,j\leq n).
    \]
    Applying \eqref{Eq: HilbNull.Identity} therefore gives
    \[
        p^{\floor{k/2}}\mid G(\underline m)^c.
    \]
    Finally, $\floor{k/2}\geq k/3$ for $k\geq2$, and hence
    \[
        p^k\mid G(\underline m)^{3c}.
    \]
\end{proof}
We can now combine our findings to arrive at the following result.
\begin{corollary}\label{Cor: Sing.Ser.tail}
    Let $R\geq 1$. For $n\geq 16$, the singular series $\mathfrak{S}(\underline{0})$ converges absolutely and satisfies 
    \[
    \mathfrak{S}(\underline{0};R) = \mathfrak{S}(\underline{0})+ O\left(R^{5/2-n/6+\varepsilon}\right).
    \]
        Let $\underline{m}\in \ZZ^2$ and suppose that $n\geq 12$. If $G(\underline{m})\neq 0$, then $\mathfrak{S}(\underline{m})$ converges absolutely and satisfies
\begin{equation}\label{Eq: MajorArcs.UpperBounSingSer}
    \mathfrak{S}(\underline{m})\ll |\underline{m}|^\varepsilon.
\end{equation}
More precisely, 
\begin{equation}\label{Eq: MajorArcs.BoundTail.SingSer}
    |\mathfrak{S}(\underline{m})-\mathfrak{S}(\underline{m};R)|\ll |\underline{m}|^\varepsilon R^{2-n/6-\kappa/2},
\end{equation}
where $\kappa>0$ is as in Lemma~\ref{Le: MajorArcs.Sp(m).FinerBound}.
\end{corollary}    
    \begin{proof}
        Given $q\in \NN$, we can uniquely write $q=q_1q_2$, where $q_1$ is square-free, $q_2$ is square-full and $(q_1,q_2)=1$. Combining Lemma~\ref{Le: MajorArc.ExpSum.primes} and Lemma~\ref{Le: MajorArcs.Sp(m).FinerBound} with \eqref{Eq: MajorArcs.Multiplicativity.Expsum} yields 
        \begin{equation}
        A_q(\underline{m})\ll q_1^{n/2+2+\varepsilon }q_2^{2+5n/6-\kappa+\varepsilon}.
        \end{equation}
        for any $\underline{m}$ and in particular, 
        \[
        A_q(\underline{0})\ll q_1^{n/2+2+\varepsilon }q_2^{2+5n/6+\varepsilon}
        \]
        For a given $T\geq 1$, the number of available squarefull $q_2$ is $O(T^{1/2})$, from which we deduce that 
        \begin{align*}
        \sum_{q\geq R}\frac{|A_q(\underline{0})|}{q^n} & \ll \sum_{q_1\geq 1}q_1^{2-n/2+\varepsilon}\sum_{q_2\geq R/q_1}q_2^{2-n/6+\varepsilon}    \\
        & \ll R^{5/2-n/6+\varepsilon}\sum_{q_1\geq 1}q_1^{-1/2-n/3+\varepsilon}\\
        & \ll R^{5/2-n/6+\varepsilon},
        \end{align*}
        since $5/2-n/6<0$ and $1/2+n/3>1$ for $n>15$. The absolute convergence follows by taking $R=1$. 
        
        Next, by Lemma~\ref{Le: MajorArcs.Sp(m).FinerBound}, we have $A_{q_2}(\underline{m})=0$ unless $q_2\mid G(\underline{m})^{3c}$. In particular, if $G(\underline{m})\neq 0$, then by the divisor estimate, the number of $q_2\mid G(\underline{m})^{3c}$ is $O(|\underline{m}|^\varepsilon)$. 

        Consequently, 
        \begin{align*}
            \sum_{q\geq R}\frac{|A_q(\underline{m})|}{q^n} & \ll \sum_{q_1\geq 1}q_1^{2-n/2+\varepsilon}\sum_{\substack{q_2 \geq R/q_1 \\ q_2\mid G(\underline{m})^{3c}}}q_2^{2-n/6-\kappa+\varepsilon}\\
            & \ll |\underline{m}|^\varepsilon R^{2-n/6-\kappa/2}\sum_{q_1\geq 1}q_1^{-n/3+\kappa/2+\varepsilon}\\
            &\ll |\underline{m}|^\varepsilon R^{2-n/6-\kappa/2}, 
        \end{align*}
        where we used that $2-n/6-\kappa<0$ for $n\geq 12$. 
        Finally, \eqref{Eq: MajorArcs.UpperBounSingSer} follows by taking $R=1$. 
    \end{proof}
\subsection{The singular integral} Next, we study the (truncated) singular integral in the case $\underline{m}=0$, for which we begin with the following estimate. 
\begin{lemma}\label{Le: MajorArc.Int.Estimate}
    We have 
    \[
    \tilde{I}(\underline{\alpha},\bm{0})\ll (1+|\underline{\alpha}|)^{-(n-1)/8+\varepsilon}.
    \]
\end{lemma}
\begin{proof}
    As explained in the proof of \cite[Lemma~8.3]{BDHB15}, if $|\alpha_2|\ll |\alpha_3|$ with any implied constant, this follows from Lemma~\ref{lem:weylbound} by approximating the integral by $S(\underline{\alpha})$. In the alternative case, it is a consequence of Lemma~\ref{Le: Osc.Int.Bound.cubicsmall}. 
\end{proof}
\begin{corollary}\label{Cor: Sing.Int.Tail}
    Let $R\geq 1$ and $\underline{\mu}\in \RR^2$. For $n\geq 18$ the singular integral $\I_w(\underline{\mu})$ converges absolutely and satisfies 
    \[
    \I_w(\underline{\mu},R)= \I_w(\underline{\mu})+O((1+R)^{2-(n-1)/8+\varepsilon}).
    \]
\end{corollary}
\begin{proof}
    By Lemma~\ref{Le: MajorArc.Int.Estimate} we have 
    \begin{align*}
    \int_{|\underline{\alpha}|> R}|\tilde{I}(\underline{\alpha};\bm{0})|\ddd \underline{\alpha} & \ll \int_{|\underline{\alpha}|>R}(1+|\underline{\alpha }|)^{-(n-1)/8+\varepsilon}\ddd \underline{\alpha} \\
    & \ll (1+R)^{2-(n-1)/8+\varepsilon}.
    \end{align*}
    This gives the absolute convergence by taking $R=1$ and also the first claim since 
    \[
    \left|\I_w(\underline{\mu})-\I_w(\underline{\mu}; R)\right| \leq \int_{|\underline{\alpha}|>R}|\tilde{I}(\underline{\alpha}, \bm{0})|\ddd\underline{\alpha}. 
    \]
   
\end{proof}
\subsection{Proofs of Proposition~\ref{Prop: MajorArcs.m=0} and \ref{Prop: MajorArc.Inhom}}
We now have everything at our disposal to prove the main statements of this section. 

\begin{proof}[Proof of Proposition~\ref{Prop: MajorArcs.m=0}]
    Let $\underline{\alpha}\in \mathfrak{M}(B^\Delta)$ and suppose that $\underline{\alpha}=\underline{a}/q+\underline{\beta}$ with 
    \[
    q\leq B^\Delta, \quad (\underline{a},q)=1, \quad |\beu_B|\leq B^\Delta.
    \]
   
    It follows from \cite[(8.6)]{BDHB15} that 
    \begin{equation}\label{Eq: Approx.S(alpha).Int}
        S(\underline{\alpha})= q^{-n}B^{n}T_q(\underline{a},\bm{0})\tilde{I}(\beu_B,\bm{0})+O\left(qB^{n-1}(1+|\beu_B|)\right).
    \end{equation}
    Taking into account $q\leq B^\Delta, |\underline{\beta}_B|\leq B^\Delta$ and that $\vol(\mathfrak{M}(B^\Delta))=O(B^{-5+5\Delta})$, collecting terms and making a change of variables easily yield 
    \begin{equation}\label{Eq: qpuerioweqr}
        M_\Delta(\underline{0}) = B^{n-5}\mathfrak{S}(\underline{0}; B^\Delta)\I_w(\underline{{0}};B^\Delta)+O(B^{n-6+7\Delta}).
    \end{equation}

    Under our assumption $n>18$, Corollaries~\ref{Cor: Sing.Ser.tail} and~\ref{Cor: Sing.Int.Tail} imply that both $\mathfrak{S}(\underline{0})$ and $\I_w(\underline{0})$ converge absolutely and we have 
    \begin{align}
        \begin{split}\label{Eq: powuervas}
            \mathfrak{S}(\underline{0};B^\Delta)\I_w(\underline{0};B^\Delta)= \mathfrak{S}(\underline{0})\I_w(\underline{0})+O(B^{\Delta(5/2-n/6+\varepsilon)}+B^{\Delta(2-(n-1)/8+\varepsilon)}).
        \end{split}
    \end{align}
    As $5/2-n/6<2-(n-1)/8$ for $n>9$ and $\Delta<1/7$, combining \eqref{Eq: qpuerioweqr} with \eqref{Eq: powuervas} gives 
    \[
    M_\Delta(\underline{0})= \mathfrak{S}(\underline{0})\I_w(\underline{0})B^{n-5}+O(B^{n-5-\delta+\varepsilon}),
    \]
    where 
    \[
    \delta= \min\left\{\Delta(n-1)/8-2,1-7\Delta\right\}, 
    \]
    which completes our proof.

\end{proof}

\begin{proof}[Proof of Proposition~\ref{Prop: MajorArc.Inhom}]
    Corollary~\ref{Cor: Sing.Ser.tail} proves the first claim about the singular series and it thus remains to evaluate $M'_\Delta(\underline{m})$. 
    
    It follows from the definition of the ``smooth'' major arcs in \eqref{Eq: WeightedMajorContribution} that 
    \begin{align}
        \begin{split}\label{Eq: asdfeg1}
            M'_\Delta(\underline{m}) & = \sum_{q\leq B^\Delta}\sum_{\substack{0\leq a_3,a_2<q \\
            (\underline{a},q)=1}}\int_{\TT^2}\chi(\beu_B/B^{\Delta} )S(\underline{\beta}+\au/q)e(-(\underline{\beta}+\au/q)\cdot\underline{m})\ddd \underline{\beta}\\
            & = B^{n-5}\mathfrak{S}(\underline{m};B^\Delta)\I_{w,\chi}(\underline{\mu};B^{\Delta})+O\left(B^{n-6+7\Delta}\right),
        \end{split}
    \end{align}
where the second equality can be derived from \eqref{Eq: Approx.S(alpha).Int} in exactly the same way as we obtained \eqref{Eq: qpuerioweqr}, since $0\leq \chi \leq 1$ and $\chi(\underline{\beta}_B/B^{\Delta})= 0$ unless  $|\beta_i|\leq 2B^{\Delta-i}$ for $i=3,2$. 

    Under our assumption $n\geq 12$, Corollary~\ref{Cor: Sing.Ser.tail} implies that $\mathfrak{S}(\underline{m})$ converges absolutely and that 
    \begin{equation}\label{Eq: asdfeg3}
        \mathfrak{S}(\underline{m};B^{\Delta}) = \mathfrak{S}(\underline{m})+O\left(|\underline{m}|^\varepsilon B^{\Delta(2-n/6-\kappa/2)}\right).
    \end{equation}
    Combining \eqref{Eq: asdfeg1} and \eqref{Eq: asdfeg3} completes the proof with $\delta= \Delta(n/6+\kappa/2-2)$,    which is positive since $n\geq 12$ and $\kappa>0$. 
\end{proof}
\section{Minor arcs}\label{sec:minorarcs}

Our goal in this section is to obtain the following two minor arc estimates:

\begin{proposition}\label{prop:minorarcs_technical}
    For $n \ge 12$ and $\Delta>1/1000$, there exists $\delta>0$ such that
    \[\int_{\m(B^{\Delta})} |S(\alu)|^2 \ddd \alu \ll B^{2n-5-\delta}.\]
\end{proposition}

\begin{proposition}\label{prop:minorarcs_hom}
    For $n \ge 26$ and $\Delta>1/1000$, there exists $\delta>0$ such that
    \[\int_{\m(B^{\Delta})} \left\vert S(\alu) \right\vert \ddd\alu \ll B^{n-5-\delta}.\]
\end{proposition}

By Dirichlet's theorem, we can write $\alpha_i=a_i/q+\beta_i$ for some integers $a_3,a_2,q$ with $(a_3;a_2;q)=1$ and $q \le B^{5/3}$, and real numbers $\beta_3,\beta_2$ with $|\beta_3| \ll \frac{1}{qB^{4/3}}$ and $|\beta_2| \ll \frac{1}{qB^{1/3}}$.
We decompose the modulus $q$ as $q=q_0c^2d$ where $q_0$ is the cubefree part and $c^2d$ is the cubefull part so that $d$ is squarefree and $d \mid c$. We also denote by $q_3=q/(a_3;q)$ the denominator of $a_3/q$ in lowest terms.

The key quantity to estimate is the following:
\[
\Sigma(R,C,D,Q_3,\phi_3,\phi_2):=\sum_{q \sim R: c \sim C, d \sim D} \int_{|\beu|\sim \phu} \sideset{}{'}\sum_{\au \pmod{q}: (a_3;q) \sim R/Q_3} \left\vert S\left(\au/q+\beu\right)\right\vert^2 \ddd\beu.
\]
By a dyadic decomposition for the parameters $q_3,q,c,d,\phi_3,\phi_2$, Proposition~\ref{prop:minorarcs_technical} will be implied by the following result:

\begin{proposition}\label{prop:minorarc_sigma_technical}
    For $n \ge 12$ and $\Delta>1/1000$, there exists $\delta>0$ such that
    \[\Sigma(R,C,D,Q_3,\phi_3,\phi_2) \ll B^{2n-5-\delta}\]
    on $\m(B^{\Delta})$.
\end{proposition}

Similarly, Proposition~\ref{prop:minorarcs_hom} will be a consequence of the following:

\begin{proposition}\label{prop:minorarc_sigma_hom}
    For $n \ge 26$ and $\Delta>1/1000$, there exists $\delta>0$ such that
    \[\frac{Q_3R^2}{C^{3/2}D^{1/2}} \cdot  \phi_3 \cdot \phi_2 \cdot \Sigma(R,C,D,Q_3,\phi_3,\phi_2) \ll B^{2n-10-\delta}\]
    on $\m(B^{\Delta})$.
\end{proposition}

Indeed, the total contribution to the minor arc integral in Proposition~\ref{prop:minorarcs_technical} and ~\ref{prop:minorarcs_hom} from $\min(\phi_3,\phi_2)<B^{-{10}}$ is clearly negligible. The remaining part can be covered by $O((\log B)^6)$ dyadic intervals. This immediately shows that Proposition~\ref{prop:minorarc_sigma_technical} implies Proposition~\ref{prop:minorarcs_technical}.

For Proposition~\ref{prop:minorarcs_hom} we note that Cauchy--Schwarz implies that the square of
\[
\sum_{q \sim R, c \sim C, d \sim D} \int_{|\beu|\sim \phu} \sideset{}{'}\sum_{\au \pmod{q}: (a_3;q) \sim R/Q_3} \left\vert S\left(\au/q+\beu\right)\right\vert \ddd\beu
\]
is bounded by the left-hand side in Proposition~\ref{prop:minorarc_sigma_technical} up to a factor of $B^{\varepsilon}$, using that $a_3$ is restricted to $\ll B^{\varepsilon}Q_3$ values, $q_0$ is restricted to $\ll R/(C^2D)$ values and the number of choices for $c$ and $d$ is $\ll (CD)^{1/2+\varepsilon}$ by Lemma~\ref{lem:cubefull_sparsity}.

\subsection{Pointwise bounds}

We start by recording the bounds for $\Sigma$ obtained from an application of the pointwise bounds from Section~\ref{sec:weyl}.

\begin{lemma}\label{lem:sigmabound_cubicweyl}
    We have
    \[\Sigma \ll \frac{R^2Q_3 \phi_3\phi_2}{C^{3/2}D^{1/2}} \cdot B^{2n} \cdot \left(Q_3|\phi_3|+\frac{Q_3}{B^3}+\min\left(\frac{1}{Q_3}, \frac{1}{Q_3B^3\phi_3}\right)\right)^{\frac{n-\sigma}{4}}.\]
    In particular, for $\phi_3B^3 \gg 1$, we have
    \[\Sigma \ll \frac{R^2Q_3 \phi_3\phi_2}{C^{3/2}D^{1/2}} \cdot B^{2n} \cdot \left(Q_3|\phi_3|+\frac{1}{Q_3B^3\phi_3}\right)^{\frac{n-\sigma}{4}}.\]
    while for $\phi_3B^3 \ll 1$, we have
    \[\Sigma \ll \frac{R^2Q_3 \phi_3\phi_2}{C^{3/2}D^{1/2}} \cdot B^{2n} \cdot \left(\frac{Q_3}{B^3}+\frac{1}{Q_3}\right)^{\frac{n-\sigma}{4}}.\]
\end{lemma}

\begin{lemma}\label{lem:sigmabound_quadraticweyl}
    We have
    \[\Sigma \ll \frac{R^2Q_3 \phi_3\phi_2}{C^{3/2}D^{1/2}} \cdot B^{2n} \cdot \left(\frac{Q_3}{B}+\phi_2R+\frac{R(1+B^3\phi_3)}{B^2}+\min\left(\frac{Q_3}{R},\frac{Q_3(1+B^3\phi_3)}{R\phi_2B^2}\right)\right)^{\rk Q}.\]
    In particular, using the notation $\|\phi\|:=1+B^3\phi_3+B^2\phi_2$ we always have
    \[\Sigma \ll \frac{R^2Q_3 \phi_3\phi_2}{C^{3/2}D^{1/2}} \cdot B^{2n} \cdot \left(\frac{Q_3}{B}+\frac{R\|\phi\|}{B^2}+\frac{Q_3}{R}\right)^{\rk Q}.\]
\end{lemma}

\subsection{Average bounds}

We next set out to incorporate the exponential sum bounds from Sections~\ref{sec:complete_exp_pw} and \ref{sec:complete_exp_avg}. In this part we will drop the condition on $(a_3;q)$ as we may by positivity.
By Poisson summation as in \eqref{Eq:S(alpha).after.Poisson}, we thus have
\[\Sigma \le \sum_{q \sim R: c \sim C, d\sim D} \frac{B^{2n}}{q^{2n}} \sum_{\ub,\vbf \in \ZZ^n} \int_{|\beta_i| \sim \phi_i} \It(\beu, \ub/q) \overline{\It(\beu,\vbf/q)} \cdot S_q(\ub,\vbf) \dd\beu. \]

We now have two options on how to proceed, depending on how we treat the oscillatory integrals $\It$.
In the main argument, we use Lemma~\ref{lem:oscillatory_bound} to bound $\It(\beu,\ub/q)$ by $B^{\varepsilon} \int_{\tb \in \Omega(B^{\varepsilon})} 1 \dd \tb$ up to a negligible error. After moving the sum over $\ub,\vbf$ inside the integrals, we are left to estimate
\[\sum_{q} \frac{B^{2n+\varepsilon}}{q^{2n}} \int_{\tb,\tb'} \int_{\beta_i} \sum_{(\ub,-\vbf) \in \mathcal{B}} S_q(\ub,\vbf) \dd \beu \dd(\tb,\tb'),\]
where in view of the definition of $\Omega(R)$ in Lemma~\ref{lem:oscillatory_bound}, the vector $\cb=(\ub,-\vbf)$ is restricted to a box $\mathcal{B}$ depending on $\tb,\tb'$ and on $q\beta_i$, of side length $\ll B^{\varepsilon} V_1$ where $V_1:=\frac{R\|\phi\|^{1/2}}{B}$.

After substituting $\widetilde{\beta_i}=q\beta_i$, the $\widetilde{\beta_i}$ are still restricted to $O(1)$ dyadic intervals. Taking the supremum over $\tb,\tb'$ and $\widetilde{\beta_i}$ we find that, by positivity,
\[\Sigma \ll 1+\frac{B^{2n+\varepsilon}}{R^{2n}} \cdot \phi_3\phi_2 \sup_{\mathcal{B}}\sum_{q \sim R: c \sim C, d \sim D} \sum_{\cb \in \mathcal{B}} |S_q(\cb)|\]
where the supremum is over all boxes $\mathcal{B}$ of side length $\ll B^{\varepsilon} V_1$. Note that, crucially, after our substitution the box $\mathcal{B}$ was independent of $q$ so that we may interchange the supremum with the summation over $q$.

We now recall the decomposition $q=q_0c^2d$ and use the bounds for the cubefree part $S_{q_0}(\cb)$ depending on the strata in Corollary~\ref{cor:cubefreebound}.

Let $Q_0=R/(C^2D)$. If $\cb \in \mathcal{Y}_0(\ZZ)\setminus \mathcal{Y}_1(\ZZ)$, this yields the bound
\[|S_{q_0}(\cb)|\ll_\varepsilon q_0^{n+1+\varepsilon}\gcd(q_0,F(\cb)^2),\]
where $F$ is a form vanishing on $\mathcal{Y}_1(\ZZ)$ with $F(\cb) \ne 0$, and hence 
\[\sum_{q_0\asymp Q_0}|S_{q_0}(\cb)|\ll_\varepsilon Q_0^{n+2}B^\varepsilon.\]
For $\cb \in \mathcal{Y}_1(\ZZ)\setminus \mathcal{Y}_2(\ZZ)$ and $\cb \in \mathcal{Y}_2(\ZZ)$, we obtain similar bounds, losing factors of $Q_0^{1/2}$ and $Q_0$, respectively.
This leaves us with
\[
\frac{B^{2n+\varepsilon}}{R^{2n}} \phi_3\phi_2 Q_0^{n+2} \sup_{\mathcal{B}}  \sum_{q=c^2d} \left[ \Sigma_{c^2d}(B^{\varepsilon}V_1)+Q_0^{1/2} \Sigma_{c^2d}^{Y_1}(B^{\varepsilon}V_1)+Q_0 \Sigma_{c^2d}^{Y_2}(B^{\varepsilon}V_1)\right]
\]
which we may bound by Proposition~\ref{prop:cubefullbound}.
We record the outcome in the following bound:

\begin{lemma}\label{lem:averageboundV1}
    We have
    \begin{align*}
        \Sigma \ll \frac{B^{2n+\varepsilon}}{R^{2n}} \phi_3\phi_2 R^{n+2} \cdot [&(CD)^{1/2}(V_1+(C^2D)^{1/3})^{2n}\\
        &+\left(\frac{R}{C^2D}\right)^{1/2} \min\left(C(V_1+C)^{2n-1},(CD)^{1/2}(V_1+(C^2D)^{1/3})^{2n}\right)\\
        &+ \frac{R}{C^2D} \cdot \min\left(C^3(V_1+C)^{2n-3},(CD)^{1/2}(V_1+(C^2D)^{1/3})^{2n}\right)].
    \end{align*}
\end{lemma}

In the situation where $B^2\phi_2 \gg B^3\phi_3$ we require the stronger bound provided by Lemma~\ref{Le: Osc.Int.Bound.cubicsmall}. This allows us to obtain a pointwise bound for $\It$ so that we keep a larger average for the exponential sums of size $V_0:=\frac{R\|\phi\|}{B}$, obtaining the estimate
\[\Sigma \ll \frac{B^{2n}}{R^{2n}} \cdot \frac{\phi_3\phi_2}{\|\phi\|^{\rk Q}} \sum_{q \sim R: c \sim C, d \sim D} \sum_{|\cb| \ll V_0} |S_q(\cb)|\]
which we may use as above in conjunction with Corollary~\ref{cor:cubefreebound} and Proposition~\ref{prop:cubefullbound} to obtain the following:

\begin{lemma}\label{lem:averageboundV2}
    If $B^2\phi_2 \gg B^3\phi_3$, then
    \begin{align*}
        \Sigma \ll \frac{B^{2n}}{R^{2n}} \frac{\phi_3\phi_2}{\|\phi\|^{\rk Q}} R^{n+2} \cdot [&(CD)^{1/2}(V_0+(C^2D)^{1/3})^{2n}\\
        &+\left(\frac{R}{C^2D}\right)^{1/2} \min\left(C(V_0+C)^{2n-1},(CD)^{1/2}(V_0+(C^2D)^{1/3})^{2n}\right)\\
        &+ \frac{R}{C^2D}\min\left(C^3(V_0+C)^{2n-3},(CD)^{1/2}(V_0+(C^2D)^{1/3})^{2n}\right)].
    \end{align*}
\end{lemma}

\begin{proof}[Proof of Propositions~\ref{prop:minorarcs_technical} and \ref{prop:minorarcs_hom}]
    It suffices to prove Proposition~\ref{prop:minorarc_sigma_technical} and \ref{prop:minorarc_sigma_hom}. They follow upon combining the bounds in Lemmas~\ref{lem:sigmabound_cubicweyl}, ~\ref{lem:sigmabound_quadraticweyl}, \ref{lem:averageboundV1} and \ref{lem:averageboundV2} into a mixed-integer linear program, writing all the parameters as powers of $B$. The corresponding Python code is provided in the appendix.

    To illustrate how the translation works, lines 51--55 of the code record the conditions $d \le c$ and $2c+d \le r$ corresponding to $D \le C$ and $C^2D \le R$, while in the condition $0.001 \le p+r \le 5/3$, the upper bound records the restriction $\|\phi\| R \le B^{5/3}$ and the lower bound is satisfied on $\m(B^{\Delta})$ with $\Delta>1/1000$ as $R \ge B^{\Delta}$ or $\|\phi\| \ge B^{\Delta}$.

    As for the actual bounds, the variable $x$ corresponds to the exponent of $B$ in $\Sigma/B^{2n-5}$.
    In the context of Theorem~\ref{thm:exceptional} corresponding to Proposition~\ref{prop:minorarc_sigma_technical}, we need to show that  $x$ is negative and bounded away from zero. The code does this by maximizing $x$ subject to the various constraints. A successful run of the code therefore shows that the maximal value of $x$ is negative.

    As an illustration, the pointwise bound from Lemma~\ref{lem:sigmabound_cubicweyl} is encoded in line~83 of the code as
    \[\frac{\Sigma}{B^{2n-5}} \le \frac{R^2(B^3\phi_3)(B^2\phi_2)Q_3}{C^{3/2}D^{1/2}} \cdot M^{\frac{n-1}{4}}\]
    where $M=B^m$ is constructed as the minimum of the two terms in the pointwise bound in lines 69--80. For instance, the condition $M \le \frac{Q_3}{B^3} \cdot \max(1,B^3\phi_3)$ is encoded in lines 69--70, where the maximum condition is represented by the binary variable zp1 (the existence of such conditions is what forces us to use a mixed-integer linear program instead of an ordinary linear program).

    The other conditions are encoded in a similar fashion. In the context of Theorem~\ref{thm:homogeneous} corresponding to Proposition~\ref{prop:minorarc_sigma_hom} we proceed in the same way, but now in view of Proposition~\ref{prop:minorarc_sigma_hom} we need to maximize $x+q_3+2r+p_2+p_3-3c/2-d/2$ instead of $x$.    
\end{proof}

\section{The singular series and singular integral: lower bounds}\label{Se: LowerBounds}
The purpose of this section is to provide lower bounds for $\mathfrak{S}(\underline{m})$ and $\I_{w,\chi}(\underline{m})$, essentially showing that the product of these is large unless $|G(\underline{m})|$ or $|G(\underline{m})|_p$ for some small prime $p$ is small. This plays a crucial role in deriving Theorem \ref{thm:exceptional} from Theorem \ref{thm:exc_technical}. 

The results in this section will depend on the polynomial $G(\underline{m})\in \ZZ[m_3,m_2]$ that appears in Lemma~\ref{Le: HilbNull.Identity}. In particular, any occurrence of $c$ in this section denotes the exponent on the left hand side of \eqref{Eq: HilbNull.Identity}.
\subsection{The singular series: lower bounds}
The main result in this subsection is the following.

\begin{proposition}\label{prop:lowerboundsingularseries}
There exists a constant $p_0$, depending only on $C$ and $Q$, with the following property. Let $n\geq12$ and $G(\underline{m})\neq0$. Suppose that the system $C(\bm{x})=m_3,\, Q(\bm{x})=m_2$ has a solution in $\ZZ_p^n$ for every prime $p$. Then
$$\mathfrak{S}(\underline{m})\gg_{\varepsilon}|\underline{m}|^{-\varepsilon}\prod_{p\leq p_0}|G(\underline{m})|_p^{2c(n-2)}\text{.}$$
\end{proposition}

First we observe that, since the series $\mathfrak{S}(\underline{m})$ converges absolutely by Corollary \ref{Cor: Sing.Ser.tail} and by the multiplicativity identity \eqref{Eq: MajorArcs.Multiplicativity.Expsum}, we can write
$$\mathfrak{S}(\underline{m})=\prod_p\mathfrak{S}_p(\underline{m})\text{,}$$
where, for each prime $p$,
$$\mathfrak{S}_p(\underline{m})=\sum_{k\geq0}\frac{A_{p^k}(\underline{m})}{p^{kn}}\text{.}$$
The following classical observation, the proof of which we include for completeness, will help study the local factors $\mathfrak{S}_p(\underline{m})$.
\begin{lemma}
\label{lem:local-densities}
    For a positive integer $q$, denote by $N(\underline{m};q)$ the number of solutions in $(\ZZ/q\ZZ)^n$ to the system of equations $C(\bm{x})=m_3,\,Q(\bm{x})=m_2$. Then, for every positive integer $e$,
    $$\sum_{k=0}^e\frac{A_{p^k}(\underline{m})}{p^{kn}}=p^{-e(n-2)}N(\underline{m};p^e)\text{.}$$
    In particular
    $$\mathfrak{S}_p(\underline{m})=\lim_{e\to\infty} p^{-e(n-2)}N(\underline{m};p^e)\text{.}$$
\end{lemma}
\begin{proof}
Using orthogonality of characters to detect $C(\bm{x})=m_3$, $Q(\bm{x})=m_2$ modulo $p^k$, we obtain 
\begin{align*}
    p^{2k}N(\underline{m};p^k)& = \sum_{\bm{x}\pmod{p^k}}\sum_{\au\pmod{p^k}}e_{p^k}(a_3(C(\bm{x})-m_3)+a_2(Q(\bm{x})-m_2))\\
    & = \sum_{\ell=0}^k \sideset{}{'}\sum_{\au \pmod{p^\ell}}\sum_{\bm{x}\pmod{p^k}}e_{p^\ell}(a_3(C(\bm{x})-m_3)+a_2(Q(\bm{x})-m_2))\\
    & = \sum_{\ell=0}^kp^{n(k-\ell)}A_{p^\ell}(\underline{m}),
\end{align*}
where we sorted $\au$ according to its greatest common divisor with $p^k$. Dividing both sides by $p^{kn}$ and letting $k\to \infty$ proves the result.
\end{proof}

The following proposition, building on Lemma~\ref{lem:local-densities}, will help with controlling the contribution of small primes to the singular series.

\begin{proposition}\label{Prop: bound-local-densities-small-primes}
    For each prime $p$, there exists a constant $\varpi_p>0$ such that, if there exists $\bm{x}_0\in\ZZ_p^n$ such that $C(\bm{x}_0)=m_3, Q(\bm{x}_0)=m_2$, and  $G(\underline{m})\neq 0$, then
    $$\mathfrak{S}_p(\underline{m})\geq\varpi_p|G(\underline{m})|_p^{2c(n-2)}\text{.}$$
\end{proposition}

\begin{proof}
We first observe that, by Lemma \ref{Le: HilbNull.Identity}, there exists a constant $c_p$ such that, under our assumptions, we have
$$|G(\underline{m})|_p\leq c_p\max_{i,j}|\Delta_{i,j}(\bm{x}_0)|_p^{1/c}\text{.}$$

Assume without loss of generality that $|\Delta_{1,2}(\bm{x}_0)|_p=\max_{i,j}|\Delta_{i,j}(\bm{x}_0)|_p>0$ and write $|\Delta_{1,2}(\bm{x}_0)|_p=p^{-v}$.

Let $e\geq 2v+1$. Suppose that $y_3,\ldots,y_n\in\ZZ/p^{e}\ZZ$ are divisible by $p^{2v+1}$. By Hensel's lemma, the system of equations
$$C(\bm{x}_0+(w_1,w_2,y_3,\ldots,y_n))=m_3,\quad Q(\bm{x}_0+(w_1,w_2,y_3,\ldots,y_n))=m_2$$
has a solution $(w_1,w_2)\in\ZZ_p^2$.

By summing over all possible choices of $y_3,\ldots,y_n$, it follows that $N(\underline{m};p^e)\geq p^{(n-2)(e-2v-1)}$. Therefore,
\begin{align*}\mathfrak{S}_p(\underline{m})&\geq p^{-(n-2)(2v+1)}\\
&=p^{-(n-2)}\cdot |\Delta_{1,2}(\bm{x}_0)|_p^{2(n-2)}\\
&\geq p^{-(n-2)}c_p^{-2c(n-2)}|G(\underline{m})|_p^{2c(n-2)}\text{.}
\end{align*}
One may then take $\varpi_p=p^{-(n-2)}c_p^{-2c(n-2)}$.
\end{proof}

The next proposition deals with the case of large primes.

\begin{proposition}\label{Prop: bound-local-densities-large-primes}
    Let $p$ be a prime.
    \begin{enumerate}[label=(\roman*)]
    \item If $p\nmid G(\underline{m})$, then
    $$\mathfrak{S}_p(\underline{m})=1+O\left(p^{-(n-2)/2}\right)\text{.}$$
    \item Without any assumptions on $p$, we have
    $$\mathfrak{S}_p(\underline{m})=1+O(p^{-\kappa})\text{,}$$
    where $\kappa$ is as in Lemma~\ref{Le: MajorArcs.Sp(m).FinerBound}.
    \end{enumerate}
\end{proposition}
\begin{proof}
    We begin with (i). Denote by $V\subseteq\A^n$ the variety defined by the equations $C(\bm{x})=m_3,\,Q(\bm{x})=m_2$ and by $\widetilde{V}$ its projective closure in $\PP^n$. The assumption that $p\nmid G(\underline{m})$ ensures that the reduction of $V$ modulo $p$ is smooth. The complement of $V$ in $\widetilde{V}$ is isomorphic to $X$,
    and is therefore also smooth provided that $p$ is sufficiently large (which we may assume, otherwise (i) holds automatically).

    Now observe that, by Lemma \eqref{lem:local-densities}, and using Lemma~\ref{Le: MajorArcs.Sp(m).FinerBound} (which yields $A_{p^k}(\underline{m})=0$ if $p\nmid G(\underline{m})$ and $k\geq 2$), we have
    $$\mathfrak{S}_p(\underline{m})=\frac{\#V(\FF_p)}{p^{n-2}}=\frac{\#\widetilde{V}(\mathbb{F}_p)}{p^{n-2}}-\frac{\#X(\FF_p)}{p^{n-2}}\text{.}$$

    Using Theorem \ref{Th: Hooley.CompleteInt.Fq}, we obtain
    \begin{align*}&\mathfrak{S}_p(\underline{m})\\
    &=\frac{1}{p^{n-2}}\left(\frac{p^{n-1}-1}{p-1}+O\left(p^{(n-2)/2}\right)\right)-\frac{1}{p^{n-2}}\left(\frac{p^{n-2}-1}{p-1}+O\left(p^{(n-3)/2}\right)\right)\\
    &=1+O(p^{-(n-2)/2})\text{,}
    \end{align*}
    as desired.

    Now (ii) follows directly from inserting the bound from Lemma~\ref{Le: MajorArcs.Sp(m).FinerBound} into the definition of $\mathfrak{S}_p$.
\end{proof}
We can now prove Proposition \ref{prop:lowerboundsingularseries}.

\begin{proof}[Proof of Proposition \ref{prop:lowerboundsingularseries}]
Let $A_1$ and $A_2$ be the implicit constants in (i) and (ii) in Proposition \ref{Prop: bound-local-densities-large-primes}, respectively. Let $p_0$ be such that $1-A_1p^{-(n-2)/2}$ and $1-A_2p^{-\kappa}$ are positive for every $p\geq p_0$. By Proposition \ref{Prop: bound-local-densities-small-primes} and Proposition \ref{Prop: bound-local-densities-large-primes}, we have
$$\mathfrak{S}(\underline{m})\gg\prod_{p\leq p_0}|G(\underline{m})|_p^{2c(n-2)}\prod_{\substack{p>p_0\\p\nmid G(\underline{m})}}(1-A_1p^{-(n-2)/2})\prod_{\substack{p>p_0\\p\mid G(\underline{m})}}(1-A_2p^{-\kappa})\text{.}$$
The middle factor is $\gg1$, since $(n-2)/2>1$. For the final factor, we use that, in general,
$$\prod_{\substack{p\mid M\\1-A_2p^{-\kappa}>0}}(1-A_2p^{-\kappa})\gg_{\kappa,\varepsilon}M^{-\varepsilon}.$$
Using this estimate  together with the fact that $|G(\underline{m})|\ll|\underline{m}|^{O(1)}$ establishes the result.
\end{proof}

\subsection{The singular integral} Given $R>0$ and $\underline{\mu}\in \RR^2$, recall the smoothly truncated singular integral $\I_{w,\chi}(\underline{\mu};R)$ defined in \eqref{Eq: I_w.chi(mu,R)}. Let 
\[
\Omega=\{\underline{\mu}\in\RR^2\colon G(\underline{\mu})\neq 0\},
\]
where $G$ is the polynomial in Lemma~\ref{Le: HilbNull.Identity}, and let
\[
\Psi\colon \RR^n\to \RR^2,\quad \bm{x}\mapsto (C(\bm{x}),Q(\bm{x})).
\]
Our goal is to establish the following lower bound for the smoothly truncated singular integral.
\begin{proposition}\label{Prop: SingInt.lowerbound}
    Let $n\geq 3$ and let $\underline{\mu}\in \Omega\cap [-1,1]^n$ be such that there exists $\bm{x}_0\in \RR^n$ with $\Psi(\bm{x})= \underline{\mu}$. There exist constants $\Lambda, c_1>0$ such that the following holds. If $\lambda>0$ and  $w(\bm{x})\geq \lambda$ for all $\bm{x}\in [-\Lambda,\Lambda]^n$, then, for any $R\geq 1$ and any integer $A>0$, there exists a constant $c_A>0$ such that  
    \[
    \I_{w,\chi}(\underline{\mu};R) \geq c_1 |G(\underline{\mu})|^{c(2n-5)} -c_A R^{2-A}|G(\underline{\mu})|^{-2cA},
    \]
    where $c_A$ depends only on $A,\lambda$ and the forms $C,Q$.
\end{proposition}
First, we relate the truncated singular integral to its completed version.
\begin{lemma}\label{Le: SingInt.Error}
    For every $\mu\in\Omega$, the limit 
    \[
    \I_{w,\chi}(\underline{\mu})\coloneqq \lim_{R\to \infty}\I_{w,\chi}(\underline{\mu};R)
    \]
    exists and is a continuous function of $\underline{\mu}$. Furthermore, for any $1\leq R \leq R'$ and any integer $A>2$, we have 
    \begin{equation}\label{Eq: R'R}
    |\I_{w,\chi}(\underline{\mu};R')- \I_{w,\chi}(\underline{\mu}, R)| \ll_A R^{2-A}|G(\underline{\mu})|^{-2cA}.
    \end{equation}
\end{lemma}
\begin{proof}
    The existence of the limit follows directly from \eqref{Eq: R'R}. Similarly, $|G(\underline{\mu})|$ is bounded from below on any compact subset of $\Omega$, so that \eqref{Eq: R'R} gives uniform convergence of $\I_{w,\chi}(\underline{\mu};R)$ as $R\to \infty$ on compact subsets of $\Omega$,  which in turn implies that its limit $\I_{w,\chi}(\underline{\mu})$ depends continuously on $\underline{\mu}$. Thus, it remains to show \eqref{Eq: R'R}. 

    Let $1\leq t\leq 2$. Writing 
    \[
    \bm{y}=(\bm{x},\underline{\beta}),\quad \omega_t(\bm{y})= w(\bm{x})(\chi(\underline{\beta}/t)-\chi(\underline{\beta}))\quad\text{and}\quad \Phi(\bm{y})=\underline{\beta}\cdot (\Psi(\bm{x})-\underline{\mu}),
    \]
    we then have 
    \[
    \I_{w,\chi}(\underline{\mu};tR) - \I_{w,\chi}(\underline{\mu};R) = R^2\int_{\RR^{n+2}}\omega_t(\bm{y})e(R\Phi(\bm{y}))\dd\bm{y}. 
    \]
    For any $\bm{y}=(\bm{x},\underline{\beta})\in \supp (\omega_t)$, we have $|\underline{\beta}|\asymp 1$. Hence \eqref{Eq: HilbNull.Identity} gives 
    \begin{equation}\label{qwerty}
    |G(\underline{\mu})|^c \ll |\Psi(\bm{x})-\underline{\mu}| + \max_{1\leq i<j\leq n}|\Delta_{i,j}(\bm{x})| \ll |\nabla \Phi(\bm{y})|.
    \end{equation}

    It therefore follows from a standard non-stationary phase estimate~\cite[Theorem~7.1]{hoermander} that for any integer $A\geq 0$, 
    \begin{align}
    \begin{split}\label{uiop}
    |\I_{w,\chi}(\underline{\mu};tR)- \I_{w,\chi}(\underline{\mu};R)|& \ll_A R^{2-A}\sum_{|\bm{\gamma}|\leq A}\sup_{\bm{y}\in \supp (\omega)}\left( |\partial^{\bm{\gamma}}\omega(\bm{y})||\nabla \Phi(\bm{y})|^{|\bm{\gamma}|-2A}\right)\\   
     & \ll_A R^{2-A}|G(\underline{\mu})|^{-2cA}, 
     \end{split}
    \end{align}
    where the second line follows from the fact that $|\partial^{\bm{\gamma}}\omega_t(\bm{y})|\ll_{\bm{\gamma}} 1$, uniformly in $1\leq t \leq 2$, and \eqref{qwerty}.

    Finally, to deduce \eqref{Eq: R'R} for arbitrary $R'$, we can divide the interval $[R,R']$ into dyadic intervals and possibly one interval of length $tR$, with $1\leq t\leq 2$, and apply \eqref{uiop} to each difference. 
\end{proof}
The next result demonstrates that the smoothly truncated singular integral also has a familiar interpretation in terms of the density of the real solutions of $\Psi(\bm{x})=\underline{\mu}$. 
\begin{lemma}\label{Le: SingInt.Density}
    For any $\underline{\mu}\in \Omega$, we have 
    \[
    \I_{w,\chi}(\underline{\mu}) = \lim_{\varepsilon \searrow 0}\frac{1}{4\varepsilon ^{2}}\int_{|\Psi(\bm{x})-\underline{\mu}|<\varepsilon} w(\bm{x})\dd\bm{x}. 
    \]
\end{lemma}
\begin{proof}
    Let $\varphi\in C^\infty_c(\Omega)$. By dominated convergence, we then have 
    \begin{align*}
    \int_{\Omega}\varphi(\underline{\beta})\I_{w,\chi}(\underline{\beta})\dd \underline{\beta} &= \lim_{R\to \infty}\int_{\Omega}\varphi(\underline{\beta})\I_{w,\chi}(\underline{\beta};R) \dd \underline{\beta}\\
    & = \lim_{R\to \infty}\int_\Omega \int_{\RR^2}\varphi(\underline{\beta})\chi(\underline{\alpha}/R)e(-\underline{\alpha}\cdot \underline{\beta})\tilde{I}(\underline{\alpha},\bm{0})\dd\underline{\alpha}\dd\underline{\beta}\\
    & = \lim_{R\to \infty}\int_{\RR^2}\chi(\underline{\alpha}/R)\tilde{I}(\underline{\alpha},\bm{0})\widehat{\varphi}(\underline{\alpha})\dd\underline{\alpha }\\
    & =\int_{\RR^2}\tilde{I}(\underline{\alpha},\bm{0})\widehat{\varphi}(\underline{\alpha})\dd\underline{\alpha}        
    \end{align*}
    where the second and third equalities follow from Fubini's theorem and the fourth again from dominated convergence. These steps are justified since $\tilde{I}(\underline{\alpha},\bm{0})\ll 1$ and because $\widehat{\varphi}$ is a Schwartz function. 

    By definition, $\tilde{I}(\underline{\alpha},\bm{0})$ is the Fourier transform of the pushforward measure of $w(\bm{x})\dd \bm{x}$ under $\Psi$, evaluated at $-\underline{\alpha}$. Hence, by Fourier inversion, we have 
    \[
    \int_{\RR^2}\tilde{I}(\underline{\alpha},\bm{0})\widehat{\varphi}(\underline{\alpha})\dd\underline{\alpha}  = \int_{\RR^n}w(\bm{x})\varphi(\Psi(\bm{x}))\dd \bm{x}.
    \]
    Therefore, as $\varphi$ was arbitrary, the measure $\I_{w,\chi}(\underline{\beta})\dd \underline{\beta}$ on $\Omega$ equals the pushforward measure of $w(\bm{x})\dd\bm{x}$ under $\Psi$. 

    In particular, for $\{\underline{\alpha}\in \Omega\colon |\underline{\alpha}-\underline{\mu}|<\varepsilon\}$ we obtain 
    \[
    \int_{|\underline{\alpha}-\underline{\mu}|<\varepsilon }\I_{w,\chi}(\underline{\alpha}) \dd\underline{\alpha} = \int_{|\Psi(\bm{x}) - \underline{\mu}|<\varepsilon}w(\bm{x})\dd \bm{x}.
    \]
    As $\I_{w,\chi}(\underline{\alpha})$ is continuous at $\underline{\mu}$ by Lemma~\ref{Le: SingInt.Error}, dividing by $4\varepsilon^2$ and letting $\varepsilon$ tend to $0$ from above, gives
    \[
    \I_{w,\chi}(\underline{\mu}) = \lim_{\varepsilon \searrow 0} \frac{1}{4\varepsilon ^{2}}\int_{|\underline{\alpha}-\underline{\mu}|<\varepsilon }\I_{w,\chi}(\underline{\alpha}) \dd\underline{\alpha},
    \]
    which completes our proof.
\end{proof}
We shall also require the following two auxiliary facts about real solutions and a quantitative version of the inverse function theorem. In both cases, the proof is identical to the corresponding results for systems of quadrics and will therefore be omitted.
\begin{lemma}\label{Le: SingInt.existence-bounded-solutions}
    Let $B>0$. Then there exists $\Lambda=\Lambda(B,C,Q)>0$  such that for any $\underline{\mu}\in [-B,B]^2$, if the equations
    $$C(\bm{x})=\mu_3, \quad Q(\bm{x})=\mu_2 $$
    have a common solution $\bm{x}\in\RR^n$, then in fact they have a common solution $\bm{x}\in\RR^n$ satisfying $|\bm{x}|\leq\Lambda$.
\end{lemma}
\begin{proof}
    The proof is identical to that of Lemma 9.1 in \cite{HBP17} in the case of two quadrics.
\end{proof}
\begin{lemma}\label{Le: SingInt.Quant.inverse.fct}
    Let $\Lambda>0$ and let $\bm{x}_0\in \RR^n$ be such that $|\bm{x}_0|\leq \Lambda/2$. Assume that $M=|\Delta_{1,2}(\bm{x}_0)|=\max_{i<j}|\Delta_{i,j}(\bm{x}_0)|>0$. Let $f\colon \RR^n\to \RR^n$ be given by $f(\bm{x})=(C(\bm{x}),Q(\bm{x}),x_3,\dots, x_n)$. Then, there is a constant $\gamma>0$, depending only on $\Lambda$ and the forms $C,Q$, and an open neighbourhood $V\subset B(\bm{x}_0,\Lambda/2)$ such that 
    \[
    f\colon V\to B(f(\bm{x}_0), \gamma M^2)
    \]
    is a diffeomorphism whose inverse satisfies
    \[
    |\det(( Jf^{-1})(\bm{y}))| \gg M^{-1}
    \]
    for any $\bm{y}\in B(f(\bm{x}_0), \gamma M^2)$, where $Jf^{-1}$ denotes the Jacobian of $f^{-1}$. 
\end{lemma}
\begin{proof}
    The proof is identical to that of Lemma~9.3 of \cite{PierceSchindlerWood}.
\end{proof}
\begin{proof}[Proof of Proposition~\ref{Prop: SingInt.lowerbound}]
    Combining Lemmas~\ref{Le: SingInt.Error} and \ref{Le: SingInt.Density}, for any integer $A>0$, we have 
    \begin{equation}\label{Eq: 23}
    \I_{w,\chi}(\underline{\mu}; R) = \lim_{\varepsilon \searrow 0}\frac{1}{4\varepsilon ^{2}}\int_{|\Psi(\bm{x})-\underline{\mu}|<\varepsilon}w(\bm{x})\dd\bm{x} +O_A\left(R^{2-A}|G(\underline{\mu})|^{-2cA}\right).
    \end{equation}
    By Lemma~\ref{Le: SingInt.existence-bounded-solutions}, we know that there exists a constant $\Lambda>0$ such that if  $\Psi(\bm{x})=\underline{\mu}$ is soluble, then  for any $\underline{\mu}\in [-1,1]^2$ it is in fact soluble with $\bm{x}\in [-\Lambda/2,\Lambda/2]^n$. We take this $\Lambda$ for the constant whose existence is postulated by Proposition~\ref{Prop: SingInt.lowerbound}, so that $w(\bm{x})\geq \lambda$ for any $\bm{x}\in [-\Lambda,\Lambda]^n$.

    Let now $\bm{x}_0\in [-\Lambda/2,\Lambda/2]^n$ be such a solution to $\Psi(\bm{x})=\underline{\mu}$. After a permutation of the coordinates, we may further assume that 
    \[
    M\coloneqq \max_{1\leq i,j\leq n}|\Delta_{i,j}(\bm{x}_0)|=|\Delta_{1,2}(\bm{x}_0)|.
    \]
    Since $G(\underline{\mu})\neq 0$, it follows from \eqref{Eq: HilbNull.Identity} that $M>0$. Therefore, by Lemma~\ref{Le: SingInt.Quant.inverse.fct}, there exists an open neighbourhood $V\subset B(\bm{x}_0,\Lambda/2)$ of $\bm{x}_0$ and a constant $\gamma>0$ such that $f\colon V\to B(f(\bm{x}_0), \gamma M^2)$ is a diffeomorphism, where $f(\bm{x})=(\Psi(\bm{x}),x_3,\dots, x_n)$, and 
    \begin{equation}\label{Eq: uipo}
    |\det D(f^{-1})(\bm{y})|\gg M^{-1},\quad \bm{y}\in B(f(\bm{x}_0),\gamma M^2).
    \end{equation}
    Since $w(\bm{x})\geq \lambda $ for any $\bm{x}\in [-\Lambda,\Lambda]^n$ and any $\bm{x}\in V$ satisfies $|\bm{x}|\leq |\bm{x}_0|+|\bm{x}_0-\bm{x}|\leq \Lambda$, it follows that 
    \begin{equation}\label{Eq: 45}
    \int_{|\Psi(\bm{x}) - \underline{\mu}|<\varepsilon}w(\bm{x})\dd\bm{x}\geq \lambda \int_{|\Psi(\bm{x})-\underline{\mu}|<\varepsilon }\bm{1}_{\bm{x}\in V}\dd \bm{x}.
    \end{equation}
    As $f\colon V\to B(f(\bm{x}_0), \gamma M^2)$ is a diffeomorphism, making the change of variables $\bm{y}=(\Psi(\bm{x}),x_3,\dots, x_n)$ and using \eqref{Eq: uipo} yield 
    \begin{align}
    \begin{split}\label{Eq: 67}
    \int_{|\Psi(\bm{x})-\underline{\mu}|<\varepsilon }\bm{1}_{\bm{x}\in V}\dd \bm{x}&\gg M^{-1}\vol\left (\bm{y}\in B(f(\bm{x}_0), \gamma M^2)\colon |(y_1,y_2)-\underline{\mu}|<\varepsilon\right)\\
    &\gg \varepsilon^2 M^{2n-5},
    \end{split}
    \end{align}
    for $\varepsilon>0$ sufficiently small. 
    Inserting \eqref{Eq: 45} and \eqref{Eq: 67} into \eqref{Eq: 23} completes our proof upon letting $\varepsilon \searrow 0$, since $M\gg |G(\underline{\mu})|^c$ by \eqref{Eq: HilbNull.Identity} and $n\geq 3$.
\end{proof}
\section{Endgame}\label{Se: Endgame}

Finally, we combine all our findings so far to deduce our main results.

\begin{proof}[Proof of Theorems~\ref{thm:hom_technical} and~\ref{thm:homogeneous}]
    By \eqref{eq:def_weightedcount}, we have 
    \begin{align*}
        R_B(\underline{0}) & = \int_{\TT^2}S(\underline{\alpha})\dd\alu \\
        & = \int_{\M(B^\Delta)}S(\underline{\alpha})\dd\alu + \int_{\m(B^\Delta)} S(\alu)\dd\alu,
    \end{align*}
    where $\M(B^\Delta)$ and its complement are defined in \eqref{Eq: Defi.MajorArc}. Under our assumption $n\geq 26$, Theorem~\ref{thm:hom_technical} thus follows from Proposition~\ref{Prop: MajorArcs.m=0} and Proposition~\ref{prop:minorarcs_hom} upon choosing $1/1000<\Delta <1/7$. 

    In the light of Theorem~\ref{thm:hom_technical}, to show Theorem~\ref{thm:homogeneous} it suffices to show that $\mathfrak{S}(\underline{0})\I_w(\underline{0})>0$ under our local solubility assumptions. Since $X$ is smooth, using the absolute convergence of the singular integral and singular series, it is a routine exercise to deduce that $\I_w(\underline{0})>0$ if $X(\RR)\neq \emptyset$ and similarly that $\mathfrak{S}(\underline{0})>0$ if $X(\QQ_p)\neq \emptyset $ for every prime $p$ and does not merit repetition here; see for example the paragraph after Lemma~8.1 in \cite{BDHB15} for the positivity of the singular integral.
\end{proof}

We next move to the inhomogeneous version.

\begin{proof}[Proof of Theorem~\ref{thm:exc_technical}]
    Our starting point is again the decomposition of $R_B(\underline{m})$ into a set of ``smooth'' major and minor arcs. More precisely, we have 
    \begin{equation}
        R_B(\underline{m})= M_\Delta'(\underline{m})+E_\Delta(\underline{m}),
    \end{equation}
    where $M_\Delta'(\underline{m})$ was defined in \eqref{Eq: WeightedMajorContribution}, and we have set
    \[
    E_\Delta(\underline{m})=\int_{\TT^2}(1-W_\Delta(\alu))S(\alu)e(-\alu\cdot \underline{m})\dd\alu,
    \]
    with $W_\Delta$ defined in the paragraph above \eqref{Eq: WeightedMajorContribution}.

    By Parseval's identity, we have 
    \begin{align}
    \begin{split}\label{1113}
        \sum_{\underline{m}\in \ZZ^2}\left| E_\Delta(\underline{m})\right|^2 & = \int_{\TT^2}|(1-W_\Delta(\alu))S(\alu)|^2\dd\alu \\
        & \leq \int_{\mathfrak{m}(B^\Delta)}|S(\alu)|^2\dd\alu \\
        & \ll B^{2n-5-\delta_1},
        \end{split}
    \end{align}
    for some $\delta_1>0$ under our assumption $n\geq 12$ by Proposition~\ref{prop:minorarcs_technical} if $1/1000<\Delta<1/7$. Here we used that $0\leq W_\Delta\leq 1$ and $W_\Delta(\alu)=1$ for $\alu\in \M(B^\Delta)$. Therefore, if we choose $1/1000<\Delta < 1/7$ by Proposition~\ref{Prop: MajorArc.Inhom} and \eqref{1113} we have 
    \begin{align}
        \begin{split}\label{1115}
        \sum_{\substack{|m_3|B^{-3}, |m_2|B^{-2}\leq 1 \\ G(\underline{m})\neq 0}}&\left|R_B(\underline{m})- \mathfrak{S}(\underline{m})\I_{w,\chi}(\underline{m}_{B^{-1}}; B^\Delta)B^{n-5}\right|^2 \\
        &\ll_\varepsilon B^{2n-10-2\delta_2}\sum_{\substack{|m_3|B^{-3}, |m_2|B^{-2}\leq 1}}|\I_{w,\chi}(\underline{m}_{B^{-1}}; B^\Delta)|^2 |\underline{m}|^{2\varepsilon}+B^{2n-5-\delta_3}
        \end{split}
    \end{align}
    for some $\delta_2,\delta_3>0$. 
    
    Another application of Parseval yields 
    \begin{align*}
        \sum_{\underline{m}\in \ZZ^2}|\I_{w,\chi}(\underline{m}_{B^{-1}};B^\Delta)|^2 & = B^5\int_{\RR^2}|\chi(\alu/B^\Delta)\tilde{I}(\alu,\bm{0})|^2 \dd\alu \ll B^5,
    \end{align*}
    where the last estimate follows from Lemma~\ref{Le: MajorArc.Int.Estimate} since $0\leq \chi \leq 1$ and we assume $n\geq 12$. Inserting this into \eqref{1115} and choosing $\varepsilon=\delta_2/6$ completes our proof with $\delta = \min\{\delta_2,\delta_3\}$, since $|\underline{m}|\leq B^3$.
\end{proof}
    Before turning to the proof of Theorem~\ref{thm:exceptional}, let us recall the following two results about level sets of polynomials.
    \begin{lemma}\label{Le: Endgame.Real}
        Let $G\in \ZZ[m_3,m_2]$ be a nonzero $(3,2)$-weighted homogeneous of degree $d\geq 1$. Then for any $R\geq 1$ and $S>0$, we have 
        \[
        L_G(R,S)\coloneqq \#\{\underline{m}\in \ZZ^2\colon |R^{-3}m_3|, |R^{-2}m_2|\leq 1, |G(\underline{m})|\leq S\} \ll_G R^3\left(1+S^{2/d}\right). 
        \]
    \end{lemma}
    \begin{proof}
    We may assume that $S\leq R^d$ since otherwise we can take the trivial bound $L_G(R,S)\ll R^5$. Upon replacing $S$ by $1+S$, we may further assume that $S\geq 1$.
    
    Let $1\leq T\leq R^2$ be a parameter to be chosen in due course. The contribution from $|m_2|\leq T$ to $L_G(R,S)$ is trivially $O(TR^3)$ and we now focus on estimating the number of $\underline{m}$ with $|m_2|>T$.

    Let $r$ be the degree of $G$ as a polynomial with coefficients in $\ZZ[m_2]$. The leading coefficient of $G$ as a polynomial in $m_3$ is thus of the form $am_2^s$, where $3r+2s=d$. If $r=0$, then $G$ is of the form $am_2^s$ and we trivially have 
    \[
    L_G(R,S)\ll R^3(1+S^{1/s})\ll R^3(1+S^{2/d}),
    \]
    which is sufficient. We may thus assume that $r\geq 1$. For any $m_2\in \ZZ$, it follows from \cite[Lemma~1]{BrowningHBSalberger} that 
    \[
    \#\{|m_3|\leq R^3\colon |G(m_3,m_2)|\leq S\} \ll_r 1+\left(\frac{S}{|a||m_2|^s}\right)^{1/r}.
    \]
    Summing over $m_2$, we obtain that the contribution from $|m_2|>T$ to $L_G(R,S)$ is 
    \[
    \ll_G R^2 +R^2\left(\frac{S}{T^s}\right)^{1/r}.
    \]
    Taking $T=S^{2/d}$ implies $(S/T^s)^{1/r}=S^{3/d}$ since $2s+3r=d$. Finally, as $S^{1/d}\leq R$, we have $R^2S^{3/d}\leq R^3S^{2/d}$ and the result follows. 
    \end{proof}
    \begin{lemma}\label{Lem: Endgame.finite}
        Let $G\in \ZZ[m_3,m_2]$ be a non-zero $(3,2)$-weighted homogeneous polynomial of weighted degree $d\geq 1$, $p^k$ a prime power and $R\geq 1$. Then 
        \[
        \#\{\underline{m}\in \ZZ^2\colon |R^{-3}m_3|,|R^{-2}m_2|\leq 1,  p^k\mid G(\underline{m})\} \ll_G p^{-k/d}\left(R^5+R^3p^k+p^{2k}\right),
        \]
        where the implied constant only depends on $G$.
    \end{lemma}
   \begin{proof}
    Let $D$ be the ordinary degree of $G$, that is, the maximal degree among the non-zero monomials of $G$. Since $G$ is weighted homogeneous, any monomial $m_3^jm_2^i$ occurring in $G$ satisfies $3j+2i=d$ and hence $i+j=(d-j)/2\leq d/2$. In particular, $D\leq d/2$ and it follows from \cite[Lemma~2.8]{ChanKoymanPaganoSofos} that 
    \[
    \#\{\underline{m}\in (\ZZ/p^k\ZZ)^2\colon p^k\mid G(\underline{m})\}\ll p^{k(2-1/D)}\leq p^{k(2-1/d)},
    \]
    where the implied constant only depends on $G$. Since there are at most 
    \[
    \ll (R^3/p^k+1)(R^2/p^k+1) \ll R^5/p^{2k}+R^3/p^k+1
    \]
    integers $\underline{m}\in \ZZ^2$ in a fixed residue class modulo $p^k$ with $R^{-i}|m_i|\leq 1$ for $i=3,2$, the result easily follows.
   \end{proof}
\begin{proof}[Proof of Theorem~\ref{thm:exceptional}]
     Since $G$ is non-zero, we have 
    \[
    \#\{\underline{m}\in \ZZ^2\colon |B^{-3}m_3|,|B^{-2}m_2|\leq 1, G(\underline{m})=0\} \ll B^3. 
    \]
    We are therefore left with estimating the number of $\underline{m}$ counted by $N_{\text{ex}}(B)$ for which $G(\underline{m})\neq 0$.
    
     For this let $w\colon \RR^n\to \RR_{\geq 0}$ satisfying the assumptions of Theorem~\ref{thm:exc_technical}.
     Let $0<\rho<1$ be a parameter to be chosen in due course and let $N^{(0)}(B)$ be the contribution from those $\underline{m}$ to $N_{\text{ex}}(B)$ for which $\mathfrak{S}(\underline{m})\I_{w,\chi}(\underline{\mu};B^\Delta)\geq B^{-\rho}$ and $G(\underline{m})\neq 0$, where $\underline{\mu}=\underline{m}_{B^{-1}}$. Any $\underline{m}$ that is not counted by $N^{(0)}(B)$ with $G(\underline{m})\neq 0$ thus satisfies $\mathfrak{S}(\underline{m})<B^{-\rho/2}$ or $I_{w,\chi}(\underline{\mu};B^\Delta)<B^{-\rho/2}$. If we denote the corresponding contributions to $N_{\text{ex}}(B)$ by $N^{(1)}(B)$ and $N^{(2)}(B)$, it follows that 
     \[
         N_{\text{ex}}(B)\leq N^{(0)}(B)+N^{(1)}(B)+N^{(2)}(B)+O(B^3).
     \]
     We begin with $N^{(0)}(B)$. If $\underline{m}$ is counted by $N^{(0)}(B)$, we clearly have $R_B(\underline{m})=0$ and hence
     \[
     |R_B(\underline{m})-\mathfrak{S}(\underline{m})\I_{w,\chi}(\underline{m}_{B^{-1}};B^\Delta)B^{n-5}|^2\gg B^{2n-10-2\rho}. 
     \] 
     Therefore, Theorem~\ref{thm:exc_technical} gives 
     \[
     N^{(0)}(B) \ll B^{5+2\rho -\delta}, 
     \]
     which is sufficient as long as $2\rho<\delta$, as we henceforth assume. 

    If $\underline{m}$ is now counted by $N^{(1)}(B)$, then by Proposition~\ref{prop:lowerboundsingularseries} with $\varepsilon=\rho/12$ we have 
    \[
    \prod_{p\leq p_0}|G(\underline{m})|_p^{2c(n-2)}\ll B^{-\rho/4},
    \]
    where $p_0>0$ is a constant depending on $C$ and $Q$. Therefore, there exists a prime $p\leq p_0$ such that 
    \[
    |G(\underline{m})|_p\ll B^{-a}, \quad a=\frac{\rho}{8c(n-2)\pi(p_0)},
    \]
    which implies 
    \[
    v_p(G(\underline{m}))\geq \frac{a\log B}{\log p}+O(1).
    \]
    Hence, for $B$ sufficiently large, we have $p^k\mid G(\underline{m})$ with $k=\lceil a\log B/(2\log p)\rceil$. As $p^k\asymp B^{a/2}$ and $a<1$, Lemma~\ref{Lem: Endgame.finite} yields that the number of such $\underline{m}$ counted by $N^{(1)}(B)$ is 
    \[
    \ll p^{-k/d}(B^5+B^3p^k+p^{2k})\ll B^{5-a/(2d)}.
    \]
    Summing over the finitely many $p\leq p_0$ shows that $N^{(1)}(B)\ll B^{5-a/(2d)}$, which is again satisfactory. 

    Finally, suppose that $\underline{m}$ is counted by $N^{(2)}(B)$.
Upon decreasing $\rho$ if necessary, we may assume that
$\rho<\Delta(2n-5)$. Put
\[
    b=\frac{\rho}{2c(2n-5)}.
\]
We claim that $|G(\underline{\mu})|\ll B^{-b}$. Indeed,
if $|G(\underline{\mu})|\geq B^{-b}$, then
\[
    R^{2-A}|G(\underline{\mu})|^{-2cA}
    \leq B^{2\Delta-A(\Delta-2cb)}
    =o(B^{-\rho/2})
\]
upon choosing $A$ sufficiently large, since
$\Delta-2cb>0$. Hence Proposition~\ref{Prop: SingInt.lowerbound}
and the definition of $N^{(2)}(B)$ give
\[
    B^{-\rho/2}
    >\I_{w,\chi}(\underline{\mu};B^\Delta)
    \gg |G(\underline{\mu})|^{c(2n-5)},
\]
which proves our claim. By weighted homogeneity, it follows that
\[
    |G(\underline{m})|\ll B^{d-b}.
\]
An application of Lemma~\ref{Le: Endgame.Real} therefore yields
\[
    N^{(2)}(B)
    \ll B^3(1+B^{2(d-b)/d})
    \ll B^{5-2b/d},
\]
which is once more satisfactory. This completes the proof of
Theorem~\ref{thm:exceptional} with
\[
    \eta=\min\{2b/d,a/(2d),\delta-2\rho\}>0.
\]
\end{proof}

\appendix

\section{Python code}

This is the Python code used in the bound for the minor arcs in Section~\ref{sec:minorarcs}.

\begin{lstlisting}[style=mypython]
import pulp

def solve(n, type):

    # define problem
    prob = pulp.LpProblem("LP_with_OR_constraints", pulp.LpMaximize)

    # Variables (p2, p3 correspond to B^2phi_2, B^3phi_3, r corresponds to R etc., x is the saving we want)
    d = pulp.LpVariable("d", lowBound=0)
    c = pulp.LpVariable("c", lowBound=0)
    r = pulp.LpVariable("r", lowBound=0)
    q3 = pulp.LpVariable("q3", lowBound=0)
    p = pulp.LpVariable("p", lowBound=0)
    p2 = pulp.LpVariable("p2", lowBound=-10)
    p3 = pulp.LpVariable("p3", lowBound=-10)
    V0 = pulp.LpVariable("V0", lowBound=-10)
    V1 = pulp.LpVariable("V1", lowBound=-10)
    x = pulp.LpVariable("x", lowBound=-10)
    m = pulp.LpVariable("m", lowBound=-10)
    m01 = pulp.LpVariable("m01", lowBound=-10)
    m02 = pulp.LpVariable("m02", lowBound=-10)
    m11 = pulp.LpVariable("m11", lowBound=-10)
    m12 = pulp.LpVariable("m12", lowBound=-10)
    M0 = pulp.LpVariable("M0", lowBound=-10)
    M1 = pulp.LpVariable("M1", lowBound=-10)
    zp1 = pulp.LpVariable("zp1", cat="Binary")
    zp2 = pulp.LpVariable("zp2", cat="Binary")
    zp3 = pulp.LpVariable("zp3", cat="Binary")
    zp4 = pulp.LpVariable("zp4", cat="Binary")
    zp5 = pulp.LpVariable("zp5", cat="Binary")
    zp6 = pulp.LpVariable("zp6", cat="Binary")
    zp7 = pulp.LpVariable("zp7", cat="Binary")
    za01 = pulp.LpVariable("za01", cat="Binary")
    za02 = pulp.LpVariable("za02", cat="Binary")
    za03 = pulp.LpVariable("za03", cat="Binary")
    za04 = pulp.LpVariable("za04", cat="Binary")
    za11 = pulp.LpVariable("za11", cat="Binary")
    za12 = pulp.LpVariable("za12", cat="Binary")
    za13 = pulp.LpVariable("za13", cat="Binary")
    za14 = pulp.LpVariable("za14", cat="Binary")
    w1 = pulp.LpVariable("w1", cat="Binary")
    w2 = pulp.LpVariable("w2", cat="Binary")
    w = pulp.LpVariable("w", cat="Binary")

    # Goal function
    if type == "thm1":
        prob += x + q3 + 2*r + p2 + p3 - 3/2*c - 1/2*d
    elif type == "thm2":
        prob += x 
    
    prob += d <= c
    prob += 2*c + d <= r
    prob += q3 <= r
    prob += p + r <= 5/3
    prob += 0.001 <= p+r
    
    # p=max(0,p2,p3)
    prob += p2 <= p
    prob += p3 <= p
    prob += p <= p2 + 100*w1
    prob += p <= p3 + 100*w2
    prob += p <= 100*(1-w1)+100*(1-w2)
    
    # define V0,V1
    prob += V0 == r + p - 1
    prob += V1 == r + 1/2 * p - 1

    # auxiliary variable m=min of the two terms in pointwise bound
    prob += m <= q3 - 3  + 100 * zp1
    prob += m <= q3 - 3 + p3 + 100 * zp2
    prob += m <= -q3        + 100 * (1-zp1)+100*(1-zp2)
    prob += m <= -q3   - p3 + 100 * (1-zp1)+100*(1-zp2)
    
    prob += m <= 4*(q3 - 1 + 100 * zp3)
    prob += m <= 4*(r + p2 - 2 + 100 * zp4)
    prob += m <= 4*(r  - 2 + 100 * zp5)
    prob += m <= 4*(r  + p3 - 2 + 100 * zp6)
    prob += m <= 4*(q3 - r + 100 * (1-zp3) + 100* (1-zp4)+100*(1-zp5)+100*(1-zp6))
    prob += m <= 4*(q3 - r + p3 - p2 + 100*zp7 + 100 * (1-zp3) + 100* (1-zp4)+100*(1-zp5)+100*(1-zp6))
    prob += m <= 4*(q3 - r  - p2 + 100*(1-zp7) + 100 * (1-zp3) + 100* (1-zp4)+100*(1-zp5)+100*(1-zp6))

    # pointwise bound
    prob += x <= 2*r + p2 + p3 - 3/2 * c-1/2 * d + q3 + (n-1)/4*m

    # auxiliary variables for averaging M_01=V0+(C^2D)^{1/3}, M_02=V0+C
    prob += m01 <= V0 + 100*za01
    prob += m01 <= 2/3*c+1/3*d + 100*(1-za01)
    prob += m02 <= V0 + 100*za02
    prob += m02 <= c + 100*(1-za02)
        
    # auxiliary variable M0: term in average bound with V0
    
    # strata 0
    prob += M0 <= 1/2 * c + 1/2 * d + 2*n*m01 + 100*za03

    # strata 1
    prob += M0 <= 1/2 * (r-2*c-d) + 1/2 * c + 1/2 * d + 2*n*m01 + 100*za04
    prob += M0 <= 1/2 * (r-2*c-d) + c + (2*n-1)*m02 + 100*za04
    
    # strata 2
    prob += M0 <= (r-2*c-d) + 1/2 * c + 1/2 * d + 2*n*m01 + 100*(1-za03)+100*(1-za04)
    prob += M0 <= (r-2*c-d) + 3*c + (2*n-3)*m02 + 100*(1-za03)+100*(1-za04)
    
    # bound from averaging argument with V0 when p2>>p3
    prob += x <= p2 + p3 - (n-1)*p - (n-2)*r + M0+100*w
    prob += p2 <= p3+0.001 + 100*(1-w)
    
    # auxiliary variables for averaging M_11=V1+(C^2D)^{1/3}, M_12=V1+C
    prob += m11 <= V1 + 100*za11
    prob += m11 <= 2/3*c+1/3*d + 100*(1-za11)
    prob += m12 <= V1 + 100*za12
    prob += m12 <= c + 100*(1-za12)
    
    # auxiliary variable M0: term in average bound with V0
    
    # strata 0
    prob += M1 <= 1/2 * c + 1/2 * d + 2*n*m11 + 100*za13

    # strata 1
    prob += M1 <= 1/2 * (r-2*c-d) + 1/2 * c + 1/2 * d + 2*n*m11 + 100*za14
    prob += M1 <= 1/2 * (r-2*c-d) + c + (2*n-1)*m12 + 100*za14

    # strata 2
    prob += M1 <= (r-2*c-d) + 1/2 * c + 1/2 * d + 2*n*m11 + 100*(1-za13)+100*(1-za14)
    prob += M1 <= (r-2*c-d) + 3*c + (2*n-3)*m12 + 100*(1-za13)+100*(1-za14)
    
    # bound from averaging argument with V1
    prob += x <= p2 + p3 - (n-2)*r  + M1
    
    # Solve
    prob.solve(pulp.PULP_CBC_CMD(msg=False))

    # Output
    print("Status of", type, "for n=", n, ":", pulp.LpStatus[prob.status])
    for v in [r,c,d,q3,p,p2,p3,V0,V1,x]:
        print(f"{v.name} = {v.value()}")

    print("Optimal value of x:", pulp.value(prob.objective))
    
solve(26,"thm1")
solve(12,"thm2")
\end{lstlisting}

\printbibliography

\end{document}